\documentclass[12pt,a4paper]{amsart}
\usepackage[T1]{fontenc}
\usepackage[utf8]{inputenc}
\usepackage[english]{babel}
\usepackage{lmodern,mathtools,amssymb,mathrsfs,booktabs}
\usepackage[expansion=false]{microtype}
\usepackage[margin=30mm]{geometry}
\allowdisplaybreaks[2]
\usepackage{needspace,xcolor}
\usepackage[colorlinks=true,linkcolor=black,citecolor=blue,urlcolor=blue]{hyperref}
\usepackage{orcidlink}
\numberwithin{equation}{section}
\newtheorem{theorem}{Theorem}[section]
\newtheorem{proposition}[theorem]{Proposition}
\newtheorem{lemma}[theorem]{Lemma}
\newtheorem{corollary}[theorem]{Corollary}
\theoremstyle{definition}

\theoremstyle{remark}
\newtheorem{remark}[theorem]{Remark}

\newcommand{\R}{\mathbb R}

\newcommand{\dd}{\,\mathrm d}
\newcommand{\eps}{\varepsilon}
\DeclareMathOperator{\Div}{div}
\DeclareMathOperator{\dist}{dist}

\newcommand{\Sph}{\mathbb S^{n-1}}
\newcommand{\ns}{\nabla_{\!S}}
\newcommand{\ds}{\Div_S}
\newcommand{\loc}{\mathrm{loc}}

\title{Axial $p$-harmonic functions and their critical sets}
\author[Marco Squassina]{Marco Squassina\,\orcidlink{0000-0003-0858-4648}}
\address{Dipartimento di Matematica e Fisica, Università Cattolica del Sacro Cuore, Via della Garzetta 48, 25133 Brescia (BS), Italy}
\email{marco.squassina@unicatt.it}
\hypersetup{pdfauthor={Marco Squassina},pdftitle={Axial p-harmonic functions and their critical sets}}
\subjclass[2020]{35B60, 35J62, 35J70}
\keywords{$p$-harmonic functions, strong unique continuation, prescribed critical sets, meridian index, homogeneous profiles}
\date{}
\begin{document}
\begin{abstract}
For $n\ge3$ and $1<p<\infty$ we prove strong unique continuation from constants for axially symmetric $p$-harmonic functions, including on the axis. At each axial critical point of a nonconstant solution we obtain a unique nonzero homogeneous tangent whose degree and normalized profile are determined by the meridian index.
We realize arbitrary first correction coefficients and compute the resulting nodal displacements. For nonaffine entire solutions of polynomial growth, the total meridian index determines the growth degree. We prescribe the full critical set and its indices for finite reflection-invariant configurations in the signed meridian. In the unit disk the least polynomial trace degree equals the total index plus one. A spectral slope estimate uniform in the index bounds the vanishing order throughout the ball by $D-c_n(p-2)(D-1)$ for nonconstant axial polynomial traces of degree at most $D$ and $2\le p\le2+\epsilon_n$. For $D\ge2$ the maximal order is uniformly isolated near $p=2$.
\end{abstract}
\maketitle
\vspace{-0.7\baselineskip}
\setcounter{tocdepth}{1}
{\hypersetup{linkcolor=blue,linktoc=section}\linespread{0.90}\footnotesize\tableofcontents}\clearpage

\section{Introduction}
Let $\Omega\subset\R^n$ be open and connected, $n\ge3$. Write
$X=(x,z)\in\R\times\R^{n-1}$, $y=|z|$, $m=n-2$, and denote the axis by $\mathcal L=\{z=0\}$. Suppose $\Omega$ is invariant under rotations of $z$. We consider real-valued weak solutions
\begin{equation}\label{pde}
 u\in W^{1,p}_{\loc}(\Omega),\qquad
 \Div(|\nabla u|^{p-2}\nabla u)=0,\qquad
 u(X)=V(x,|z|),\qquad 1<p<\infty .
\end{equation}
We use the $C^{1,\gamma}_{\loc}$ representative of $u$.

\begin{theorem}[Strong unique continuation]\label{main}
Let $n\ge3$, $1<p<\infty$, and let $u$ be an axially symmetric solution of \eqref{pde}. If $u$ is nonconstant, then at every $X_0\in\Omega$, including points on $\mathcal L$, there exist $c,M,r_0>0$ such that
\[
 \inf_{a\in\R}\int_{B_r(X_0)}|u-a|^2\,\dd X\ge c r^M
 \qquad(0<r<r_0).
\]
Consequently, for every solution $u$, $X_0\in\Omega$ and $a\in\R$,
\begin{equation}\label{infinite}
  \left[\int_{B_r(X_0)} |u-a|^2\,\dd X=o(r^N)
 \ \text{as }r\downarrow0\ \text{for all }N>0\right]
 \ \Longrightarrow\ u\equiv a\ \text{in }\Omega .
\end{equation}
In particular, for every nonempty open set $U\subset\Omega$,
\[
 u=0\ \text{in }U\qquad\Longrightarrow\qquad u=0\ \text{in }\Omega.
\]
\end{theorem}

We study continuation from constants. The implication from an open set and the finite-order statement off $\mathcal L$ are known from Mercuri \cite[Theorem~II(i)--(ii)]{Mer} for a class allowing lower order terms. For the homogeneous equation we can apply those assertions to $u-a$. Off the axis, a tube about an orbit is covered by $O(r^{-(n-2)})$ balls of radius $2r$ centered on the orbit. Their integrals agree by rotation. Thus a polynomial lower bound on the tube gives one on a ball. A change of integrability exponent costs at most a power of $r$, by local boundedness and H\"older's inequality.

The issue in Theorem~\ref{main} is finite order at an axial critical point for $p\ne2$. The meridian equation is
\[
 \partial_x(y^m|\nabla V|^{p-2}V_x)
 +\partial_y(y^m|\nabla V|^{p-2}V_y)=0,\qquad y>0.
\]
At the axis the weight vanishes. We first prove local integrability of $\log|V_x(x,0)|$. A degree argument with real targets then isolates the axial critical points. A bound on the lifted phase converts a logarithmic average of $|\nabla V|$ into a power lower bound. The proof of Theorem~\ref{main} ends in Section~\ref{scale} and is independent of the classification of homogeneous limits.

\subsection{Order of vanishing and growth}
Extend $V$ evenly to the signed meridian, the section of $\Omega$ by a two-plane through $\mathcal L$. For a nonconstant solution the critical points in this plane are locally finite, as proved in Lemma~\ref{away} and Proposition~\ref{isolated}. Their indices are positive integers. For a meridian point $b$, write $B_\rho^2(b)$ for the planar disk of radius $\rho$ centered at $b$. At a critical point we use the convention
\[
 f=(V_x,-V_y)\simeq V_x-iV_y,\qquad
 \operatorname{ind}_b f=\deg(f,B_\rho^2(b),0)
\]
for a sufficiently small isolating disk. We traverse the circle counterclockwise and compute the winding of the reflected gradient. An off-axis critical orbit meets this plane twice.

\begin{theorem}[Axial expansion]\label{expansion}
For each integer $k\ge1$ there is a number $\lambda_k=\lambda_k(n,p)>0$ and an entire axially symmetric $p$-harmonic function $P_k$, homogeneous of degree $\nu_k=1+\lambda_k$, with
\[
 \partial_x P_k(e_1)=1,\qquad \{\nabla P_k=0\}=\{0\},
 \qquad \operatorname{ind}_0 f_{P_k}=k .
\]
The exponents are strictly increasing. If $X_0\in\mathcal L$ is a critical point of a nonconstant solution of \eqref{pde} with meridian index $k$, there is $A\in\R\setminus\{0\}$ such that
\begin{equation}\label{limit}
 \frac{u(X_0+rX)-u(X_0)}{r^{\nu_k}}\longrightarrow A P_k(X)
 \quad(r\downarrow0)\quad\text{in } C^1_{\loc}(\R^n)
 \ \text{and in } C^\infty_{\loc}(\R^n\setminus\{0\}).
\end{equation}
Moreover, for some $r_0>0$ and either choice of sign,
\begin{equation}\label{variation}
 \int_0^{r_0}\left|r\frac{\dd}{\dd r}
 \log|\partial_xu(X_0\pm re_1)|-\lambda_k\right|\frac{\dd r}{r}<\infty .
\end{equation}
\end{theorem}

Here $e_1$ is the positive axial unit vector. Smooth convergence off zero means eventual smoothness and convergence in every $C^j$ norm on compact subsets of the punctured space. For $p=2$ one recovers $\nu_k=k+1$.

\begin{theorem}[Index formula at infinity]\label{liouville}
Let $u$ be a nonaffine axially symmetric solution of \eqref{pde} in $\R^n$ and set $S(R)=\max_{\overline B_R}|\nabla u|$. The following conditions are equivalent:
\begin{enumerate}
\renewcommand{\labelenumi}{\textup{(\roman{enumi})}}
\item $|u(X)|\le C(1+|X|)^N$ for some $C,N>0$.
\item $\displaystyle\liminf_{R\to\infty} S(2R)/S(R)<\infty$.
\end{enumerate}
Under either condition, the following conclusions hold. The signed meridian contains finitely many critical points. Each nonaxial critical orbit contributes two meridian points. The total index $K$ determines the growth at infinity via
\[
 K=\sum_{f(a)=0}\operatorname{ind}_a f\ge1,\qquad
 \frac{u(RX)-u(0)}{R^{\nu_K}}\longrightarrow A_\infty P_K(X)
 \quad(R\to\infty)
\]
for some $A_\infty\ne0$, with the same modes of convergence as in \eqref{limit}.
\end{theorem}
In particular an entire solution of polynomial growth with exactly one critical point is homogeneous about that point after subtraction of its value. Section~\ref{rigid} proves these assertions and a sharp growth threshold for affine solutions.

\begin{theorem}[Sharp uniform decay at axial critical points]\label{sharp}
Fix an integer $k\ge1$. Suppose $u$ is a nonconstant solution of \eqref{pde}, $X_0\in\mathcal L$ is a critical point of meridian index at least $k$ and $\overline B_R(X_0)\subset\Omega$. Then
\[
 \max_{\overline B_r(X_0)}|\nabla u|
 \le C(n,p,k)\left(\frac rR\right)^{\lambda_k}
       \max_{\overline B_R(X_0)}|\nabla u|,\qquad 0<r\le R.
\]
The exponent is optimal for each $k$.
\end{theorem}
By Proposition~\ref{isolated}, taking $k=1$ covers every axial critical point. This is a centered estimate, even when $\lambda_k>1$. The constant is independent of the distance to other critical orbits.

\subsection{The first correction at a finite point}
At a critical point as in Theorem~\ref{expansion} put $v(X)=u(X_0+X)-u(X_0)$,
$r=|X|$ and $\omega=X/r$. Write $P=P_k$, $\nu=\nu_k$. The linearization at $P$ on the punctured space is
\[
 \mathscr J_P w=\Div\!\left(|\nabla P|^{p-2}
 \left(I+(p-2)\frac{\nabla P\otimes\nabla P}{|\nabla P|^2}\right)\nabla w\right).
\]
Call $\gamma$ an axial indicial degree if $\mathscr J_P(r^\gamma\psi(\omega))=0$ for some nonzero smooth axial $\psi$. Section~\ref{spec} gives all these degrees, including the first two above $\nu$.

\begin{theorem}[Sharp second term and local realization]\label{mainrate}
Let $\nu+\delta<\nu+\delta_2$ be the first two axial indicial degrees above $\nu$. Fix the real angular eigenfunction $\Psi$ at degree $\nu+\delta$ by \eqref{gaps}. There is a unique $B\in\R$ such that for every $\delta<\eta<\min(2\delta,\delta_2)$ and integer $j\ge0$,
\begin{equation}\label{second}
 \big|D^j\!\left(v-AP-B r^{\nu+\delta}\Psi(\omega)\right)\big|
 \le C_{j,\eta} r^{\nu+\eta-j}\qquad(0<r\ll1).
\end{equation}
For each $k\ge1$, $A\ne0$ and $B\in\R$ such a solution exists on a ball centered at zero with meridian index $k$. The radius may depend on the coefficients. In particular $\delta$ is optimal in $v-AP=O(r^{\nu+\delta})$.
\end{theorem}
The derivatives in \eqref{second} are Cartesian. The two coefficients refer to the normalizations $\partial_x P(e_1)=1$ and \eqref{gaps}. The exponent comes from linearization at the fixed mode $P_k$. We do not identify it with a difference of consecutive nonlinear homogeneities. When $B=0$, Corollary~\ref{skip} describes the possible first deviations of finite order. When $B\ne0$ every nodal sheet has a nonzero angular displacement of order $r^\delta$ by Section~\ref{nodal}.

\subsection{Prescribing all the critical orbits}
A converse to the index bounds will be useful. In the signed meridian let a configuration be a finite list of distinct points with positive integer weights, invariant, including weights, under $(x,y)\mapsto(x,-y)$. Its mass $K$ is the sum of all weights. Thus a sphere of critical points of index $j$ contributes $2j$ and an axial critical point contributes its index just once.

\begin{theorem}[Exact prescription and least degree]\label{prescribe}
Let $n\ge3$, $1<p<\infty$ and $K\ge1$.
\begin{enumerate}
\item Every configuration of mass $K$ in the open unit disk is the complete signed meridian critical set, with the specified local indices, of the $p$-harmonic extension of some $G(X_1)$ on the sphere. Among all axial polynomial traces realizing the configuration, the minimum degree of $G$ is $K+1$. All critical sets in this assertion are interior sets.
\item Every configuration of mass $K$ in the whole meridian is realized, with no additional critical points, by an entire axially symmetric solution of polynomial growth. Its leading term at infinity can be prescribed as $A P_K$ for any real $A\ne0$.
\end{enumerate}
\end{theorem}

For example, one can prescribe an axial point of index two and two distinct critical spheres of index one each. The minimum boundary degree in a ball containing them is seven, and the entire realization has growth degree $\nu_6$. The configuration with a single axial point of index $D-1$ shows that the largest axial order for nonconstant boundary polynomials of degree at most $D\ge2$ is exactly $1+\lambda_{D-1}$.

The starting point is Lewis's planar count \cite{Lewis}. We extend it to the signed meridian and reverse the count using an odd map on the coefficient sphere. Collisions are handled by local degree. Passage to the whole space requires an additional uniform comparison across scales. The comparison in Lemma~\ref{reverse} controls a ratio of oscillations even when the oscillation used for normalization tends to zero. This prescription concerns the entire critical set and its indices. Pellegrino and Teixeira \cite[Theorem B]{PT} interpolate arbitrary values and gradients on closed discrete sets, with polynomial growth available for finite sets. Their theorem does not specify the full critical set. In Theorem~\ref{prescribe} the data are symmetric configurations with prescribed indices, including whole spheres, and the growth degree is fixed by their mass. We do not prescribe the values of the solution.

\subsection{A degree bound uniform in the trace}
For a nonconstant trace $G(X_1)$ on the unit sphere with
$\deg G\le D$, let $h_X$ denote the upper logarithmic order of
the root mean square oscillation of its extension at $X\in B_1$,
as defined in Section~\ref{degreebounds}. The exact maximum over
all such data and points is
\[
 \max_{G,X}h_X=\max\{1+\lambda_{D-1},K_{1+\lfloor(D-1)/2\rfloor}(p)\},
 \qquad D\ge2.
\]
The first term comes from the axis. The second uses the
index bound for reflected pairs off it and equals one for $D=2$. Here $K_j(p)$ is the planar order in Theorem~\ref{plane}.
Corollary~\ref{maxiso} shows that for $p$ close to two the first
term is strictly larger for every $D\ge2$. Any order strictly within $1/2$ of
the maximum equals it and forces a single critical point in the
ball. In particular, with constants independent of $D$,
\[
 \begin{aligned}
 2\le p\le2+\epsilon_n&\quad\Longrightarrow\quad
 \sup_X h_X\le D-c_n(p-2)(D-1),\\
 2-\epsilon_n\le p\le2&\quad\Longrightarrow\quad
 \sup_{G,X}h_X\ge D+c_n(2-p)(D-1).
 \end{aligned}
\]
In the first line the bound holds pointwise for each trace. In the
second the supremum also ranges over traces, and one axial critical
point realizes the stated lower bound. See Theorems~\ref{ax}
and~\ref{sharpglobal}. The ingredient for small indices is the
strict sign of the individual derivatives at two in
Proposition~\ref{signall}. For large indices we use
$\partial_d\lambda_k=k/2+O_{n,I}(1)$ on compact intervals of
$d=1/(p-1)$.

\subsection{Main contributions and relation to earlier work}
The complex gradient is central to the planar theory of Iwaniec and Manfredi \cite{IM}. Guo and Kar \cite[Theorem~1.3]{GK} assume a positive lower bound for the weight on compact subsets. This hypothesis fails for $|y|^{n-2}$ across $y=0$. In the open half-plane the logarithmic drift has size $O(1/y)$. Its vertical component
\[
 b_2=-\frac{n-2}{p-1}\frac{\sin^2\theta}{y}
\]
has a sign. Section~3 uses this sign before taking the boundary limit. The resulting trace estimate excludes critical intervals but by itself allows isolated zeros of infinite order. Sections~4 and~5 supply the additional argument.

Kauranen and Siltakoski \cite[Theorem~1.1]{KSi} construct homogeneous solutions with an isolated critical point. Section~\ref{models} uses their phase and amplitude equations with shooting target fixed by the index. The question here is whether the leading term of an arbitrary solution is uniquely determined at the scale selected by its index. The two polar boundary terms in \eqref{comparison} yield the absolute integrability in \eqref{variation}. This fixes a nonzero amplitude in Theorem~\ref{expansion} and excludes a slowly varying factor.

For scaling arguments in Liouville theorems see \cite[Theorems~2.1 and 2.5]{KSZ}. For $p>2$ Oh \cite[Theorem~1.1]{OhAx} obtains the optimal axial exponent and the sharp threshold for affine growth. His estimate (1.5) implies Theorem~\ref{sharp} for $k=1$ in this range by centering at a critical point, halving the outer radius and using the trivial bound for the remaining radii. His first homogeneous model has degree $\nu_1$ by the shooting characterization \eqref{match}. Appendix~\ref{strict} gives an alternative argument for his strict barrier comparison. For the $p$-Poisson problem see Lee and Oh \cite{LO}. For $p>2$ sufficiently close to two, Oh \cite[Theorem~1.3]{Oh} proves quantitative convergence at the sharp planar normalization $r^{K_2(p)}$ without symmetry, where $K_2(p)$ is defined in Theorem~\ref{plane}. By \cite[Theorem~1.1(i)]{OhAx} the first axial degree is strictly greater than that normalization degree. Thus at an axial critical point the limit at the planar scale is zero. Our choice of scale in \eqref{limit} gives a nonzero tangent at every index. Our global statement identifies the leading profile at infinity for every total index. The index argument then yields the uniform estimate at every prescribed index, also for $1<p<2$.

The growth hypothesis in Theorem~\ref{liouville} can be tested on a sequence of pairs $(R_i,2R_i)$ with $R_i\to\infty$ and uniformly bounded ratios $S(2R_i)/S(R_i)$. There is no bound on the gaps between consecutive pairs. Once the full limit has been identified, the same angular operator that gives the local correction singles out a unique axial center at infinity. More precisely, for some $\epsilon>0$ and a unique $b\in\R$,
\begin{equation}\label{introcenter}
 u(X)-u(0)=A_\infty P_K(X-be_1)+O(|X|^{\nu_K-1-\epsilon})
 \qquad(|X|\to\infty).
\end{equation}
See Proposition~\ref{center}. At the other end of the cylinder, conformal invariance gives $\delta=1$ for $p=n$ in Theorem~\ref{mainrate}, as shown in Proposition~\ref{conformal}.

A closely related linearization occurs in Pellegrino and Teixeira \cite[Section~4]{PT}. Their equations (4.2), (4.4), (4.7) and (4.10) give the angular change of logarithmic radius, the block diagonal coefficients, the indicial relation and separation in the transverse variables. We use this reduction for a fixed profile of either parity. Their Theorem A constructs entire approximants with a common homogeneous leading term at infinity. Theorem~\ref{liouville} instead starts from a given axial solution, counts its critical orbits and determines its precise growth from that count. At a finite critical point we locate the adjacent eigenvalue by the meridian index and show that its coefficient can be prescribed in the nonlinear problem.

In the plane Arroyo and Llorente \cite[Proposition~4.1]{AL} obtain a quantitative homogeneous approximation by hodograph methods. In our setting the next power is determined by the first axial indicial degree above the leading degree. The link between integrability of the kernel and rates on cylinders is classical, see Adams and Simon \cite{AS} and the discussion preceding Theorem~2.3 in Choi and Hung \cite{CH}. Their Theorem~2.4 identifies the leading mode of fast solutions under structural assumptions including their (2.6). Our proof works directly with the quasilinear remainder and the line of stationary amplitudes.

\subsection{Guide to the proofs}
The proof of strong continuation ends in Section~\ref{scale}.
The leading profile is identified in Section~\ref{qual}.
The results at infinity and the uniform decay estimates use this
qualitative expansion. The linearized equation is needed for
the second term and for the choice of center in \eqref{introcenter}.
\begin{center}
\small
\begin{tabular}{@{}lll@{}}
\toprule
Result & Subject & Section of proof\\
\midrule
Theorem~\ref{main} & Strong continuation & \ref{scale}\\
Theorem~\ref{expansion} & Unique tangent & \ref{qual}\\
Theorem~\ref{liouville} & Index at infinity & \ref{rigid}\\
Theorem~\ref{sharp} & Uniform decay & \ref{uniform}\\
Theorem~\ref{mainrate} & Second term and realization & \ref{realization}\\
Theorem~\ref{prescribe} & Prescribed critical sets & \ref{construct}\\
Theorem~\ref{ax} & Order versus boundary degree & \ref{axproof}\\
Theorem~\ref{sharpglobal} & Exact maximum in the ball & \ref{construct}\\
Corollary~\ref{maxiso} & Isolation of the maximum & \ref{construct}\\
\bottomrule
\end{tabular}
\end{center}
Section~\ref{outside} proves \eqref{introcenter}. Section~\ref{conseq} gives the nodal consequences and examples.

\subsection{Two normalizations}
There are two distinct compactness questions in the local argument. Set $X_0=0$ and $u(0)=0$ for simplicity. The identity
\[
 \frac{u(rX)}{r^{\nu_k}}
   =\frac{S(r)}{r^{\lambda_k}}\,
     \frac{u(rX)}{rS(r)}
\]
separates them. Normalization by the gradient maximum provides compactness before an exponent has been selected. The preservation of positive degree prevents zeros of the normalized gradient on each compact annulus in the limit. These facts alone leave the scalar factor undetermined. The comparison on the cylinder bounds the total variation of the logarithm of the axial derivative after subtraction of the predicted linear growth. Analytic uniqueness then identifies every limit in the power normalization.

The argument for the second term takes place entirely on annuli. The only zero mode in the axial subspace comes from changing the leading coefficient. On each unit interval in logarithmic radius we minimize over that line. A contradiction argument on the full cylinder gives decay below the first spectral gap. Inversion at two weights on opposite sides of the gap then gives both the endpoint power and its coefficient.

\section{Planar reduction and real targets}
We use the interior gradient estimates for $p$-harmonic functions \cite{Lie}. In particular for $B_{2r}(X)\Subset\Omega$ and some $\gamma=\gamma(n,p)>0$ we have
\begin{equation}\label{holder}
 r^\gamma[\nabla u]_{C^\gamma(B_r(X))}
 \le C(n,p)\sup_{B_{2r}(X)}|\nabla u|.
\end{equation}
This follows by subtracting $u(X)$ and rescaling to a ball with bounded oscillation. Where $\nabla u\ne0$, the flux is locally uniformly elliptic and real analytic. Differentiation by difference quotients, Schauder estimates for the linearized equation and bootstrapping give smoothness there. Analytic elliptic regularity \cite{Mor} gives real analyticity on this same open set.

Extend $V$ evenly in $y$ by restriction of $u$ to a fixed two-plane. Then $V_y(x,0)=0$ and $f=V_x-iV_y$ obeys $f(x,-y)=\overline{f(x,y)}$. On $y>0$ the weak equation, by integration over the suppressed angles, is
\begin{equation}\label{eq}
 \Div(y^m|\nabla V|^{p-2}\nabla V)=0.
\end{equation}
The signed meridian domain is $\{(x,y):(x,ye')\in\Omega\}$ for any fixed unit transverse vector $e'$. The positive meridian domain is its intersection with $y>0$ and is connected. Indeed deleting the axis from $\Omega$ preserves path connectedness by a small polygonal perturbation in codimension at least two, and projection to $(x,|z|)$ is continuous. All disks and rectangles used below have closure in the signed meridian domain unless otherwise indicated.

\begin{lemma}[Real targets off the axis]\label{away}
For every real $a$, either $f\equiv a$ on the positive meridian domain or every zero there of $f-a$ is isolated and has strictly positive winding number. The same holds below the axis. At a zero $\zeta_0$ in the second alternative,
$|f(\zeta)-a|\ge c|\zeta-\zeta_0|^L$ locally for some $c,L>0$.
\end{lemma}
\begin{proof}
Work on a relatively compact disk in the upper meridian domain, use planar coordinates $(y_1,y_2)=(x,y)$, and put $w=y^m$, $s=|\nabla V|$, $b=\nabla\log w$. On $\{s>0\}$ the function is analytic. At each noncritical point use an orthonormal frame whose first vector is $\nabla V/s$. Write the entries of the Hessian as $A,B,B,C$ in that frame. Then
\[
 \lambda A+C=-b\cdot\nabla V,\qquad \lambda=p-1.
\]
In particular
$-\det D^2V=\lambda A^2+B^2+A\, b\cdot\nabla V\ge\lambda A^2/2+B^2-C_1s^2$. Using also $C^2\le2\lambda^2 A^2+2|b|^2s^2$ gives constants $c_1,C_2>0$ with
\begin{equation}\label{det}
 c_1|D^2V|^2\le-\det D^2V+C_2s^2 .
\end{equation}

Take a smooth nondecreasing cutoff $\chi=\chi_\eps(s)$ vanishing for $s\le\eps$, equal to one for $s\ge2\eps$, with $0\le\chi^\prime\le C/\eps$. Then $G=\chi(s)\nabla V$ is locally $W^{1,2}$ on the whole disk. On $\{s>0\}$ put $J=\chi(\chi+s\chi')$. Differentiation gives
$\det DG=J\det D^2V$, $|DG|\le(\chi+s\chi')|D^2V|$ and $|G|\le\chi s$. Thus $|G||DG|\le Js|D^2V|$, with $J$ bounded independently of $\eps$. For a compactly supported smooth $\zeta$, integrate \eqref{det} with weight $\zeta^2J$. The identity
\[
 \det DG=\partial_1(G_1\partial_2G_2)-\partial_2(G_1\partial_1G_2)
\]
holds in distributions by approximation in $W^{1,2}$. Hence
\[
 c_1\int\zeta^2J|D^2V|^2\le
 2\int |\zeta||\nabla\zeta|Js|D^2V|+C_2\int\zeta^2Js^2 .
\]
Hessian integrands here are taken as zero on the critical set. Absorbing half of the weighted Hessian term gives
\[
 \int\zeta^2 J|D^2V|^2
 \le C\int(|\nabla\zeta|^2+\zeta^2)s^2.
\]
Fatou's lemma applies since $J\to1$ wherever $s>0$. Thus $DG$ converges locally in $L^2$ to the Hessian extended by zero, by domination with $C|D^2V|{\bf1}_{\{s>0\}}$. This proves $V\in W^{2,2}_{\loc}$ across the critical set.

Write $\zeta=y_1+i y_2$, $f=V_{y_1}-iV_{y_2}$ and $\partial_\zeta=(\partial_1-i\partial_2)/2$, $\partial_{\bar\zeta}=(\partial_1+i\partial_2)/2$. At noncritical points with gradient direction $(\cos\alpha,\sin\alpha)$,
\[
 f_{\bar\zeta}=\Delta V/2,\qquad A=f_{\bar\zeta}+\operatorname{Re}(e^{2i\alpha}f_\zeta).
\]
Equation \eqref{eq} reads
\[
 p f_{\bar\zeta}+(p-2)\operatorname{Re}(e^{2i\alpha}f_\zeta)
      =-(m/y)V_y .
\]
On the critical set both derivatives of $f$ are zero almost everywhere by the Hessian argument above. Since $|\operatorname{Im}(f-a)|=|V_y|$ for real $a$, the function $F=f-a$ satisfies almost everywhere on the disk
\[
 |F_{\bar\zeta}|\le\frac{|p-2|}{p}|F_\zeta|+\frac{m}{py}|F|.
\]
Here $|p-2|/p<1$ and the coefficient of $|F|$ is bounded on this disk. Put $k_0=|p-2|/p$ and $C_3=\sup m/(py)$ on this disk. Split $F_{\bar\zeta}$ in its own complex direction into a part of magnitude $\min(|F_{\bar\zeta}|,k_0|F_\zeta|)$ and the remainder. Dividing by $F_\zeta$ and $F$, respectively, with zero quotients when the denominator vanishes, gives $F_{\bar\zeta}=\mu F_\zeta+\nu F$ with $|\mu|\le k_0$, $|\nu|\le C_3$.

For clarity we recall the similarity argument used in \cite[proof of Theorem~3.1]{GK}. Extend $\mu,\nu$ by zero. Let $\mathcal S$ be the Beurling transform and $\mathcal C$ the Cauchy transform normalized by $\partial_{\bar\zeta}\mathcal C h=h$, $\partial_\zeta\mathcal C h=\mathcal S h$. Since $\mathcal S$ is an $L^2$ isometry and bounded on $L^4$, interpolation gives $q>2$ with $k_0\|\mathcal S\|_{L^q\to L^q}<1$. Solve $h=(I-\mu\mathcal S)^{-1}\nu$ by a Neumann series. Then $h$ has compact support and $\psi=\mathcal C h$ is locally $W^{1,q}$ and continuous. Since $\psi_{\bar\zeta}-\mu\psi_\zeta=h-\mu\mathcal S h=\nu$ and $F$ is locally bounded, the product $e^{-\psi}F$ is locally $W^{1,2}$ and satisfies
\[
 (\partial_{\bar\zeta}-\mu\partial_\zeta)(e^{-\psi}F)
 =e^{-\psi}\left(F_{\bar\zeta}-\mu F_\zeta-\nu F\right)=0 .
\]

By Stoilow factorization \cite{AIM,AFGKK}, $F=e^\psi(H\circ\varphi)$ with $\varphi$ orientation-preserving quasiconformal and $H$ holomorphic, possibly constant. The exponential has winding zero on each small circle. The index at an isolated zero therefore equals the positive holomorphic multiplicity. The claimed power bound follows from the local H\"older continuity of $\varphi^{-1}$ and local boundedness of $e^{-\psi}$. If $F$ vanishes on an open set, factorization propagates this along overlapping disks. Conjugation of both source and target preserves the index below the axis.

Indeed, for a zero of $H$ of order $l$ at $\varphi(\zeta_0)$ the two estimates used here are
\[
 |F(\zeta)|\ge c|\varphi(\zeta)-\varphi(\zeta_0)|^l,\qquad
 |\zeta-\zeta_0|\le C|\varphi(\zeta)-\varphi(\zeta_0)|^\alpha ,
\]
where $\alpha>0$ is a local H\"older exponent for the inverse map. Hence $L=l/\alpha$ is admissible.
\end{proof}
The fact that $a$ is real is essential in the estimate of $V_y$. We do not subtract a linear function from the solution in the nonlinear equation.

\begin{remark}[Two uses of the same factorization]
For the logarithmic identity it suffices to take $a=0$. On a disk with only one critical point $z_0$, the lower power bound and local boundedness imply
\[
 -C-L|\log|\zeta-z_0||\le \log|f(\zeta)|\le C.
\]
For the degree argument the target must instead move along the real axis. At a preimage of a nonzero real number, the leading term of the factorization may still have multiplicity greater than one. The degree will count that preimage with positive weight, without any requirement that the full Jacobian be nonzero.
\end{remark}

\section{A logarithmic identity with signed drift}
In Sections~3--5 we assume $u$ is nonconstant. All sums below are local to the open half-plane until a trace estimate has been proved.
Write $s=|f|$ and, locally off its zeros, $f=s e^{i\theta}$, $\ell=\log s$.
Set
\[
 e=(\cos\theta,-\sin\theta),\quad e^\perp=(\sin\theta,\cos\theta),
 \quad \mathcal R(v_1,v_2)=(v_2,-v_1),\quad d=(p-1)^{-1}.
\]
Thus $\nabla V=s e$. Curl freeness and \eqref{eq}, respectively, give
\[
 e^\perp\cdot\nabla\ell=-e\cdot\nabla\theta,\qquad
 (p-1)e\cdot\nabla\ell=e^\perp\cdot\nabla\theta+m\sin\theta/y .
\]
Resolving in this frame yields
\begin{equation}\label{axisgrad}
 \nabla\ell=B(\theta)\mathcal R\nabla\theta+b,\quad
 B=I+(d-1)e\otimes e,\quad
 b=\frac{md}{y}(\sin\theta\cos\theta,-\sin^2\theta).
\end{equation}
In particular $|b|\le md/y$ and $b_2\le0$ on $y>0$.
The mean of $B$ over a period is $c_p I$, $c_p=(1+d)/2$.
The matrix
\[
 T(t)=\int_0^t (B(v)-c_p I)\mathcal R\,\dd v
 =\frac{d-1}{4}
 \begin{pmatrix}1-\cos(2t)&\sin(2t)\\ \sin(2t)&\cos(2t)-1\end{pmatrix}
\]
is bounded and $\pi$-periodic. With $(\Div T)_i=\sum_j\partial_j T_{ij}$,
\begin{equation}\label{split}
 \nabla\ell=c_p\mathcal R\nabla\theta+\Div T(\theta)+b .
\end{equation}
Unlike a phase lift, $T(\theta)$ is single valued even around a zero.
\begin{lemma}[Distributional logarithmic identity]\label{log}
In distributions on the open upper meridian domain,
\[
 \Delta\ell=\sum_{i,j}\partial_i\partial_j T_{ij}(\theta)
       +\Div b+2\pi c_p\sum_{f(a)=0}\operatorname{ind}_a(f)\,\delta_a .
\]
\end{lemma}
\begin{proof}
On any local branch $\Div(\mathcal R\nabla\theta)=0$. This gives the identity away from zeros. The vector $\nabla\theta$ in this argument is the derivative of local branches, with no derivative across a branch cut.
Near one zero $a$, Lemma~\ref{away} gives $|\ell|\le C(1+|\log|\zeta-a||)$.
Assign arbitrary bounded values to $T$ at zeros and set $b=0$ there.
The distribution obtained by subtracting the first two terms on the right from $\Delta\ell$ is supported locally at $a$. It annihilates each test $\phi$ vanishing at $a$. Indeed multiply $\phi$ by a cutoff supported in $B_{2h}(a)$ and equal to one on $B_h(a)$, without changing its pairing. The resulting first and second derivatives are $O(1)$ and $O(h^{-1})$, giving an error $O(h(1+|\log h|))$.

In more detail, for $\phi(a)=0$ and a cutoff $\chi_h$ as above,
\[
 \left|\int\ell\,\Delta(\chi_h\phi)\right|
 \le Ch^{-1}\int_0^{2h}(1+|\log r|)r\dd r .
\]
The two remaining integrals are $O(h)$ and $O(h^2)$ since $T$ and $b$ are bounded locally in the open half-plane. Thus the residual distribution depends only on the value of the test at the center.

For a radial cutoff $\chi$ equal to one near $a$ and supported in the small disk the pairing equals
$-c_p\int\mathcal R\nabla\theta\cdot\nabla\chi$ by \eqref{split} on the support of $\nabla\chi$. On positively oriented circles the normal component of $\mathcal R\nabla\theta$ is the tangential derivative of the phase. Integration in the radius gives $2\pi c_p\operatorname{ind}_a(f)$, with positive sign.
\end{proof}

\subsection{An estimate down to the axis}
\begin{proposition}[Logarithmic trace estimate]\label{trace}
For nonconstant $u$, on each compact axial interval in the domain, $\log |V_x(x,0)|$ is locally integrable, with $\log 0=-\infty$ in the extended sense. In particular no open subinterval consists entirely of critical points.
\end{proposition}
\begin{proof}
Use a rectangle with a slightly larger closed rectangle in the signed meridian domain. Write the smaller one as $(-a,a)\times[0,2h]$ after translation, and set $L=\log(K/s)\ge0$, where $K>\sup s$ on a slightly larger rectangle. For each nonnegative smooth test $\phi$ compactly supported above the axis, Lemma~\ref{log} yields
\begin{equation}\label{ineq}
 \int L\Delta\phi\le -\int T:D^2\phi+\int b\cdot\nabla\phi .
\end{equation}
Let $\lambda=\pi/(2a)$ and extend $\eta(x)=\cos(\lambda x)$ on $[-a,a]$ by zero. Then $\eta''+\lambda^2\eta=\lambda(\delta_{-a}+\delta_a)$. Smooth $\eta$ by a nonnegative mollifier of radius $\eps$ to obtain $\eta_\eps$. Its second derivative has uniformly bounded $L^1$ norm and $\eta_\eps''+\lambda^2\eta_\eps\ge0$.

For $0<t<h/2$ let $\chi$ be a fixed nonnegative smooth cutoff equal to one below $h$ and zero above $3h/2$. Use
\[
 g_t(y)=\chi(y)\frac{\sinh(\lambda(y-t)_+)}{\lambda}.
\]
On $y<h$ one has $g_t''-\lambda^2g_t=\delta_t$ and $g_t'\ge0$.
Convolve $g_t$ with a nonnegative smooth mollifier $\rho_\sigma$ of radius $\sigma<\min(t/2,h/8)$, obtaining $g$. Then
\[
 g''-\lambda^2 g=\rho_\sigma(y-t)+E,\qquad
 |E|\le C\,{\bf1}_{[7h/8,\,13h/8]} .
\]
Also $g'\ge0$ below $7h/8$, $0\le g\le Cy$ for $y>0$, and
$\|g'\|_\infty+\|g''\|_1\le C$ uniformly. These assertions follow from the single unit jump in $g_t'$ at $t$ and bounded derivatives on either side.

For example, $\|\eta_\eps''\|_1\le 2\lambda+\lambda^2\|\eta\|_1$ follows by convolving the signed measure. Also $g_t''$ is a unit atom plus a function bounded uniformly in $t$ on a fixed interval. Convolution gives the claimed $L^1$ bound without a factor $\sigma^{-1}$. These two estimates allow both regularizations to approach the boundary independently subject to the restriction on $\sigma$.

Take $\phi=\eta_\eps g$ in \eqref{ineq}. The decomposition
\[
 \Delta\phi=(\eta_\eps''+\lambda^2\eta_\eps)g
       +\eta_\eps(\rho_\sigma(y-t)+E)
\]
bounds the left side from below by $\int L\eta_\eps\rho_\sigma(y-t)-C$, since $L$ is integrable on the fixed upper strip. Indeed the two terms in $(\eta_\eps''+\lambda^2\eta_\eps)g$ combine into a nonnegative function, and the support of $E$ stays away from $y=0$. The tensor term is uniformly bounded by $\|T\|_\infty\|D^2\phi\|_1$. For the mixed derivative use $\|\eta_\eps'\|_1\|g'\|_1\le C$. Since $g$ vanishes for $y<t-\sigma$ and has bounded derivative, $|b_1|g\le C$, which controls the horizontal term after integration against $|\eta_\eps'|$. The vertical drift satisfies $b_2\eta_\eps g'\le0$ below $7h/8$ and is bounded above elsewhere. Thus
\[
 \int L\eta_\eps\rho_\sigma(y-t)\,\dd x\,\dd y\le C
\]
independently of all three parameters. Fix $\eps$ small so $\eta_\eps\ge1/2$ on $[-a/2,a/2]$. Choose $\sigma=t/4$ and substitute $y=t+\sigma v$. For each $|v|<1$ the integrand $L(x,t+\sigma v)$ tends to $\log(K/|V_x(x,0)|)$ in the extended sense. Fatou's lemma in $(x,v)$ with the fixed weight $\eta_\eps(x)\rho(v)$ gives
\[
 \int_{-a/2}^{a/2}\log\frac{K}{|V_x(x,0)|}\,\dd x\le 2C.
\]
A finite covering gives the result on each compact interval.
In fact, keeping the favorable vertical term on the left yields
\[
 \int_{-a/2}^{a/2}\int_0^{h/2}\frac{\sin^2\theta}{y}\,\dd y\,\dd x<\infty .
\]
Indeed $g'\ge1$ for $t+\sigma<y<h/2$ by convolution of the hyperbolic cosine there. The bound is uniform as $t\downarrow0$. This controls $b_2$ without assuming integrability of $b_1$ up to the axis.
\end{proof}
\section{Degree at real targets}
\begin{proposition}[Isolation and positivity on the axis]\label{isolated}
For nonconstant $u$, every axial zero of $f$ is isolated in the signed meridian plane and has strictly positive index.
\end{proposition}
\begin{proof}
Center coordinates at an axial zero. No isolation on the axis is assumed.  Nonconstancy excludes $f\equiv0$ in the upper half-plane of the domain. Continuity at the center excludes $f\equiv a$ there for every nonzero $a$. Choose a small disk $D$ centered there with $f\ne0$ on $\partial D$. Indeed Proposition~\ref{trace} excludes only a null set of radii at the two axial endpoints, and the off-axis zeros are countable by Lemma~\ref{away}. Let $D_0=\deg(f,D,0)$ be the real planar Brouwer degree. For every real $a$ with $0<|a|<\min_{\partial D}|f|$ we have $\deg(f,D,a)=D_0$.

Restrict to $a$ that are regular values of $x\mapsto V_x(x,0)$ on the open part of the diameter where this function is nonzero. These values have full measure by the one-dimensional Sard theorem on that open set, where $u$ is smooth. This does not require differentiability of the trace at any zero of the gradient. At an axial preimage of $a$ we have $V_{xy}=0$ and
\[
 (p-1)V_{xx}+(n-1)V_{yy}=0.
\]
Indeed the transverse Hessian is scalar by invariance and the gradient is axial. Writing $g(x)=V_x(x,0)$, we obtain
\[
 \det Df=V_{xy}^2-V_{xx}V_{yy}
 =\frac{p-1}{n-1}\,g'(x)^2>0 .
\]

For every off-axis preimage of the same $a$, Lemma~\ref{away} gives isolation and positive local degree, including when $Df$ is singular. No regular value assumption on the full planar map is needed.

The preimage of each such $a$ is compact in $D$ and discrete, hence finite. Additivity gives
\begin{equation}\label{count}
 \#\{f=a\text{ in }D\}\le D_0 .
\end{equation}
Here even a target with empty preimage would give $D_0=0$ by the degree formula. In particular $D_0\ge0$. We never use additivity over a possibly infinite zero set at target zero. For clarity, if $I$ is the open diameter and $g=V_x(\cdot,0)$, the exceptional values are contained in
\[
 \{0\}\cup g\big(\{x\in I:g(x)\ne0,\ g'(x)=0\}\big).
\]
Cover $\{g\ne0\}$ by countably many compact subintervals of its interior. Sard's theorem on these intervals leaves a full measure set of targets in each sufficiently short interval on either side of zero. This permits a common choice for any finite list of constraints below.

Any finite collection of distinct off-axis zeros of $f$ in $D$ has disjoint small closed neighborhoods in $D$ with positive degree at zero by Lemma~\ref{away}. The minimum of $|f|$ over all their boundaries is positive. One admissible $a$ below this minimum in modulus has a preimage in every neighborhood. Thus there are at most $D_0$ off-axis zeros.

On the open diameter consider the components of $\{g>0\}$. Each has at least one endpoint with zero value inside the diameter because the center is a zero. Given any finite collection, choose one positive value in each component and a common admissible $a>0$ smaller than all these values. The intermediate value theorem and \eqref{count} bound their number by $D_0$. The same argument with $a<0$ gives, writing $\#\pi_0$ for the number of components,
\[
 \#\pi_0\{g>0\}\le D_0,\qquad \#\pi_0\{g<0\}\le D_0 .
\] The complement of finitely many intervals in the diameter is a finite union of intervals and points. By Proposition~\ref{trace} it contains no interval of positive length. The axial zero set is therefore finite in $D$ as well.

Repeat the degree count on a smaller disk with the center as its only zero. As before take the target smaller in magnitude than the minimum of $|f|$ on the new boundary. On the positive half of the diameter $V_x$ has fixed nonzero sign and tends to zero at the center. A small regular value of that sign is attained. Thus the local degree is at least one. This also proves local finiteness in the signed meridian, since the critical set is relatively closed there.
\end{proof}

\subsection{Boundedness of the phase}
Shrink the disk at an axial zero so its closure contains no other zero. In the simply connected upper half-disk $D_R^+=\{x^2+y^2<R^2,\ y>0\}$ fix a continuous phase lift $\theta$. It extends continuously to the closed semicircle of radius $R$, including the two endpoints. Indeed near each point of that arc the image lies in a disk avoiding zero. A local argument differs from the lift by a single multiple of $2\pi$ on the connected intersection with $D_R^+$.
\begin{lemma}[Bounded phase lift]\label{phase}
The lift $\theta$ is bounded throughout $D_R^+$.
\end{lemma}
\begin{proof}
Every connected component $G$ of $\{V_y\ne0\}$ in $D_R^+$ meets the outer semicircle in its closure at a point where $V_y\ne0$. Indeed on the upper half-disk put
\[
 A=y^m s^{p-2}(I+(p-2)e\otimes e).
\]
Differentiating \eqref{eq} with respect to $y$ and using \eqref{eq} once more gives
\[
 \Div(A\nabla V_y)-m y^{m-2}s^{p-2}V_y=0 .
\]
Indeed, writing $F=y^m s^{p-2}\nabla V$, we have
\[
 \partial_y F=A\nabla V_y+\frac m y F,\qquad
 \Div\left(\frac m y F\right)=-\frac m{y^2}F_2 .
\] If $|V_y|$ vanished on the whole boundary of $G$, it would attain a positive maximum in $G$, since $V_y$ is continuous up to the axis and zero on it. At that point the equation for the fixed sign of $V_y$ contradicts positive definiteness of $A$ and $m>0$.

On $G$, the phase stays in one interval $(j\pi,(j+1)\pi)$ since $\sin\theta=-V_y/s$. This interval meets the bounded phase range on the outer semicircle by the preceding argument. Thus $|\theta|\le\max_{\text{outer arc}}|\theta|+\pi$ on these components. Their union is dense. Otherwise on a small open disk $V_y=0$ and \eqref{eq} makes $V_x$ a nonzero constant $a$. By Lemma~\ref{away} this forces $f\equiv a$ above the axis, impossible by continuity at the center. Continuity concludes the proof.
\end{proof}

\section{Strong unique continuation and doubling}\label{scale}
Center at an axial zero, put $u(0)=0$ and choose $R$ as above. The bounded lift in Lemma~\ref{phase} allows us to write
\begin{equation}\label{Q}
 \nabla\ell=\Div Q+b,\qquad
 Q=c_p\theta\mathcal R+T(\theta),\qquad \|Q\|_\infty<\infty .
\end{equation}
Only the upper half-disk is involved. Fix a nonnegative smooth kernel $\psi$ of integral one supported in the planar unit ball. Write
\[
 L(P,h)=\int\psi(\xi)\ell(P+h\xi)\,\dd\xi,\qquad
 G(r)=\exp L((0,r/2),r/8),\quad S(r)=\max_{\overline B_r}|\nabla u|.
\]
Here $P=(x,y)$ is a meridian point and $S$ is taken in space. The constants in this section can depend on the solution and the chosen neighborhood unless otherwise indicated.

\begin{lemma}[Moving logarithmic averages]\label{move}
If $0<h\le y/2$ and $B_h(P)\Subset D_R^+$, then
\[
 |\nabla_P L|+|\partial_h L|\le C/h .
\]
Consequently $|r(\log G)'(r)|\le C$.
\end{lemma}
\begin{proof}
For $w=\psi$ or $w=\xi_i\psi$, integration by parts in \eqref{Q} gives
\[
 \int w\,\partial_i\ell(P+h\xi)\,\dd\xi
 =-\frac1h\sum_j\int \partial_jw\,Q_{ij}(P+h\xi)\,\dd\xi
   +\int w\,b_i(P+h\xi)\,\dd\xi .
\]
The first choice gives $\partial_{P_i}L$ and the sum over $i$ in the second gives $\partial_hL$. On the support, $|b|\le md/(y-h)\le md/h$. Applying the chain rule gives the bound for $G$.

\end{proof}

\begin{lemma}[From gradient size to oscillation]\label{transfer}
In every dimension $n\ge2$, for every $p$-harmonic function in a neighborhood of $\overline B_r(X_0)$, without any symmetry assumption,
\[
 r^{n+2}\max_{\overline B_{r/2}(X_0)}|\nabla u|^2
 \le C(n,p)\inf_{a\in\R}\int_{B_r(X_0)}|u-a|^2\,\dd X .
\]
\end{lemma}
\begin{proof}
Assume the maximum on the left is positive. Put $\kappa=1+n/2$ and maximize
$(r-|X-X_0|)^\kappa|\nabla u(X)|$ on $\overline B_r(X_0)$ at $Y$. Set $\delta=r-|Y-X_0|$ and $s=|\nabla u(Y)|$. On $B_{\delta/2}(Y)$ we have $|\nabla u|\le2^\kappa s$. By \eqref{holder} with inner radius $\delta/4$ there is $\tau=\tau(n,p)\in(0,1/4)$ such that
\[
 \partial_e u\ge s/2\quad\text{on }B_{\tau\delta}(Y),
 \qquad e=\nabla u(Y)/s .
\]
For $\zeta\ge0$ smooth of integral one supported in $B_1$, test this inequality with $\zeta((X-Y)/(\tau\delta))$. Integration by parts and Cauchy--Schwarz give
\[
 \tfrac12s(\tau\delta)^n
 \le (\tau\delta)^{n/2-1}\|\nabla\zeta\|_2
       \|u-a\|_{L^2(B_r(X_0))}.
\]
The maximizing property bounds $(r/2)^\kappa\max_{\overline B_{r/2}}|\nabla u|$ by $\delta^\kappa s$. Squaring proves the estimate.
\end{proof}

\begin{proof}[Proof of Theorem~\ref{main}]
Assume that $u$ is nonconstant. We shall prove that for every $X_0\in\Omega$ there are $c,r_0,M>0$, independent of $a$, such that
\begin{equation}\label{lower}
 \int_{B_r(X_0)}|u-a|^2\,\dd X\ge c r^M
 \qquad(0<r<r_0,\ a\in\R).
\end{equation}

First let $X_0$ be an axial critical point and translate it to zero. Proposition~\ref{isolated} and Lemma~\ref{phase} allow us to apply Lemma~\ref{move}. Fix $r_*>0$ sufficiently small. For $0<s<r_*$,
\[
 \left|\log\frac{G(s)}{G(r_*)}\right|
 \le\int_s^{r_*}|(\log G)'(t)|\,\dd t
 \le C\log\frac{r_*}{s}.
\]
The support of the averaging kernel lies in $B_{5s/8}^+$. Hence
\[
 S(r/2)\ge G(r/2)\ge G(r_*)\left(\frac{r}{2r_*}\right)^C.
\]
In the axial case the average at $s=r/2$ is bounded above by the maximum on the closed ball of radius $5r/16$, strictly inside $B_{r/2}(X_0)$. At an off-axis critical point apply Lemma~\ref{away} with target zero at $X_0+(r/3)e_1$. At a regular point use $X_0$ itself. Thus in every case, for suitable $c_0>0$ and $C\ge\gamma$,
\[
 \exists\,X_r\in B_{r/2}(X_0)\qquad
 |\nabla u(X_r)|\ge c_0r^C .
\]

Lemma~\ref{transfer} gives \eqref{lower} with $M=n+2+2C$. The vanishing hypothesis in \eqref{infinite} with $N=M$ would give
\[
 0<c\le r^{-M}\int_{B_r(X_0)}|u-a|^2\,\dd X\longrightarrow0 .
\]
Thus $u$ is constant. For $u\equiv b$, taking $N=n$ gives $|B_1||b-a|^2=0$, hence $b=a$.
\end{proof}

\subsection{Doubling and compactness at axial critical points}
To identify the leading term we need estimates on entire annuli. We first compare the moving averages with $G$. There exist $B,C>0$ such that for $0<r<R/10$, $|P|\le3r$, $0<h\le\min(r,y/2)$,
\begin{equation}\label{chain}
 \exp L(P,h)\le C G(r)(r/h)^B.
\end{equation}

For the comparison, move the center vertically from $(x,y)$ to $(x,y+2(r-h))$ while increasing the radius from $h$ to $r$ at half the vertical speed. The height stays at least twice the radius. The cost is at most $3C\log(r/h)$. At radius $r$ move on a straight segment to $(0,4r)$ at cost $O(1)$. Then decrease the height to $r/2$ with radius one quarter of the height. The last cost is bounded by $5C\log 8$. On the first two segments the center has norm at most $5r$ and the radius is at most $r$. On the last segment the ball lies within distance $5r$ of the origin. The height is always at least twice the radius. Thus all these closed balls stay in $D_R^+$. Exponentiation gives \eqref{chain}.

\begin{proposition}[Doubling]\label{doubling}
For all small $r$,
\begin{equation}\label{doub}
 G(r)\le S(r)\le S(2r)\le C G(r).
\end{equation}
\end{proposition}
\begin{proof}
The first inequality follows from the support of the kernel. Choose $B$ as in \eqref{chain} and maximize
\[
 (3r-|X|)^B|\nabla u(X)|
\]
on $\overline B_{3r}$. Let $X_*$ be a maximizing point, $\delta=3r-|X_*|$ and $s_*=|\nabla u(X_*)|>0$. On $B_{\delta/2}(X_*)$ the gradient is bounded by $2^B s_*$. Apply \eqref{holder} at $X_*$ with inner radius $\delta/4$. The variation on $B_{\tau\delta}(X_*)$ is at most $C(n,p)(4\tau)^\gamma 2^B s_*$. We can choose $\tau\in(0,1/16)$ independent of $r$ such that $|\nabla u|\ge s_*/2$ on $B_{\tau\delta}(X_*)$.

Write $P_*=(x_*,|z_*|)$. Put $h=\tau\delta/4$ and $P=P_*+(0,2h)$. Each point in $B_h(P)$ lifts along the direction of $z_*$ (any direction if $z_*=0$) to a point within $3h$ of $X_*$. Also $|P|\le3r$, $h\le r$ and $P_2\ge2h$. Thus
\[
 s_*/2\le\exp L(P,h)\le C G(r)(r/h)^B .
\]
The maximizing property now gives $r^B S(2r)\le\delta^B s_*\le C' r^B G(r)$. Choosing the power in the maximum before choosing $\tau$ avoids any dependence of $B$ on the maximizing ball.
\end{proof}

\begin{proposition}[Compactness and nondegeneracy]\label{compact}
At the centered axial critical point, with $u(0)=0$, set
\[
 u_r(X)=\frac{u(rX)}{r S(r)} .
\]
Every sequence $r\downarrow0$ has a subsequence converging in $C^1_{\loc}(\R^n)$ to a nonconstant entire $p$-harmonic function with the origin as its only critical point. The convergence is smooth on compact subsets away from zero. In particular for each $0<a<b<\infty$ there is $r_0=r_0(u,a,b)>0$ such that for $0<r<r_0$,
\begin{equation}\label{ann}
 \inf_{a\le|X|\le b}|\nabla u_r|\ge c_{u,a,b}>0,\qquad
 \|u_r\|_{C^j(\{a\le|X|\le b\})}\le C_{u,a,b,j}\quad(j\ge1).
\end{equation}
\end{proposition}
\begin{proof}
Iteration of \eqref{doub} bounds the gradients on each fixed ball. Since $u_r(0)=0$, \eqref{holder} and a diagonal argument give local $C^1$ convergence along a subsequence. The weak equation passes to the limit by continuity of the flux at zero. The limit has maximum gradient one on $\overline B_1$ and zero gradient at the origin.

If its gradient vanished elsewhere, take a small meridian disk around such a point excluding zero. By Lemma~\ref{away} and Proposition~\ref{isolated} its boundary can be chosen free of zeros with positive degree inside. The boundary minimum of the limiting gradient magnitude is positive. Uniform convergence there gives a straight-line homotopy avoiding zero, preserving the degree and forcing a zero of the approximating gradient. This contradicts isolation in the original coordinates. This step uses positivity at axial zeros as well as at off-axis critical orbits.

In detail, for any compact annulus $A_{a,b}$ a sequence of putative zeros $X_j$ of $\nabla u_{r_j}$ there would give critical points $r_jX_j$ with
\[
 0<a r_j\le |r_jX_j|\le b r_j\longrightarrow0.
\]
Their projections into the signed meridian would contradict Proposition~\ref{isolated}. The same contradiction applies to the zeros forced by a disk around an off-center zero of a limit, by enclosing the disk in a slightly larger annulus.

Failure of the first estimate in \eqref{ann} would contradict this conclusion by compactness. Apply this lower bound first on $a/2\le |X|\le 2b$. There the equation is uniformly elliptic with gradients in a fixed compact subset of $\R^n\setminus\{0\}$. Interior Schauder estimates and bootstrapping give the remaining claims.

The dependence on the solution matters. For the models $P_j$ constructed below, the normalized gradient has maximum $2^{-\lambda_j}$ on the sphere of radius $1/2$ at every scale. This tends to zero as $j\to\infty$.
\end{proof}

\section{Stationary phases and their winding numbers}\label{models}
Use meridian polar coordinates $x=r\cos\phi$, $y=r\sin\phi$, $t=\log r$ and $0\le\phi\le\pi$. Write $\alpha=\theta+\phi$, so that the gradient in the polar frame is $s(\cos\alpha,-\sin\alpha)$. Introduce
\[
 a(\alpha)=\sin^2\alpha+d\cos^2\alpha,\quad
 c(\alpha)=(1-d)\sin\alpha\cos\alpha,\quad
 e_0(\alpha)=\cos^2\alpha+d\sin^2\alpha .
\]
In this frame the matrix $B$ has rows $(a,c)$ and $(c,e_0)$.
Indeed $r\mathcal R\nabla\theta$ in this frame is $(\theta_\phi,-\theta_t)$ and $rb$ is $md\sin\theta(\cos\alpha,-\sin\alpha)/\sin\phi$. Thus \eqref{axisgrad} becomes
\begin{align}
 \ell_t&=a\theta_\phi-c\theta_t+
 md\,\frac{\sin\theta\cos\alpha}{\sin\phi},\label{rad}\\
 \ell_\phi&=c\theta_\phi-e_0\theta_t-
 md\,\frac{\sin\theta\sin\alpha}{\sin\phi}.\label{tan}
\end{align}
These equations are equivalent to curl freeness and the weighted divergence equation wherever the field is nonzero and $0<\phi<\pi$.

\subsection{Shooting from the positive axis}
For a homogeneous model set $\ell=\lambda t+q(\phi)$ and $\theta=\theta(\phi)$ with $\theta(0)=0$. The radial equation is equivalent to
\begin{equation}\label{ode}
 a(\alpha)\alpha'=\lambda+\sin^2\alpha+(m+1)d\cos^2\alpha
                 -md\cot\phi\,\sin\alpha\cos\alpha,\qquad \alpha(0)=0 .
\end{equation}
This is precisely the phase equation in \cite[(2.4), Lemmas~2.1--2.2]{KSi}. Multiplying by $p-1$ gives denominator $\cos^2\alpha+(p-1)\sin^2\alpha$ and numerator
\[
 (p-1)(1+\lambda)+(n-p)\cos^2\alpha
       -(n-2)\cot\phi\sin\alpha\cos\alpha .
\]
Their homogeneity parameter is $1+\lambda$. Their first nonaffine target is $\alpha(\pi/2)=\pi$. We recall the argument for completeness and match both parities with the meridian degree. For half-period matching with zero values at the equator, the problem is also one of homogeneous Dirichlet modes on a cone. See \cite{ALV} for the positive cone problem and \cite{KK} on higher modes. We make no priority claim for shooting or for the asymptotic estimate \eqref{large}.

\begin{lemma}[Shooting from the pole]\label{shoot}
For each $\lambda\ge0$ there is exactly one solution of \eqref{ode} on $[0,\pi/2]$ that is $C^1$ up to zero. It satisfies
\[
 \alpha'(0)=1+\frac{\lambda}{d(m+1)} .
\]
The map $\lambda\mapsto\alpha_\lambda(\pi/2)$ is continuous and strictly increasing from $\pi/2$ to infinity.
\end{lemma}
\begin{proof}
Set $\alpha(\phi)=\phi v(\phi)$ and denote the right side of \eqref{ode} divided by $a$ by $F(\phi,\alpha;\lambda)$. Since $\phi\cot\phi$ extends smoothly and evenly across zero, for bounded $v$ one has
\[
 F(\phi,\phi v;\lambda)=m+1+\lambda/d-mv+\phi^2 E(\phi,v;\lambda)
\]
with smooth $E$ locally at the pole. Put $v_0=1+\lambda/(d(m+1))$. The equation for bounded $v$ is
\[
 v(\phi)=v_0+\phi^{-m-1}\int_0^\phi \tau^{m+2} E(\tau,v(\tau);\lambda)\,\dd\tau .
\]
On the closed unit ball about $v_0$ in the uniform norm on $[0,h]$ the correction and its Lipschitz constant are $O(h^2)$, locally uniformly in $\lambda$. Contraction gives existence and continuous dependence. Any $C^1$ branch has bounded $v$, and integration from zero gives the same formula, hence uniqueness. The original equation gives $\alpha'\to v_0$. Away from zero the vector field is smooth and bounded on compact $\phi$-intervals uniformly in $\alpha$ for fixed $\lambda$, so continuation to the equator is automatic.

For $\lambda=0$ the solution is $\alpha=\phi$. Larger parameters start with strictly larger slope, and at any first contact the difference of derivatives would be strictly positive by \eqref{ode}. Finally on $[\pi/4,\pi/2]$ the last term is bounded independently of $\lambda$ and $\alpha$, so $\alpha'\ge c\lambda-C$ for large $\lambda$. This proves the assertion.
\end{proof}

Define $\lambda_k$ for integers $k\ge0$ by
\begin{equation}\label{match}
 \alpha_{\lambda_k}(\pi/2)=(k+1)\pi/2 .
\end{equation}
In particular $\lambda_0=0$. On the second half reflect by
$\alpha(\pi-\phi)=(k+1)\pi-\alpha(\phi)$. This solves the same equation, with matching derivative at the equator, hence is smooth there. Set $\Theta_k=\alpha-\phi$. It has endpoints $0,k\pi$. Define $q_k(0)=0$ and
\begin{equation}\label{amp}
 q_k'=c(\alpha)\Theta_k'-md\,\frac{\sin\Theta_k\sin\alpha}{\sin\phi}.
\end{equation}
Substitution of \eqref{ode} reduces \eqref{amp} to the logarithmic amplitude equation in \cite[(2.5)]{KSi}. The derivative is $O(\phi)$ near zero and $O(\pi-\phi)$ near $\pi$ by reflection. It is odd about the equator, so $q_k(\pi-\phi)=q_k(\phi)$.

\begin{proposition}[Homogeneous models]\label{profile}
With $\nu_k=1+\lambda_k$ the function
\[
 P_k(X)=\frac{r^{\nu_k}}{\nu_k}\exp(q_k(\phi))\cos\alpha(\phi),
 \qquad P_k(0)=0 ,
\]
is an entire weak solution of \eqref{pde}. It satisfies
\[
 |\nabla P_k|=r^{\lambda_k}\exp(q_k(\phi)),\qquad
 P_k(-x,z)=(-1)^{k+1}P_k(x,z).
\]
For $k\ge1$ it has an isolated critical point at zero of meridian index $k$. For $k=0$ it is $x$.
\end{proposition}
\begin{proof}
Put $E=e^{q_k}$ and $L=(p-1)\lambda_k+n-1$. Substituting \eqref{ode} and \eqref{amp} gives
\[
 (E\cos\alpha)'=-\nu_k E\sin\alpha,\qquad
 (\sin^m\phi\, E^{p-1}\sin\alpha)'=
 L\sin^m\phi\, E^{p-1}\cos\alpha .
\]
The first identity gives the polar components of $\nabla P_k$ as $r^{\lambda_k} E(\cos\alpha,-\sin\alpha)$. The second gives \eqref{eq} off the axis. At the two poles the transverse derivative vanishes and the gradient extends continuously. For $k\ge1$ its magnitude tends uniformly to zero at the origin. To check the weak equation remove a tube $y\le\eps$ about the axis. On the support of a fixed test the flux is bounded and the lateral boundary has measure $O(\eps^{n-2})$, so the boundary term tends to zero. This also covers the origin. Smoothness at nonzero axial points now follows by noncritical regularity. In particular the stationary phase and logarithmic amplitude are smooth up to both poles, as local branches of the argument and logarithmic modulus of the nonvanishing reflected gradient.

The normalization follows from $q_k(0)=0$, and parity follows from reflection. For $p=2$ the angular factor of $P_k$ has eigenvalue $\nu_k(\nu_k+n-2)$ and exactly $k+1$ zeros in $(0,\pi)$, since $\alpha'=1+\lambda_k$ at every crossing of an odd multiple of $\pi/2$. An axial spherical harmonic of degree $l$ has exactly $l$ angular zeros, by orthogonality to all polynomials of degree less than $l$ in $\cos\phi$. Hence $\nu_k=k+1$. Along the upper semicircle the complex phase changes by $k\pi$. Even reflection of the solution conjugates the gradient so the lower semicircle contributes the same change.
\end{proof}

\subsection{Growth of the sequence}
The shooting law gives the estimate
\begin{equation}\label{large}
 \lambda_k=\frac{1+d}{2}k+O_{n,p}(\log(2+k)).
\end{equation}
Indeed, for large $\lambda$ let $h=c_0/(1+\lambda)$ with $c_0$ small. The solution stays positive by comparison with $\phi$. Before its first hit of $\pi/2$, \eqref{ode} gives $\alpha'\le C(1+\lambda)$ on the first half-interval, because the cotangent term is nonpositive there while $0\le\alpha\le\pi/2$. Consequently $\alpha(h)\le Cc_0<\pi/2$. Integrate \eqref{ode} from $h$ to $\pi/2$. The cotangent term costs $O(\log(2+\lambda))$ and the remaining terms other than $\lambda$ are bounded. A primitive of $a$ differs from $(1+d)\alpha/2$ by a bounded function. At $\lambda=\lambda_k$ we conclude
\[
 \frac{1+d}{2}(k+1)\frac{\pi}{2}
 =\lambda_k\frac{\pi}{2}+O(\log(2+\lambda_k)).
\]
This first gives comparability to $k$ for large $k$ and then \eqref{large}. The independent parameter estimate \eqref{ordmain} below improves this remainder to $O_{n,I}(|d-1|)$ on compact intervals containing one by integration from $d=1$.

\section{Comparison on the cylinder}\label{cyl}
Return to the given solution at an axial critical point translated to zero. Replace $u-u(0)$ by its negative if necessary to have $V_x(r,0)>0$ for small $r>0$. Choose the phase lift equal to zero on the positive half-axis. On the negative half-axis its value is $k\pi$, where $k\ge1$ is the meridian index, by the same reflection computation as in Proposition~\ref{profile}. For $t<T$ sufficiently negative the lift is smooth up to both edges of the cylinder.

\subsection{The sign at each pole}
We record the relation of our reflection convention to the two traces. If the phase at $\phi=0$ is fixed to be zero, the phase along the reflected lower semicircle can be taken to be
\[
 2\theta(t,\pi)-\theta(t,2\pi-\phi),\qquad \pi\le\phi\le 2\pi.
\]
Since $V_y=0$ at the two ends and $s>0$ there, the phase on the negative axis belongs to $\pi\mathbb Z$. The total increment is twice that value. In particular
\[
 \operatorname{sgn} V_x(-r,0)=(-1)^k\operatorname{sgn} V_x(r,0).
\]
This fixes the edge values of both lifts prior to comparison. Independent shifts of the two lifts by multiples of $2\pi$ could change the sign of their difference.

\subsection{The boundary terms}
For a pair $(\theta,\ell)$ as in \eqref{rad}--\eqref{tan}, define the flux in $(t,\phi)$ by
\[
 J=(-\ell_\phi,\ell_t)
   =M(\theta,\phi)\nabla_{t,\phi}\theta+H(\theta,\phi),
\]
where
\[
 M=\begin{pmatrix}e_0&-c\\-c&a\end{pmatrix},
 \qquad
 H=md\,\frac{\sin\theta}{\sin\phi}
 \begin{pmatrix}\sin(\theta+\phi)\\\cos(\theta+\phi)\end{pmatrix}.
\]
The eigenvalues of $M$ are $1,d$. Mixed derivative compatibility gives $\Div_{t,\phi}J=0$. Since $\theta$ is constant along each edge, $\theta_t=0$ there. Taking the two one-sided limits in \eqref{rad} yields
\begin{equation}\label{edge}
 \ell_t(t,j)=d(m+1)\theta_\phi(t,j),\qquad j=0,\pi .
\end{equation}
At $\pi$, the signs of $\cos((k+1)\pi)$, the linearization of $\sin\theta$ at $k\pi$, and the derivative of $\sin\phi$ at $\pi$ give the same coefficient as at zero. For actual solutions this can also be checked at $x=\pm e^t$ from $(n-1)V_{yy}=-(p-1)V_{xx}$, $\theta_\phi=-xV_{yy}/V_x$ and $\ell_t=xV_{xx}/V_x$.

For two such pairs with the same edge phases let $D=\theta_1-\theta_2$, $W=\ell_1-\ell_2$ and set
\[
 \mathcal P(t)=-\int_0^\pi \operatorname{sgn}(D(t,\phi))\,W_\phi(t,\phi)\,\dd\phi ,
 \qquad \operatorname{sgn}(0)=0.
\]
\begin{lemma}[Comparison inequality]\label{kato}
Suppose the two pairs are $C^2$ on the closed angular strip locally in time, satisfy \eqref{rad}--\eqref{tan} in the interior, and have identical constant phase values $0,k\pi$ on its two edges. On each compact subinterval $[a_0,b_0]$ of their common time interval,
\begin{equation}\label{comparison}
 \mathcal P(b_0)-\mathcal P(a_0)
 \ge\int_{a_0}^{b_0}\big(|W_t(t,0)|+|W_t(t,\pi)|\big)\,\dd t .
\end{equation}
\end{lemma}
\begin{proof}
First truncate to $\delta\le\phi\le\pi-\delta$ with $\delta>0$ fixed. Denote the resulting rectangle by $\mathcal D$. The difference $J_1-J_2=(-W_\phi,W_t)$ has the form
\[
 M(\theta_1,\phi)\nabla D+D Z
\]
where $Z$ is bounded on this compact rectangle. This follows by the mean value formula in $\theta$ applied to $M$ and $H$, keeping $\nabla\theta_2$ fixed. More explicitly, $Z$ is the integral for $0\le s\le1$ of $M_\theta(\theta_2+sD,\phi)\nabla\theta_2+H_\theta(\theta_2+sD,\phi)$. In particular $|Z|\le C_{a_0,b_0}(1+1/\sin\phi)$, by the formula for $H$ and boundedness of the angular and time derivatives on the closed slab.

Take a smooth odd nondecreasing approximation $\sigma_\eps$ of the sign, equal to the sign for $|s|\ge\eps$, with $0\le\sigma_\eps'\le C/\eps$. For $\kappa=\min(1,d)$, completing the square gives $\nabla D\cdot M\nabla D+ D Z\cdot\nabla D\ge-|Z|^2D^2/(4\kappa)$. The divergence theorem and ellipticity give
\begin{align*}
 \int_{\partial\mathcal D}\sigma_\eps(D)(J_1-J_2)\cdot\nu
 &=\int_{\mathcal D}\sigma_\eps'(D)
       \big(\nabla D\cdot M\nabla D+D Z\cdot\nabla D\big)\\
 &\ge -C_\delta\int_{\mathcal D}\sigma_\eps'(D)D^2
 \ge -C'_\delta\eps .
\end{align*}
More precisely the negative error is at most $C_{a_0,b_0}\eps/\delta$ in magnitude, since $\sigma_\eps'(D)D^2\le C\eps$ and the integral of $\csc^2\phi$ on the truncated interval is $2\cot\delta$. Let $\eps\downarrow0$ first. Taking the angular limit first at fixed $\eps$ would lose the edge contributions since $\sigma_\eps(0)=0$. Dominated convergence on each side gives nonnegative total signed outward flux. Now send $\delta\downarrow0$. The time faces converge to $\mathcal P(b_0)-\mathcal P(a_0)$. At the lower angular edge,
$D(t,\delta)=\delta D_\phi(t,0)+o(\delta)$, and the outward component is $-W_t$. Thus the signed flux tends to $-|W_t(t,0)|$ by \eqref{edge}. At the upper edge the inward displacement is $-\delta$, while the outward component is $W_t$, giving $-|W_t(t,\pi)|$. Where $D_\phi=0$ the corresponding $W_t$ is zero and the limit still holds. Smoothness of $W$ on this fixed closed time slab supplies domination. Moving the two edge terms to the right proves \eqref{comparison}.
\end{proof}

\subsection{Jumps of the comparison functional}
The integral formulation matters. At an interior time $t_0$ let $E=\{\phi:D(t_0,\phi)=0\}$. Then
\[
 \mathcal P(t_0\pm)=\mathcal P(t_0)\pm
 \int_E M_{11}(\theta_1,\phi)|D_t|\,\dd\phi ,
\]
where the integrand is evaluated at $t_0$. Indeed $D_\phi=0$ almost everywhere on $E$ (the other zeros are isolated). The first flux component gives $-W_\phi=M_{11}D_t$ there. Wherever $D_t\ne0$ on $E$, the two limiting signs are $\pm\operatorname{sgn}D_t$. Where $D_t=0$, the factor $W_\phi$ vanishes almost everywhere on $E$. Off $E$ the sign stabilizes. Dominated convergence proves the formula.

For an explicit jump take $p=2$, $n=3$, $s=\cos\phi$ and the harmonic functions on an annulus
\[
 U=r^2(3s^2-1)/4,\qquad
 G=r^3(5s^3-3s)/10+(r/3-1/(30r^2))s .
\]
These are solid harmonics, including an exterior mode of angular degree one. At $r=1$, $G=s^3/2$ and $G_r=(3s^3-s)/2$, hence $\nabla G=s\nabla U$. Compare $U+\eps G$ with $U$, $0<\eps<1$. Both gradients are nonzero near the unit sphere, with matching edge phases $0,\pi$. At $t=0$ we have $D=0$ and $W=\log(1+\eps\cos\phi)$. Since $M=I$ here, $D_t=-W_\phi=\eps\sin\phi/(1+\eps\cos\phi)$. Thus
\[
 \mathcal P(0)=0,\qquad
 \mathcal P(0\pm)=\pm\log\frac{1+\eps}{1-\eps}.
\]
All applications below use \eqref{comparison} directly.

\subsection{The amplitude on the axis}
Compare the given pair with $(\Theta_k,\lambda_k t+q_k)$. The estimate \eqref{ann} on $1/2\le |X|\le2$ gives a uniform bound for $\ell_\phi$ on $t<T$ after decreasing $T$. Indeed the normalizing constant $\log S(e^t)$ drops out of the angular derivative, and the remaining derivative is controlled by the ratio of a bounded Hessian to a gradient bounded away from zero. The same bound for $q_k'$ is immediate. Consequently $\mathcal P$ is bounded, and \eqref{comparison} proves \eqref{variation} by sending $a_0$ to $-\infty$.

For precision put $g_j(t)=\ell(t,j)-\lambda_k t-q_k(j)$ for $j=0,\pi$. The bounded nondecreasing function $\mathcal P$ has a finite limit $P_-$ at $-\infty$. For $a<b<T$,
\[
 \sum_{j=0,\pi}|g_j(b)-g_j(a)|
 \le\sum_{j=0,\pi}\int_a^b |g_j'(t)|\dd t
 \le\mathcal P(b)-P_-\longrightarrow0\quad(b\to-\infty).
\]
This bound is uniform over $a<b$ and allows jumps of $\mathcal P$. In particular $\ell(t,0)-\lambda_k t$ has a finite real limit at $-\infty$. Exponentiation gives
\begin{equation}\label{amplitude}
 r^{-\lambda_k}V_x(r,0)\longrightarrow A_+>0 .
\end{equation}
This step uses absolute integrability of the derivative. Control of its average alone would allow an undetermined factor in the power scale.

\section{Uniqueness of the homogeneous limit}\label{qual}
\begin{lemma}[Axial data at a regular point]\label{analytic}
Two axially symmetric solutions with identical values on an open axial interval where their axial derivative is nonzero coincide in a neighborhood of each point of that interval.
\end{lemma}
\begin{proof}
Both are analytic there. At a fixed point of the interval the gradients agree and are nonzero. If their analytic germs differ, let $P$ be the first nonzero homogeneous Taylor term of their difference, of degree $l\ge2$ in centered coordinates. Subtract the equations in nondivergence form. The difference of the normalized coefficient matrices is $O(|X|^{l-1})$ and multiplies a bounded Hessian. More precisely, if $A(\xi)=I+(p-2)\xi\otimes\xi/|\xi|^2$ and $U_1,U_2$ are the two germs, then
\[
 A(\nabla U_1):D^2(U_1-U_2)
 =\big(A(\nabla U_2)-A(\nabla U_1)\big):D^2U_2.
\]
At the axial point the common matrix is $\operatorname{diag}(p-1,1,\dots,1)$. The right side has no term of degree $l-2$, and the variation of the left coefficient contributes only at order $l-1$ or higher. Thus
\[
 (p-1)P_{xx}+\Delta_z P=0 .
\]
Invariance gives $P=\sum_{j=0}^{\lfloor l/2\rfloor}a_j x^{l-2j}|z|^{2j}$ with $a_0=0$ by the axial data. For $0\le j<\lfloor l/2\rfloor$,
\[
 2(j+1)(2j+n-1)a_{j+1}=-(p-1)(l-2j)(l-2j-1)a_j .
\]
All coefficients vanish, a contradiction.
\end{proof}

\begin{proof}[Proof of Theorem~\ref{expansion}]
The models and the ordering of their degrees follow from Lemma~\ref{shoot} and Proposition~\ref{profile}. With the sign fixed in Section~\ref{cyl}, the gradient on the positive half-axis is $V_x(r,0)e_1$. In particular \eqref{ann} at $e_1$ gives
\[
 c S(r)\le V_x(r,0)\le S(r).
\]
Using \eqref{amplitude} and decreasing the radius if necessary, we obtain
\[
 A_+/2\le r^{-\lambda_k}V_x(r,0)\le r^{-\lambda_k}S(r)
 \le c^{-1}r^{-\lambda_k}V_x(r,0)\le 2A_+/c.
\]
Given any sequence tending to zero, extract a subsequence on which both $u_r$ in Proposition~\ref{compact} and $S(r)/r^{\lambda_k}$ converge, to $U_*$ and $b>0$. Then
\[
 r^{-\nu_k}u(rX)=\frac{S(r)}{r^{\lambda_k}}u_r(X)\longrightarrow U(X)=bU_*(X)
\]
in both asserted topologies. In particular this limit is entire, vanishes at zero and has no other critical point. No homogeneity of $U_*$ has been assumed.

For each $x>0$ the same subsequence satisfies
\[
 \partial_x U(x,0)=\lim_{r\downarrow0}x^{\lambda_k}
 \frac{V_x(rx,0)}{(rx)^{\lambda_k}}=A_+x^{\lambda_k},
\]
where the scalar limit exists along all radii by \eqref{amplitude}. Integration from zero yields $U(x,0)=A_+x^{\nu_k}/\nu_k$. By Lemma~\ref{analytic} the limit agrees with $A_+P_k$ on an open neighborhood of $e_1$. Both functions are analytic on the connected set $\R^n\setminus\{0\}$, so they agree throughout. Failure of convergence in any one of the asserted local norms would give a sequence staying a fixed distance from this limit, contradicting the preceding extraction. Undoing the sign and translation gives \eqref{limit}, with $A=\pm A_+$. As a consequence, writing $B_k=\max_{\overline B_1}|\nabla P_k|$,
\[
 \lim_{r\downarrow0}\frac{S(r)}{r^{\lambda_k}}=|A|B_k,\qquad
 u_r\longrightarrow \operatorname{sgn}(A)P_k/B_k
\]
in centered coordinates. These identities follow by taking the supremum of the converging gradients on the closed unit ball. The proof of \eqref{variation} was given above.
\end{proof}

\subsection{A check on both boundary limits}
The boundary terms provide an additional check on the two traces after passing to a limit. Write $U$ for an unnormalized power limit with the positive sign convention of Section~\ref{cyl}. On any finite real interval $[a,b]$ smooth convergence on the corresponding annulus and the chain rule imply
\[
 \int_a^b|\partial_t\ell_U(t,j)-\lambda_k|\,\dd t
 =\lim_{i\to\infty}
    \int_{a+\log r_i}^{b+\log r_i}
       |\partial_t\ell(t,j)-\lambda_k|\,\dd t=0,
 \qquad j=0,\pi .
\]
The rightmost equality uses integrability of the original defect on a negative tail. The additive normalization of the logarithm disappears under differentiation. Thus each boundary derivative of $U$ is an exact power at every radius. The two constants a priori satisfy only a sign constraint. Once Lemma~\ref{analytic} identifies $U$ on one side, both are fixed, and in the original coordinates we obtain
\[
 \lim_{r\downarrow0}
 \frac{\partial_xu(X_0-re_1)}{\partial_xu(X_0+re_1)}=(-1)^k .
\]
There is also a consequence for the comparison functional itself. Smooth annular convergence gives $\ell_\phi(t,\cdot)\to q_k'$ uniformly as $t\to-\infty$. Hence
\[
 0\le \int_{-\infty}^t\sum_{j=0,\pi}
        |\partial_s\ell(s,j)-\lambda_k|\,\dd s
 \le\mathcal P(t)
 \le\int_0^\pi|\ell_\phi(t,\phi)-q_k'(\phi)|\,\dd\phi.
\]
The middle inequality results from taking the lower endpoint to $-\infty$ in \eqref{comparison}, using $\mathcal P(-\infty)=0$. This sharper endpoint value is a consequence of uniqueness. Only finiteness of that limit was used to prove uniqueness.

\section{Linearization at the homogeneous tangent}\label{lin}
Throughout Sections~\ref{lin}--\ref{realization} we center at $X_0=0$ and subtract the central value so that $v=u$. We use the notation of Theorem~\ref{mainrate}. Set
\[
 P=r^\nu\varphi(\phi),\qquad \varphi(\phi)=\nu^{-1}e^{q_k(\phi)}\cos\alpha(\phi),
 \quad g=\nu\varphi\omega+\ns\varphi .
\]
By Proposition~\ref{profile}, $\min_{\Sph}|g|>0$. The function $\varphi$ has precisely $k+1$ interior zeros. Indeed $\alpha$ runs from $0$ to $(k+1)\pi$, and \eqref{ode} gives $\alpha'=1+\lambda_k$ at each odd multiple of $\pi/2$. Every such crossing is upward and each intermediate level of this form is crossed exactly once. Theorem~\ref{expansion} gives
\begin{equation}\label{input}
 r^{-\nu}u(r\,\cdot)\longrightarrow A P\quad
 \text{in }C^1_{\loc}(\R^n\setminus\{0\}),\qquad A\ne0 .
\end{equation}
This is full convergence with smooth convergence on compact annuli. It is the only asymptotic input for the rate proof. We reverse logarithmic time so the critical point corresponds to $+\infty$. The coefficients below are those of the linearization at $P$.

Write $\tau =-\log r$, $u=e^{-\nu \tau }F(\tau ,\omega)$, $J(\xi)=|\xi|^{p-2}\xi$ and set
\[
 G(F)=(\nu F-F_\tau )\omega+\ns F.
\]
Put
\[
 \beta=n-2+(\nu-1)(p-2),\quad L=\nu+\beta=n-1+(\nu-1)(p-1).
\]
Since $\nabla u=r^{\nu-1}G(F)$, the polar divergence formula gives exactly
\begin{equation}\label{nonlin}
 (L-\partial_\tau )(\omega\cdot J(G(F)))+\ds(J(G(F))_T)=0 .
\end{equation}
Here $T$ denotes tangential projection. For $F=A\varphi+w$ divide the flux difference by $|A|^{p-2}$ and write it as
\[
 M G(w)+Q,\quad
 M=|g|^{p-2}\left(I+(p-2)\frac{g\otimes g}{|g|^2}\right)
   =\begin{pmatrix}a&b^T\\ b&C\end{pmatrix}.
\]
The remainder is smooth near $G(w)=0$ and vanishes quadratically, by Taylor's formula at $Ag$. All blocks use the radial--tangential splitting. Thus the linear part is
\begin{align}
 \mathcal D w={}&(L-\partial_\tau )\{a(\nu w-w_\tau )+b\cdot\ns w\}\notag\\
 &+\ds\{b(\nu w-w_\tau )+C\ns w\}.\label{raw}
\end{align}
For the nonlinear perturbation the equation for this linear part has right side $-(L-\partial_\tau )Q_r-\ds Q_T$.
The corresponding unscaled linear operator is $\Div(r^{\beta-n+2}M\nabla v)$.
For $v=r^\gamma\psi$ its angular equation is
\begin{equation}\label{pencil}
 (\beta+\gamma)(a\gamma\psi+b\cdot\ns\psi)
       +\ds(C\ns\psi+\gamma b\psi)=0 .
\end{equation}

\subsection{A global change of time}
We include the calculation to track the weight in our normalization. It is the change of variables of \cite[(4.2)--(4.4)]{PT} with reversed time and a different additive constant.
Axial symmetry of the background gives $\ns h=C^{-1}b$ with $h(0)=0$ in polar angle notation. Indeed,
\[
 h'(\phi)=\frac{(p-2)\nu\varphi\varphi'}
                    {\nu^2\varphi^2+(p-1)(\varphi')^2}.
\]
At either pole $\varphi$ is smooth and even in geodesic distance, so $h$ is smooth on the sphere. Put
\[
 s=\tau +h(\omega),\qquad \mathfrak d=a-b\cdot C^{-1}b>0,\quad
 \rho=e^{\beta h},\qquad \sigma=\rho \mathfrak d.
\]
For an unscaled field $v=V(s,\omega)$, the radial and tangential derivative components after removing $r^{-1}$ are $-V_s$ and $\ns V+V_s\ns h$. The quadratic form becomes
\[
 \int e^{-\beta \tau } M(-v_\tau ,\ns v)\cdot(-v_\tau ,\ns v)\dd \tau \dd\omega
 =\int e^{-\beta s}\rho\{\mathfrak d V_s^2+C\ns V\cdot\ns V\}\dd s\dd\omega .
\]
The identity holds first for compactly supported test fields and polarizes. Thus the homogeneous equation becomes $V_{ss}-\beta V_s-HV=0$, where
\begin{equation}\label{H}
 H=-\sigma^{-1}\ds(\rho C\ns\,\cdot\,)
 \quad\text{on }L^2(\Sph,\sigma\dd\omega).
\end{equation}
For $v=e^{-\nu \tau }w=e^{-\nu s}W$ this gives
\begin{equation}\label{shear}
 \mathscr L W=W_{ss}-D W_s+(\Lambda-H)W,\quad
 D=2\nu+\beta>0,\qquad \Lambda=\nu(\nu+\beta)>0 .
\end{equation}
More precisely $\mathcal D w=\mathfrak d e^{-\nu h}\mathscr L W$ at $s=\tau +h$. Indeed for $w=e^{-\nu h}W$ the two flux blocks in \eqref{raw}, multiplied by $e^{\nu h}$, are
\[
 \mathfrak d(\nu W-W_s)+b\cdot\ns W,\qquad C\ns W .
\]
Taking angular divergence at fixed $\tau $ adds $b\cdot\ns(W_s-\nu W)$ after removal of the exponential. The sum of the mixed contributions is therefore $\beta b\cdot\ns W$, precisely the drift in $\rho^{-1}\ds(\rho C\ns W)$. The transformed nonlinear equation is $\mathscr L W=\mathcal N(W)$, with $\mathcal N$ obtained by multiplying the right side of \eqref{raw} by $e^{\nu h}/\mathfrak d$ and substituting the same change of variables. It is autonomous, smooth in the two-jet near zero, affine in second derivatives, and has zero constant and linear terms.

\section{Indicial roots and nondegeneracy}\label{spec}
The positive smooth weights and uniform ellipticity on the compact sphere give the nonnegative self-adjoint realization of $H$ by its energy form with domain $H^1$. Compact embedding gives discrete spectrum and an orthonormal eigenbasis of smooth functions. On the axial subspace put $m=n-2$, $c=C_{\phi\phi}$. The equation is
\begin{equation}\label{SL}
 -(\sin^m\phi\,\rho c\, y')'=\mu\sin^m\phi\,\sigma y,
 \quad y'(0)=y'(\pi)=0
\end{equation}
with smooth polar extensions. For two solutions at the same eigenvalue the weighted Wronskian is constant and zero at the north pole. Uniqueness in the interior proves simplicity. List the axial eigenvalues as $0=\mu_0<\mu_1<\cdots$ with real eigenfunctions $y_j$ of unit norm in the weighted spherical space, chosen positive at the north pole.

For clarity, the index $j$ counts the interior zeros even at the singular endpoints. Interpolate the two positive coefficients $\rho c,\sigma$ linearly from $1,1$. Min--max gives continuity of each ordered eigenvalue by uniform comparison of the Rayleigh quotients. The interpolated meridional operator is the axial restriction of a smooth scalar divergence operator on the sphere. Elliptic compactness and simplicity give $C^1$ continuity of normalized eigenfunctions up to sign locally in the parameter. Interior zeros are simple. A polar zero is impossible, since integrating \eqref{SL} from zero bounds $|y'(\phi)|$ by $C\phi\sup_{[0,\phi]}|y|$ near zero, and similarly at $\pi$. The count is therefore unchanged from the round sphere, where the axial degree-$j$ spherical harmonic has $j$ zeros (orthogonality to every polynomial of lower degree in $\cos\phi$ gives at least $j$ sign changes).

The substitution $V=e^{-\gamma s}y$ gives
\begin{equation}\label{roots}
 \gamma_j^\pm=-\frac{\beta}{2}\pm\sqrt{\frac{\beta^2}{4}+\mu_j},
 \qquad \psi_j^\pm=e^{-\gamma_j^\pm h}y_j .
\end{equation}
This includes both roots for every mode. When $\beta=0$ and $j=0$ the repeated root also gives $s=\tau +h$. For $\beta<0$ the positive constant-angular root in the sheared coordinates is $-\beta<\nu$. In all cases $\gamma_j^-<\nu$. The same formula holds on the full sphere with multiplicities. More explicitly, transverse harmonics of degree $\ell$ on $\mathbb S^{n-2}$ add
\[
 \frac{\ell(\ell+n-3)\rho |g|^{p-2}}{\sin^2\phi}\,y
\]
to the left side of \eqref{SL} \emph{after} division by $\sin^m\phi$, with smooth spherical regularity at both poles.

Since $M g=(p-1)J(g)$, $P$ solves its own linearization. Hence $Y=e^{\nu h}\varphi$ solves $HY=\Lambda Y$. Its zero count gives $J_0=k+1$ and $\mu_{J_0}=\Lambda$. The axial kernel at degree $\nu$ is exactly $\R P$. The root is simple also in the radial parameter because $2\nu+\beta=D>0$, excluding a logarithmic companion. Define
\begin{equation}\label{gaps}
 \delta=\sqrt{D^2/4+\mu_{J_0+1}-\Lambda}-D/2,\quad
 \delta_2=\gamma_{J_0+2}^+-\nu,\quad
 \Psi=e^{-(\nu+\delta)h}y_{J_0+1}.
\end{equation}
In terms of the block entries one can compute all coefficients using
\[
 a=|g|^{p-4}((p-1)\nu^2\varphi^2+(\varphi')^2),\quad
 c=|g|^{p-4}(\nu^2\varphi^2+(p-1)(\varphi')^2),\quad
 \mathfrak d c=(p-1)|g|^{2p-4}.
\]
The last equality follows from the determinant of the meridional block. In particular both weights in \eqref{SL} after removal of $\sin^m\phi$ are bounded above and below by positive constants, including when $1<p<2$.

For $p=2$, $h=0$, $H=-\Delta_S$, $\mu_j=j(j+n-2)$ and $\nu=k+1$. Thus $\delta=1$, $\delta_2=2$. Adding the axial harmonic polynomial of degree $k+2$ realizes the correction directly. More generally the constant solution of the unscaled Jacobi equation has degree zero, and differentiating $P$ along the axis gives a field of degree $\nu-1$. These identities check the signs of the pencil independently.

\subsection{Comparison of angular normalizations}
To compare \eqref{H} with \cite[(4.7), (4.10)]{PT}, write
\[
 C_1=\nu\varphi/|g|=\cos\alpha,\qquad
 S_1=-\varphi'/|g|=\sin\alpha,\qquad
 d_0=1+(p-2)S_1^2 .
\]
Then the formulas for the Schur complement and for the change of time become
\[
 h'=-\frac{(p-2)C_1S_1}{d_0},\quad
 c=|g|^{p-2}d_0,\quad
 \mathfrak d=|g|^{p-2}\frac{p-1}{d_0}.
\]
Thus $h$ differs from their $\chi$ by a constant and $s$ differs from their $-z$ by the same constant. With $w_0=\sin^m\phi\,e^{\beta h}|g|^{p-2}$ the equation for the meridional part of a transverse harmonic reads
\[
 -(w_0d_0y')'+\ell(\ell+n-3)\frac{w_0}{\sin^2\phi}y
      =\mu(p-1)\frac{w_0}{d_0}y .
\]
This also shows directly that a different choice of additive constant in $h$ multiplies the two weights by the same factor. The angular eigenvalues are unchanged. Fixing $h(0)=0$ and the eigenfunction normalization above is important when referring to the numerical value of the coefficient $B$.

In the unrestricted space rotations of the axis give additional fields of degree $\nu$ by differentiation of the rotated solutions. No assertion of full nondegeneracy is made.

\section{Decay modulo the amplitude}
We now use $m$ for differentiation orders when writing function space norms. The rate argument uses no a priori decay rate. Write $I_j=[j,j+1]\times\Sph$ and, for large integers $j$, let
\[
 b_j=\inf_{a\in\R}\|F-a\varphi\|_{C^0(I_j)}.
\]
Choose a minimizer $a_j$. The infimum is attained by coercivity. By \eqref{input}, $b_j\to0$, $a_j\to A$. On the common face of two adjacent slabs,
\begin{equation}\label{adj}
 \|\varphi\|_\infty |a_j-a_{j+1}|\le b_j+b_{j+1}.
\end{equation}

\begin{lemma}[Decay below the first gap]\label{rate}
For every $0<q<\delta$, $b_j=O(e^{-qj})$.
\end{lemma}
\begin{proof}
Suppose $e^{qj}b_j$ is unbounded. Take record indices $i\to\infty$ for this sequence from a fixed starting index. Choose $j\ge i$ maximizing $b_j$ over that tail, possible since $b_i>0$ and $b_j\to0$. Then
\[
 b_{j+l}/b_j\le1\quad(l\ge0),\qquad
 b_{j+l}/b_j\le e^{-ql}\quad(l<0)
\]
whenever the index is in range. Indeed for $j+l\ge i$ the ratio is at most one. For $j+l<i$ it is bounded by $(b_i/b_j)e^{q(i-j-l)}\le e^{-ql}$.
Consider $Z_j(\tau ,\omega)=(F(j+\tau ,\omega)-a_j\varphi(\omega))/b_j$. Telescoping \eqref{adj} bounds $Z_j$ on $I_l$ by $C(1+l)$ for $l\ge0$ and $C_q e^{-ql}$ for $l<0$.

For example, for $l<0$ the telescoping sum divided by $b_j$ is bounded by $2\sum_{h=l}^0 e^{-qh}\le 2e^{-ql}/(1-e^{-q})$. No ordering of the minimizing amplitudes is needed.

Both fields in the numerator solve \eqref{nonlin}. Subtraction gives a homogeneous linear equation with flux matrix
\[
 \int_0^1 DJ\big(a_j g+\xi[G(F(j+\cdot))-a_jg]\big)\dd\xi .
\]
On every fixed compact subcylinder this converges smoothly to $|A|^{p-2}M$ and is uniformly elliptic for all large $j$. Indeed every segment in the integral stays within $|A|\min|g|/2$ of $Ag$ on that subcylinder for large $j$. The second order symbol in cylinder coordinates is the matrix above conjugated by the radial sign reversal, so its ellipticity is unchanged. Interior estimates on enlarged slabs and a diagonal subsequence give a smooth axial limit $Z$ solving $\mathcal D Z=0$ on the whole cylinder with the same bounds. The map $v\mapsto\dist_{C^0(I_0)}(v,\R\varphi)$ is 1-Lipschitz and the distance is one for each $Z_j$. Its limit $Z$ thus has distance one. In particular it cannot be a multiple of $\varphi$.

After the bounded shear, $e^{\nu h}Z(s-h,\omega)$ has the same growth bounds up to constants. Each axial Fourier coefficient solves the scalar equation from \eqref{shear}, with exponents $\nu-\gamma_l^\pm$. Positive exponents are excluded at $+\infty$ by the linear growth bound, including the possible repeated positive root. Negative exponents are at most $-\delta$ and excluded at $-\infty$ since $q<\delta$. Only the simple zero exponent survives. Completeness gives $Z\in\R\varphi$, a contradiction.
\end{proof}
Summing \eqref{adj} to infinity now gives $|a_j-A|=O(e^{-qj})$. The same homogeneous difference equation, with $A$ in place of $a_j$, and uniform interior estimates give, for every fixed $m$,
\begin{equation}\label{pre}
 \|W\|_{C^m(I_j)}=O(e^{-qj}),\qquad
 \|\mathcal N(W)\|_{C^m(I_j)}=O(e^{-2qj})
\end{equation}
in the sheared coordinates. The second bound uses the smooth quadratic remainder and the first bound through order $m+2$.

\section{Crossing one root and realizing the correction}\label{realization}
\subsection{The weighted inverse}
On $\R\times\Sph$ let $H^m_a$ consist of axial functions with $e^{as}U\in H^m$. For integer $m\ge0$ use the equivalent squared Sobolev norm with Fourier weight $(1+\xi^2+\mu_j)^m$ in the basis of $H$, by ellipticity and compactness of the angular manifold.

More precisely, put $U_j(s)=\langle U(s,\cdot),y_j\rangle_\sigma$ and take the unitary Fourier transform in $s$. For compactly supported smooth axial fields use
\[
 \|U\|_{m,a}^2
  =\sum_{j\ge0}\int_\R(1+\xi^2+\mu_j)^m
       |\widehat{e^{as}U_j}(\xi)|^2\,\dd\xi .
\]
Expanding the weight by the binomial theorem gives the sum, with binomial factors, of the squared norms of
$\partial_s^l(1+H)^{(m-l)/2}(e^{as}U)$ for $0\le l\le m$.
For even powers the angular norm equivalence follows from the elliptic estimate for $1+H$ on the compact sphere and iteration. For odd powers use in addition
\[
 \|(1+H)^{1/2}g\|_\sigma^2
 =\int_{\Sph}\big(\sigma |g|^2+\rho\, C\ns g\cdot\ns g\big)\dd\omega.
\]
Density follows by cutting off in $s$, smoothing, and averaging over the compact group of rotations that fixes the axis. This establishes the equivalence on the completed spaces.

\begin{lemma}[Weighted inversion]\label{inverse}
If $a>0$ avoids all $\gamma_j^\pm-\nu$, then
$\mathscr L:H^{m+2}_a\to H^m_a$ is an isomorphism.
\end{lemma}
\begin{proof}
After conjugation by $e^{as}$ the multiplier is
\[
 -\xi^2+a^2+Da+\Lambda-\mu_j-i(2a+D)\xi .
\]
Its modulus is comparable to $1+\xi^2+\mu_j$. Indeed the real part controls large $\xi^2+\mu_j$ and on the remaining compact frequency sets a zero would require $\xi=0$ and $\mu_j=(\nu+a)(\nu+a+\beta)$. Fourier inversion proves the claim.
\end{proof}

\subsection{The change of weight}
The homogeneous part of the following observation is useful at both ends of the cylinder.

\begin{lemma}[Change of weight]\label{cross}
Let $0<a<b$ be nonexceptional weights for Lemma~\ref{inverse}. Suppose $\mathscr L U=f$, with $U\in H^{m+2}_a$ and $f\in H^m_a\cap H^m_b$. For $U_b=\mathscr L_b^{-1}f$,
\[
 U-U_b=\sum_{a<\gamma_j^+-\nu<b} c_j e^{-(\gamma_j^+-\nu)s}y_j .
\]
The sum is finite. The same conclusion holds if the spaces are taken at every nonnegative integer $m$, with the same coefficients.
\end{lemma}
\begin{proof}
The difference is in weighted $L^2$ at weight $a$ on the right and weight $b$ on the left. Each projection solves the homogeneous constant coefficient equation on the entire real line. Its exponents are $\nu-\gamma_j^\pm$ and a repeated exponent can carry an additional linear factor. A nonzero scalar exponential must have exponent strictly between $-b$ and $-a$. This follows by considering the largest surviving exponent at the right and the smallest one at the left. A polynomial factor does not permit equality. The repeated exponent, if present, is positive. Only the displayed plus roots can occur and they tend to infinity as degrees. Completeness and uniqueness of the inverse at the lowest regularity give the two assertions.
\end{proof}

\begin{proof}[Proof of the expansion in Theorem~\ref{mainrate}]
Choose $\eta/2<q<\delta$ and $0<a<q$. Multiply $W$ by a smooth cutoff $\chi$ supported sufficiently far to the right, equal to one on a final half-cylinder. Denote the extension by zero by $U$. Then $U\in H^{m+2}_a$ for all $m$, and
\[
 f=\mathscr L U=\chi\mathcal N(W)+2\chi' W_s+(\chi''-D\chi')W .
\]
The last two terms have compact support. The first is in $H^m_a\cap H^m_\eta$ by \eqref{pre}, since the relevant series at the larger weight is bounded by a constant times $\sum_{j\gg1}\exp(-2(2q-\eta)j)$. The interval $(a,\eta)$ contains precisely the gap $\delta$. Hence Lemma~\ref{cross} with $b=\eta$ gives
\[
 U-U_\eta=B e^{-\delta s}y_{J_0+1}.
\]
Sobolev embedding gives $O(e^{-\eta s})$ for $U_\eta$ with every fixed number of derivatives. The coefficient $B$ is unique by projection and passage to the limit after multiplication by $e^{\delta s}$. There is also a signed formula for $B$. Set $v(s)=\langle U(s),y_{J_0+1}\rangle_\sigma$ in the weighted angular space. Then
\[
 [e^{\delta s}(v'-(D+\delta)v)]'=e^{\delta s}\langle f,y_{J_0+1}\rangle_\sigma .
\]
The left boundary value is zero and the right limit is $-(D+2\delta)B$. Consequently
\begin{equation}\label{signed}
 B=-\frac{1}{D+2\delta}\int_{\R} e^{\delta s}
       \langle f(s),y_{J_0+1}\rangle_\sigma\dd s.
\end{equation}
This integral converges by $2q>\eta>\delta$. Changing the cutoff alters $U$ by a compactly supported field, which contributes zero by the same identity. Undoing the shear gives \eqref{second}, since each Cartesian derivative costs a factor $r^{-1}$ and the angular factors are smooth.
\end{proof}

\subsection{A nonlinear inverse on the tail}
We give the local estimates explicitly because the principal coefficients depend on the unknown. Write $\mathcal J^2 V$ for the tuple of derivatives through order two in product coordinates, using angular covariant derivatives. On a fixed neighborhood of zero in these variables, Taylor's formula gives
\[
 \mathcal N(V)=\sum_{\alpha,\beta} N_{\alpha\beta}(\omega,\mathcal J^2V)
                   (\mathcal J^2V)_\alpha(\mathcal J^2V)_\beta
\]
in each of finitely many angular charts. All coefficients are smooth with bounded derivatives on a smaller closed neighborhood, uniformly in time. Here the index letters refer only to jet components. The smoothness follows from $|A|\min|g|>0$ and the construction of $\mathcal N$ in Section~\ref{lin}.

Fix an integer $m>n/2+2$. On $I_j$ set $N_j(V)=\|V\|_{H^{m+2}(I_j)}$. Whenever $N_j(V)+N_j(\widetilde V)$ is small,
\begin{align*}
 \|\mathcal N(V)\|_{H^m(I_j)}&\le C N_j(V)^2,\\
 \|\mathcal N(V)-\mathcal N(\widetilde V)\|_{H^m(I_j)}
 &\le C\big(N_j(V)+N_j(\widetilde V)\big)N_j(V-\widetilde V).
\end{align*}
Indeed $H^m$ on the $n$-dimensional product slab embeds in $L^\infty$ and is an algebra. The smooth composition estimate bounds each coefficient on a small ball. For its difference, integrate its derivative along the line between the two jets and apply the same estimate and the product inequality. The charts and extension constants on the slabs can be chosen independently of $j$ by translation. This proves both inequalities. No estimates of the solution on a left half-cylinder enter these local bounds.

\begin{proof}[Proof of realization in Theorem~\ref{mainrate}]
Fix $\eta$ as above and an integer $m>n/2+2$. Choose a smooth cutoff $\chi$ equal to zero on $s\le1/2$ and one on $s\ge1$. Put $E=e^{-\delta s}y_{J_0+1}$. On the whole cylinder solve
\begin{equation}\label{fixed}
 Z=\mathscr L^{-1}_\eta\big[\chi\,\mathcal N(BE+Z)\big],
 \qquad Z\in H^{m+2}_\eta ,
\end{equation}
where the bracket is defined only for $s>0$ and extended by zero. No smallness on the left half-cylinder is needed. Write $\|\cdot\|_*=\|\cdot\|_{H^{m+2}_\eta}$. For small $|B|+\|Z\|_*$ the bracket has $H^m_\eta$ norm bounded by
\[
 C\big(|B|+\|Z\|_*\big)^2.
\]
For $Z_1,Z_2$ in the same small ball its difference is bounded in that norm by
\[
 C\big(|B|+\|Z_1\|_*+\|Z_2\|_*\big)\|Z_1-Z_2\|_* .
\]
Indeed for $j\ge0$,
\begin{align*}
 N_j(BE+Z)&\le C(|B|e^{-\delta j}+e^{-\eta j}\|Z\|_*),\\
 e^{\eta j}N_j(Z_1-Z_2)&\le C\|Z_1-Z_2\|_* .
\end{align*}
In particular, writing $F_i=\chi\mathcal N(BE+Z_i)$, we obtain
\begin{align*}
 e^{\eta j}\|F_1-F_2\|_{H^m(I_j)}
 &\le C\big[|B|e^{-\delta j}
 +e^{-\eta j}(\|Z_1\|_*+\|Z_2\|_*)\big]\|Z_1-Z_2\|_* .
\end{align*}
The right side is square summable in $j$. For a single input the weighted quadratic estimate is square summable since $\eta<2\delta$. In particular the slowest weighted square sum is $\sum_{j\ge0}e^{-2(2\delta-\eta)j}$. The cutoff vanishes on a neighborhood of the joining section, so extension creates no jump. The two derivatives of the input are paid for by the inverse, and $E$ itself need not belong to $H^{m+2}_\eta$.

Lemma~\ref{inverse} and contraction on $\|Z\|_*\le C_0 B^2$ for large fixed $C_0$ and sufficiently small $|B|$ give a solution. More precisely, if $K\ge1$ dominates both estimates including the inverse norm, take $C_0=4K$ and $|B|\le1/(8K)$, further restricted to the composition neighborhood. Then $C_0B^2\le |B|/2$, the image stays in the ball and its Lipschitz constant is at most $2K|B|\le1/4$. On $s>1$, $W=BE+Z$ solves the actual nonlinear equation since $\mathscr L E=0$. Reversing the change of variables gives $u$ on a punctured ball because $h$ is bounded. Sobolev embedding gives the leading profile and the coefficient $B$ in $C^1$ on rescaled compact annuli. The gradient is $O(r^{\nu-1})$ and the boundary flux against a bounded test is $O(r^{n-1+(\nu-1)(p-1)})$. Thus setting $u(0)=0$ gives a weak solution across the center. In particular the bound on the gradient gives differentiability at zero with vanishing gradient. On every fixed annulus the weighted Sobolev bound gives $Z=O(e^{-\eta s})$ also through first derivatives. Thus $B$ is the prescribed coefficient already before the regularity upgrade. On each sufficiently small meridian circle the rescaled gradient is uniformly close to $A\nabla P$, whose minimum magnitude on the unit circle is positive. Straight-line homotopy gives index $k$, also for $A<0$ since multiplication by $-1$ is a rotation of the target. Applying the expansion already proved supplies all derivative orders and every admissible $\eta$.

Finally for a target $B\ne0$ choose a small realized $B_0$ of the same sign. The function $\lambda^{-\nu}u_{B_0}(\lambda X)$ has coefficients $A,\lambda^\delta B_0$. Taking $\lambda=(B/B_0)^{1/\delta}$ proves realization in a possibly smaller ball. For $B=0$ take $AP$. Along any ray with $\Psi\ne0$, a realized nonzero coefficient rules out every larger exponent in the uncorrected estimate.
\end{proof}

\subsection{When the first coefficient vanishes}
The first correction in Theorem~\ref{mainrate} is the first one allowed by the spectrum. A solution may skip it. The following consequence separates this issue from the construction of examples. Use the fixed normalization of Section~\ref{spec}, and put
\[
 d_i=\gamma_{J_0+i}^+-\nu,\quad
 Z_i(\omega)=e^{-(\nu+d_i)h(\omega)}y_{J_0+i}(\omega),
 \qquad i=1,2,\ldots .
\]
Here $d_1=\delta$, $d_2=\delta_2$. For the statement below let $v=u-u(0)$ in centered coordinates. The notation $R=O_*(r^a)$ means
$|D^lR(X)|\le C_l r^{a-l}$ for each integer $l\ge0$ on a sufficiently small punctured ball.

\begin{corollary}[Possible first deviations]\label{skip}
Fix the leading term $AP=A P_k$ of $v$ as in Theorem~\ref{expansion}, with $A\ne0$, and use the normalization of $Z_i$ above. Either $v-AP=O_*(r^N)$ for every $N>0$, or for a unique $i\ge1$ and a unique $C_i\ne0$,
\begin{equation}\label{deviation}
 v-AP=C_i r^{\nu+d_i}Z_i+O_*(r^{\nu+b})
 \qquad(d_i<b<\min(2d_i,d_{i+1})).
\end{equation}
Every correction index $i\ge1$ and every prescribed $C_i\ne0$ occur locally for each $A\ne0$.
\end{corollary}
\begin{proof}
Work with the transformed remainder $W$ of Section~\ref{lin}. Let
\[
 Q=\sup\{q>0:\ \|W\|_{C^l(I_j)}=O_l(e^{-qj})
                         \text{ for every } l\ge0\}.
\]
Theorem~\ref{mainrate} gives $Q\ge d_1>0$. If $Q$ is infinite, the bounded angular change and rescaling give the first alternative. Suppose $Q$ is finite. Choose $0<a<q<Q<b<2q$ with nonexceptional $a,b$. After cutting off on the left as before, the right side is in every $H^m_b$ and $H^m_a$. Lemma~\ref{cross} gives on the right tail
\[
 W=\sum_{a<d_j<b} c_j e^{-d_js}y_{J_0+j}+O(e^{-bs})
\]
with the same rate for every fixed derivative of the error. If all coefficients vanished this would contradict $Q<b$. The smallest $d_j$ with nonzero coefficient equals $Q$, by orthogonal projection onto that mode and the definition of the supremum. This proves discreteness and uniqueness. For any requested $b$ in \eqref{deviation}, repeat the argument with $q$ sufficiently close to $Q$ and $a<Q$ above the preceding positive gap if one exists. Then only $d_i$ occurs and projection gives the same coefficient.

For realization choose $b$ with $d_i<b<\min(2d_i,d_{i+1})$. Replace the unknown decomposition and the weight in \eqref{fixed} by
\[
 W=C_i e^{-d_i s}y_{J_0+i}+Z,\qquad Z\in H^{m+2}_b.
\]
The weight excludes free terms of decay exponent at most $d_i$ in the remainder. Faster forced contributions in the same angular eigenspaces are allowed. The slowest square sum is now $\sum_{j\ge0}e^{-2(2d_i-b)j}$. The contraction and removal of the origin therefore apply, and scaling multiplies the coefficient by $\lambda^{d_i}$. Finally, the convergence and the chosen coefficient already hold in $C^1$ on rescaled annuli. To recover all derivatives at that rate, subtract $AP$ from the solution on each enlarged annulus. The difference satisfies the uniformly elliptic linear equation with averaged coefficients as in Lemma~\ref{rate}. The rescaled solutions converge smoothly there, so all coefficient derivatives are uniformly bounded. Interior estimates upgrade the $C^0$ rate of the difference to every fixed derivative order. Hence $Q=d_i$ and the preceding proof applies.
\end{proof}
The first alternative includes the exact model. This argument alone does not assert that a difference flat to every order must vanish. Such a statement concerns comparison of two solutions at a common critical point, beyond the comparison with constants in Theorem~\ref{main}.

\section{Polynomial growth and the index at infinity}\label{rigid}
We first count zeros along a sequence of scales with bounded doubling ratio. Comparison on an exterior cylinder then yields growth bounds at every scale.

\subsection{From one sequence to all large radii}
\begin{proof}[Proof of Theorem~\ref{liouville}]
Let $u$ be nonaffine. We subtract the central value and write $S(R)=\max_{\overline B_R}|\nabla u|$. By \eqref{holder}, boundedness of $S$ would imply that $\nabla u$ is constant, by letting the ball radius tend to infinity. Thus $S(R)\to\infty$.

\smallskip\noindent\emph{Polynomial growth supplies a sequence.}
Suppose first that (i) holds. For $R\le s<t\le2R$ take a difference quotient of length $\eta(t-s)$ in the direction of the gradient at each regular point of $B_s$, with $0<\eta<1/3$. By \eqref{holder} at radius $(t-s)/3$,
\[
 S(s)\le\frac{\operatorname{osc}_{B_{2R}}u}{\eta(t-s)}
       + C(3\eta)^\gamma S(t).
\]
Choose $C(3\eta)^\gamma\le1/4$. At $s_j=2R-2^{-j}R$ iteration gives
\[
 S(R)\le\frac{2\operatorname{osc}_{B_{2R}}u}{\eta R}
     \sum_{j=0}^{l-1}2^{-j}+4^{-l}S(2R).
\]
First let $l\to\infty$ at fixed $R$. In particular $S(R)\le C'R^N$ for $R\ge1$. For any $D>2^N$ arbitrarily large dyadic radii have $S(2R)\le DS(R)$. Otherwise iterating the strict reverse inequality from a large dyadic radius would contradict the upper bound. This proves (ii).

\smallskip\noindent\emph{Counting all zeros under (ii) alone.}
From now on use only (ii). Fix $D_0>1$ and a sequence $R_j\to\infty$ with $S(2R_j)\le D_0S(R_j)$. For any fixed $D\ge D_0$ call $R$ good at level $D$ if $S(2R)\le D S(R)$. We may fix $D=D_0$ initially. For any diverging sequence $R_j$ of good radii,
\[
 v_j(X)=\frac{u(R_jX)}{R_jS(R_j)}
\]
has uniformly bounded gradient on $B_2$. After extraction it converges in $C^1_{\loc}(B_2)$ to a $p$-harmonic $v$ with $\max_{\overline B_1}|\nabla v|=1$ and $\nabla v(0)=0$. This last assertion uses $S(R_j)\to\infty$.

For one such subsequence choose a small meridian circle of radius $\rho\in(0,1)$ enclosing only the zero of $f_v$ at the origin and having no zeros on its boundary. Proposition~\ref{isolated} gives a finite positive degree $K$ on this circle. The positive normalization preserves winding. Uniform convergence on the circle and additivity give, for all large $j$,
\[
 K=\deg(f_v,B_\rho^2,0)
 =\deg(f,B_{\rho R_j}^2,0)
 =\sum_{\substack{f(a)=0\\|a|<\rho R_j}}\operatorname{ind}_a f .
\]
Each index is at least one. Any $K+1$ distinct zeros would eventually lie in a single such disk. Hence the zero set is finite and its total index equals $K$. Reflection gives equal contributions from both representatives of each nonaxial orbit.

For any good sequence and any limit as above, the limiting gradient cannot vanish away from the origin. Such a zero would persist by positive degree and produce original zeros arbitrarily far away. Hence convergence on compact subsets of $B_2\setminus\{0\}$ is smooth by the argument of Proposition~\ref{compact}.

\smallskip
\noindent\emph{The exterior cylinder.}
Choose the sign so that $V_x(R,0)>0$ for all large $R$. On a sufficiently far exterior half-annulus extending to infinity, the logarithmic coordinates form a simply connected half-strip. The phase lift with value zero at $\phi=0$ has value $K\pi$ at $\phi=\pi$, by the degree on large circles. Compare with $(\Theta_K,\lambda_K t+q_K)$ in Lemma~\ref{kato}. At $t_j=\log R_j$ on a good subsequence as above, $\ell_\phi(t_j,\cdot)$ is bounded by smooth convergence and nonvanishing on the unit sphere. Thus $\mathcal P(t_j)$ is bounded. In particular for $T<t<t_j$ we have $\mathcal P(T)\le\mathcal P(t)\le\mathcal P(t_j)$, so an upper bound on this subsequence suffices. By \eqref{comparison}, for some $T$
\[
 \int_T^\infty|\ell_t(t,0)-\lambda_K|\,\dd t<\infty,\qquad
 R^{-\lambda_K}V_x(R,0)\longrightarrow A_\infty>0 .
\]

\smallskip
\noindent\emph{Filling the gaps between good scales.}
Choose $D\ge D_0$ with $D>2^{\lambda_K}$. For this fixed level there are constants $c_D>0$ and $R_D$ such that
\[
 V_x(R,0)\ge c_D S(R)
 \qquad(R\ge R_D,\ S(2R)\le D S(R)).
\]
Indeed a sequence violating this lower bound would have a normalized limit critical at $e_1$, which the degree argument excludes. The axial limit therefore yields
\begin{equation}\label{goodbound}
 S(R)\le C_D R^{\lambda_K}\quad\text{at every sufficiently large good radius}.
\end{equation}
We now show that for each $R\ge R_D$ some $2^lR$, $l\ge0$, is good at this level. Increase $R_D$ so that \eqref{goodbound} applies throughout. If all these radii were bad, take $l_j$ with
$2^{l_j}R\le R_j<2^{l_j+1}R$ for the original good sequence. Monotonicity of $S$ would imply
\[
 D^{l_j}S(R)\le S(2^{l_j}R)\le S(R_j)
   \le C_D 2^{(l_j+1)\lambda_K} R^{\lambda_K}.
\]
This is impossible as $l_j\to\infty$. At the first good dyadic multiple $2^lR$ we obtain
\[
 S(R)\le D^{-l}S(2^lR)
 \le C_D(2^{\lambda_K}/D)^l R^{\lambda_K}\le C_D R^{\lambda_K}.
\]
This argument allows arbitrarily long gaps in the original sequence. In particular integration along segments proves (i) with $N=1+\lambda_K$. The lower bound follows from the axial derivative.

Set $U_R(X)=R^{-\nu_K}u(RX)$. Since $U_R(0)=0$ and
\[
 \|\nabla U_R\|_{L^\infty(B_{2L})}=R^{-\lambda_K}S(2LR)\le C(2L)^{\lambda_K}
 \qquad (L\ge1),
\]
\eqref{holder} gives precompactness in $C^1_{\loc}(\R^n)$. Every limit $U$ satisfies
\[
 \partial_x U(x,0)=A_\infty x^{\lambda_K},\qquad
 U(x,0)=A_\infty x^{\nu_K}/\nu_K\qquad(x>0).
\] The limit is nonconstant by its positive axial derivative. If there were a critical point off zero, choose an isolating meridian circle around that point, in an annulus disjoint from zero. The degree on the circle is positive for the limit and hence also for the rescaled functions for all sufficiently large radii of the subsequence. This produces original critical points at unbounded distances, contrary to finiteness. Thus the limit has no critical point off zero. Lemma~\ref{analytic} and analytic continuation give $U=A_\infty P_K$, with smooth convergence off zero. Uniqueness gives convergence of the entire family. Undo the sign choice.
\end{proof}

\subsection{Growth dichotomy and rigidity}
\begin{corollary}[Dichotomy at infinity]\label{dicho}
Let $u$ be an entire nonaffine axial solution and let $M(R)=\operatorname{osc}_{B_R}u$. Either
\[
 \lim_{R\to\infty}\frac{S(2R)}{S(R)}=\infty,
 \qquad \lim_{R\to\infty}\frac{M(R)}{R^a}=\infty
 \quad\text{for every }a>0,
\]
or for some integer $K\ge1$ and every $\lambda>0$,
\[
 \lim_{R\to\infty}\frac{M(\lambda R)}{M(R)}=\lambda^{\nu_K},
 \qquad
 \lim_{R\to\infty}\frac{S(\lambda R)}{S(R)}=\lambda^{\nu_K-1}.
\]
In the latter case the number of nonaxial critical orbits is at most $\lfloor K/2\rfloor$.
\end{corollary}
\begin{proof}
If condition (ii) fails, the ratio tends to infinity. For any $a>0$ choose $R_0$ so $S(2R)\ge 2^{a+1}S(R)$ for every $R\ge R_0$. Iteration and monotonicity give $S(R)\ge c_a R^{a+1}$ there. The difference quotient estimate in the preceding proof gives $M(2R)\ge c R S(R)$ independently of the growth assumption. In the other case Theorem~\ref{liouville} yields both ratios since the limiting oscillation and gradient maximum are positive. Each off-axis orbit contributes twice an integer at least one.
\end{proof}

\begin{corollary}[Rigidity with one critical point]\label{one}
If an entire solution of \eqref{pde} of polynomial growth has precisely one critical point $X_0$ in space, then $X_0\in\mathcal L$ and $u(X)=u(X_0)+A P_k(X-X_0)$ for some $k\ge1$ and $A\ne0$.
\end{corollary}
\begin{proof}
A nonaxial point would generate a sphere. Translate the point to zero, subtract its value and normalize the sign as before. The lift exists on the whole cylinder with edge phases $0,k\pi$, where $k=K$. Compare with the corresponding stationary model. By Theorems~\ref{expansion} and \ref{liouville}, $\ell_\phi(t,\cdot)\to q_k'$ uniformly at both ends. Consequently
\[
 |\mathcal P(t)|\le\int_0^\pi|\ell_\phi(t,\phi)-q_k'(\phi)|\,\dd\phi\longrightarrow0
 \qquad (t\to\pm\infty).
\]
Monotonicity forces $\mathcal P\equiv0$. The comparison inequality gives $\ell_t(t,0)=\lambda_k$ everywhere. Integrating twice, first for the logarithmic derivative and then for the solution, gives exact axial data $u(x,0)=A x^{\nu_k}/\nu_k$ for $x>0$. Lemma~\ref{analytic} and analyticity off the origin give the assertion.
\end{proof}

\begin{corollary}[First growth thresholds]
An entire axially symmetric solution satisfying $\liminf_{R\to\infty}R^{-\nu_1}\operatorname{osc}_{B_R}u=0$ is affine. If $\liminf_{R\to\infty}R^{-\nu_2}\operatorname{osc}_{B_R}u=0$, it is affine or a translate along the axis of a multiple of $P_1$ plus a constant.
\end{corollary}
\begin{proof}
Either hypothesis excludes the first alternative in Corollary~\ref{dicho}. In the nonaffine case Theorem~\ref{liouville} then gives growth exactly of degree $\nu_K$, with $K\ge1$. The second bound forces $K=1$. By positivity and reflection this leaves just one axial critical point, so Corollary~\ref{one} applies.
\end{proof}

\section{The axial center at infinity}\label{outside}
The two sides of the indicial spectrum play different roles. At zero the next term comes from a degree strictly above $\nu_k$. At infinity the largest degree strictly below $\nu_K$ has a direct geometric interpretation. All spectral quantities in this section are computed at $P=P_K$, with $\nu=\nu_K$.

\begin{lemma}[The preceding degree]\label{previous}
One has $\gamma_K^+=\nu-1$. The corresponding homogeneous field is a nonzero multiple of $\partial_x P$. In particular the first two strictly positive differences $\nu-\gamma$ for axial indicial degrees $\gamma<\nu$ are
\[
 1,\qquad d_2^{\infty}=\nu-\gamma_{K-1}^+>1.
\]
\end{lemma}
\begin{proof}
Differentiating $P(X+a e_1)$ in $a$ shows that $\partial_xP$ solves the linearized equation off zero. In meridian coordinates,
\[
 \partial_x P=r^{\nu-1}\exp(q_K)\cos\Theta_K .
\]
At an odd half-multiple of $\pi$ for $\Theta_K$ one has
$\sin\Theta_K\cos(\Theta_K+\phi)=-\sin\phi$. By \eqref{rad},
\[
 a(\alpha)\Theta_K'=\lambda_K+md>0
\]
there. Since the endpoint values of $\Theta_K$ are $0,K\pi$, precisely $K$ such crossings occur. Multiplication by the positive angular factor in the change of time preserves this count. The degree $\nu-1$ is positive, and $(\nu-1)+\beta=(n-2)+(p-1)(\nu-1)>0$. Thus the root is the plus root at index $K$. Simplicity and ordering prove the claim, since $\gamma_0^+\ge0$ and all minus roots are nonpositive. If $\beta=0$ the two zero roots coincide, which does not affect the assertion about distinct differences.
\end{proof}

\begin{proposition}[First correction at infinity]\label{center}
Under the hypotheses of Theorem~\ref{liouville} with either growth condition, there is a unique $b\in\R$ such that for every integer $j\ge0$ and
\[
 1<\eta<\min\{2,d_2^{\infty}\},\qquad D=2\nu+\beta,
\]
one has
\begin{equation}\label{outest}
 \big|D^j\!\left(u(X)-u(0)-A_\infty P_K(X-be_1)\right)\big|
   \le C_{j,\eta}|X|^{\nu-\eta-j}\qquad(|X|\gg1).
\end{equation}
Here $d_2^{\infty}=\nu-\gamma_{K-1}^+$ is the second gap measured downwards from $\nu$. The first is the unit gap associated with translation. Since $\gamma_{K-1}^+\ge-\beta/2$, we have $1<d_2^{\infty}\le D/2$ and $D=\nu+n-1+(p-1)(\nu-1)>3$.
\end{proposition}
\begin{proof}
Subtract $u(0)$. Keep $\tau=-\log r$ and $s=\tau+h$ in Section~\ref{lin}. Infinity corresponds to $s\to-\infty$. Theorem~\ref{liouville} gives $F(\tau,\cdot)\to A_\infty\varphi$ with all derivatives on translated compact slabs. For $z=-s$ put $Y(z,\omega)=W(-z,\omega)$. Its equation is
\[
 \mathscr L_-Y:=Y_{zz}+D Y_z+(\Lambda-H)Y=\mathcal N_-(Y),
\]
where the time derivatives in the remainder have the corresponding reversed signs. The remainder is again quadratic in the two-jet near zero. The characteristic exponents in $z$ are $\gamma_j^\pm-\nu$. The largest negative exponent is $-1$ by Lemma~\ref{previous}. The zero exponent is simple.

\smallskip\noindent\emph{The preliminary rate.}
For clarity, work before the angular change with $F_-(t,\omega)=F(-t,\omega)$, $t=\log r$. On $[j,j+1]\times\Sph$ minimize its distance from $a\varphi$ over real $a$, obtaining $a_j,b_j$ as in Lemma~\ref{rate}. If $e^{qj}b_j$ is unbounded for $0<q<1$, the record and tail maximum selection of Lemma~\ref{rate} gives
\[
 b_{j+l}\le b_j\max(1,e^{-ql}).
\]
Subtract the exact model $a_j\varphi$ and divide by $b_j$ as before. The first-order change of sign in time preserves ellipticity of the difference equation. The common-face bound \eqref{adj} yields the same linear growth to the right and $O(e^{-qt})$ growth to the left for a limiting field of distance one from the model line. Passing to $z=t-h(\omega)$ and multiplying by $e^{\nu h}$ preserves these bounds. Projection onto each eigenfunction excludes positive exponents at the right and all negative ones at the left, including a possible repeated negative root with a linear prefactor. The remaining zero mode gives a contradiction. Summation of \eqref{adj} and interior estimates yield
\[
 \|Y\|_{C^l([j,j+1]\times\Sph)}=O(e^{-qj})
\]
for every fixed $l$.

\smallskip\noindent\emph{Crossing the translation mode.}
In the space with weight $e^{az}$ the multiplier of $\mathscr L_-$ is
\[
 -\xi^2+a^2-Da+\Lambda-\mu_j+i(D-2a)\xi .
\]
For $0<a<D/2$ its only possible zeros require $\xi=0$ and $\mu_j=(\nu-a)(\nu-a+\beta)$. Off those weights the argument of Lemma~\ref{inverse} gives the same two-derivative gain. Choose $\eta/2<q<1$ and $0<a<q$. For a cutoff equal to one on a right tail and zero to the left, the image of the cut-off solution under $\mathscr L_-$ lies in both weighted spaces at $a$ and $\eta$. This uses the rate $2q>\eta$ for the quadratic term. Subtracting the inverse at weight $\eta$ as in Section~\ref{realization} leaves only the exponent $-1$ in $(-\eta,-a)$. Reversing the change of variables, its angular part is a multiple of $\partial_xP$ restricted to the unit sphere. Consequently, with $C$ independent of $\eta$ by uniqueness of the projected coefficient,
\[
 u(X)-u(0)=A_\infty P(X)+C\partial_xP(X)+O(r^{\nu-\eta})
\]
in the original notation, with the corresponding derivative bounds. Taylor's formula on scaled annuli gives
\[
 D^j\!\left(P(X-be_1)-P(X)+b\partial_xP(X)\right)=O(r^{\nu-2-j})
\]
for every fixed $b$. Taking $b=-C/A_\infty$ proves \eqref{outest}. As $\partial_xP(e_1)=1$, evaluation along the positive axis gives the unique center
\[
 b=-\frac1{A_\infty}\lim_{R\to\infty}
 R^{1-\nu}\left(u(Re_1)-u(0)-A_\infty R^\nu/\nu\right).
\]
\end{proof}
The term at relative order one cannot in general be omitted before centering. Indeed a nonzero translate of $P_K$ has precisely that term. Subtracting its central value makes an error of order one in absolute size, allowed by $\eta<d_2^{\infty}\le\nu$.

\section{Uniform decay at each meridian index}\label{uniform}
\subsection{The loss of a uniform constant}
The normalization by $S(r)$ in Section~\ref{scale} gave solution-dependent constants. A sequence whose index stays fixed can still develop nearby critical points, as the example below illustrates. We compare the same solution at two selected radii before passing to the limit. The two limiting functions need not initially be identified with one another.
The classification at infinity and Corollary~\ref{one} are available before the uniform estimate and do not use Proposition~\ref{center}.

\begin{proof}[Proof of Theorem~\ref{sharp}]
Normalize $X_0=0$, $R=1$, $u(0)=0$ and $\max_{\overline B_1}|\nabla u|=1$. If necessary restrict the domain to a slightly larger centered ball. Set $\lambda=\lambda_k$. If the estimate fails, take normalized solutions $u_j$ of central index at least $k$ and radii $\rho_j\in(0,1)$ for which $H_j(\rho_j)\to\infty$, where
\[
 S_j(s)=\max_{\overline B_s}|\nabla u_j|,\qquad H_j(s)=s^{-\lambda}S_j(s).
\]
Choose $r_j$ maximizing $H_j$ on $[\rho_j,1]$ and put $M_j=H_j(r_j)$. Since $H_j(1)=1$ and $H_j$ is continuous, there exists $R_j>r_j$ with $H_j(R_j)=M_j/2$ for all large $j$. Since $S_j\le1$, we have $R_j\le(2/M_j)^{1/\lambda}\to0$.
Since $H_j(sL)\le M_j$ throughout the admissible range $1\le L\le 1/s$ and $H_j(s)\ge M_j/2$ at the two selected scales, we obtain for either $s=r_j$ or $s=R_j$,
\begin{equation}\label{record}
 S_j(sL)/S_j(s)\le2L^\lambda,\qquad 1\le L\le 1/s.
\end{equation}

\smallskip\noindent\emph{The two limits.}
For each of the two sequences of scales consider $v_{j,s}(X)=u_j(sX)/(s S_j(s))$. By \eqref{record}, \eqref{holder} on $B_{2L}$ for each fixed $L\ge1$ and all large $j$ and diagonal extraction, both sequences converge along a common subsequence in $C^1_{\mathrm{loc}}(\R^n)$. Each limit $v$ is entire, axially symmetric and $p$-harmonic, with
\[
 v(0)=0,\quad \nabla v(0)=0,\quad
 \max_{\overline B_1}|\nabla v|=1,\quad
 \max_{\overline B_L}|v|\le 2 L^{1+\lambda}\quad(L\ge1).
\]
In particular $v$ is nonaffine. Denote by $i(v,0)$ its local meridian index and by $K(v)$ its total signed-meridian index.

\smallskip\noindent\emph{Trapping the index.}
Choose a small signed meridian circle enclosing no zero of the limiting gradient other than the one at zero. The gradient is nonzero on the circle. Uniform convergence there and homotopy invariance imply that its degree is the sum of the indices of all zeros of the approximating gradient inside. The center contributes at least $k$, and every other contribution is positive by Lemma~\ref{away} and Proposition~\ref{isolated}. Positive dilations and positive scalar multiplication preserve winding. Thus
\[
 i(v,0)\ge\limsup_{j\to\infty}i(u_j,0)\ge k.
\]
This argument allows additional zeros to collapse into the origin.

By Theorem~\ref{liouville}, $v$ has a nonzero leading term at infinity of degree $1+\lambda_{K(v)}$. The growth bound and strict ordering of the exponents give
\[
 k\le i(v,0)\le K(v)\le k.
\]
Thus every zero of the meridian gradient is at the origin, which is also the only critical point in space. By Corollary~\ref{one} and the normalization,
\[
 v=\pm P_k/B_k,\qquad B_k=\max_{\overline B_1}|\nabla P_k|.
\]
This holds for both limits. In particular any subsequence with central indices strictly larger than $k$ is already ruled out. Convergence is smooth on compact annuli by local uniform ellipticity there.

\smallskip\noindent\emph{Excluding intermediate zeros using the outer circle alone.}
The signed meridian circle of radius $R_j$ is free of zeros and has degree $k$ for large $j$ by convergence of the outer rescaling. Since the origin already contributes at least $k$, additivity and positivity imply that it contributes exactly $k$ and is the only zero in the closed disk. No estimate uniform in $j$ on intermediate annuli has been invoked. Choose one sign for each $u_j$ so that $\partial_x u_j(se_1)>0$ for all $0<s\le R_j$. Both normalized limits now have positive sign. On the upper half-annulus the unique lift fixed at zero on the positive half-axis has value $k\pi$ on the negative half-axis, since reflection doubles the angular increment. Smoothness up to the two edges follows from nonvanishing, with no bound uniform in $j$ required.

\smallskip\noindent\emph{The two time faces.}
Use $\ell_j=\log|\nabla u_j|$ in meridian cylinder coordinates $t=\log r$ and polar angle $\phi$. At both $s=r_j,R_j$ smooth convergence on the rescaled unit sphere gives
\[
 \frac{\partial_x u_j(se_1)}{S_j(s)}=B_k^{-1}+o(1),\qquad
 \|\partial_\phi\ell_j(\log s,\cdot)-q_k'\|_\infty=o(1).
\]
In the second estimate the normalization drops out under angular differentiation. Compare with the stationary model of index $k$. The endpoint functionals of Lemma~\ref{kato} are bounded in modulus by $\pi$ times the last norm, independently of any discontinuities of the sign. Setting $A_j(s)=s^{-\lambda}\partial_xu_j(se_1)$, the integral comparison yields
\[
 \left|\log\frac{A_j(R_j)}{A_j(r_j)}\right|
 \le\int_{\log r_j}^{\log R_j}|\ell_{j,t}(t,0)-\lambda|\,\dd t
 \le\mathcal P_j(\log R_j)-\mathcal P_j(\log r_j)=o(1).
\]
Yet $A_j(s)=H_j(s)(B_k^{-1}+o(1))$ on the two faces, so the ratio tends to $1/2$. This contradiction proves the claim. The normalized model $P_k$ has index $k$ and gradient maximum proportional to $r^{\lambda_k}$, which proves sharpness.
\end{proof}

\subsection{Why the degree argument uses an inequality}
For $p=2$, $n=3$ consider the axial harmonic polynomials
\[
 U_\eps=x^3/3-xy^2/2+\eps(x^2/2-y^2/4).
\]
Their complex gradients are $x^2-y^2/2+\eps x+i y(x+\eps/2)$. For $\eps>0$ the two zeros $(0,0)$ and $(-\eps,0)$ each have Jacobian $\eps^2/2>0$. Indeed $x=-\eps/2$ makes the real part strictly negative, so both zeros are axial. They coalesce into an isolated zero of index two at $\eps=0$, by degree on a fixed circle. Hence equality of the central indices cannot be inferred from convergence alone.

The same family illustrates the scale restriction in Proposition~\ref{compact} even at fixed central index one. Take $\eps_j=2+1/j$. The annulus $1/2\le |X|\le2$ is free of critical points, yet $|\nabla U_{\eps_j}(-2e_1)|=2/j$ while $|\nabla U_{\eps_j}(e_1)|=1+\eps_j$. Dilations move this example to arbitrarily small scales. Hence absence of zeros on a single annulus does not give a uniform positive lower bound there after normalization.

\section{Consequences and examples}\label{conseq}
\subsection{Order, doubling and classification}
Write $w=u-u(X_0)$ at the axial critical point in Theorem~\ref{expansion}. For every $0<q<\infty$ we have
\[
 \lim_{r\downarrow0} r^{-n-q\nu_k}\int_{B_r(X_0)}|w|^q
 =|A|^q\int_{B_1}|P_k|^q>0,\quad
 \lim_{r\downarrow0}\frac{\max_{B_{2r}(X_0)}|\nabla u|}
 {\max_{B_r(X_0)}|\nabla u|}=2^{\lambda_k},
\]
where maxima on balls denote suprema. Both formulas follow by rescaling and uniform convergence on closed balls. In particular the ratio of the two unnormalized integrals of $|w|^q$ at $2r$ and $r$ tends to $2^{n+q\nu_k}$.

Every nonzero entire axially symmetric homogeneous $p$-harmonic function of degree $\nu>1$ is a scalar multiple of some $P_k$. Indeed it has a critical point at zero, and \eqref{limit} for the homogeneous function forces $\nu=\nu_k$ by evaluating at a point of nonzero value and using the nonzero limit in the uniform norm. In particular \eqref{match} exhausts the degrees above one within this class.

\subsection{Length of the path of spherical amplitudes}
There is a quantitative difference between a change in direction
inside one harmonic degree and the transfer between different
degrees. At an axial critical point the latter has finite total
variation, with a sharp leading constant. For a smooth function $F$
on the sphere let $\Pi_l F$ denote its spherical harmonic projection
of degree $l$. Use the seminorm
\[
 |F|_*^2=\sum_{l\ge1}l\|\Pi_l F\|_{L^2(\Sph)}^2 .
\]
For $f_r(\omega)=u(X_0+r\omega)-u(X_0)$ set
\[
 a_l(r)=\sqrt l\,\|\Pi_l f_r\|_{L^2(\Sph)}/|f_r|_*,\quad l\ge1.
\]
Write $\operatorname{Var}_{(0,r]}a$ for the supremum of the sums
of successive $\ell^2$ distances over finite partitions in $(0,r]$.
With the normalization and range of $\eta$ in Theorem~\ref{mainrate},
\begin{equation}\label{pathlength}
 \operatorname{Var}_{(0,r]}a
 =\frac{|B|\,|\Psi|_*}{|A|\,|\varphi|_*}r^\delta+O(r^\eta).
\end{equation}
Indeed $\varphi$ and $\Psi$ have opposite parity under reflection
across the equator. The coefficients in \eqref{SL} are invariant
under reflection, the eigenfunctions are simple with consecutive
zero counts, and the factor involving $h$ in \eqref{gaps} is even.
By axial symmetry equatorial reflection acts as the antipodal
map on these functions. Thus their harmonic degrees are disjoint.
Both seminorms are positive by the nodal counts.

Modulo constants, \eqref{second} gives
\[
 \frac{f_r}{|f_r|_*}=
 \frac{A\varphi}{|A|\,|\varphi|_*}
 +r^\delta\frac{B\Psi}{|A|\,|\varphi|_*}+O_*(r^\eta)
\]
with the same error bound after applying $r\partial_r$ to the
expansion. Here orthogonality and $\eta<2\delta$ remove the
quadratic normalization error. The derivative estimates in
\eqref{second} imply the required seminorm estimates by the
spherical $H^1$ bound. Taking norms degree by degree is
$1$-Lipschitz from this seminorm to $\ell^2$. Apply this to
each increment of a finite partition and integrate the derivative
of the normalized profile on each subinterval. Taking the supremum
gives the upper bound in \eqref{pathlength} without differentiating
a norm at a vanishing component.
For the lower bound take the distance from the limiting vector
at zero and retain only the degrees of the parity of $\Psi$.
In particular along any decreasing sequence starting at $r$,
the absolute sum of the pairings of successive amplitude increments
with arbitrary unit vectors in $\ell^2$ is bounded by
\eqref{pathlength}. The realization assertion of
Theorem~\ref{mainrate} permits a strictly positive leading constant.

\subsection{Sharp displacement of the nodal sheets}\label{nodal}
Center at the critical point and subtract the central value. Use $\nu,\delta,\varphi,\Psi$ as in Sections~\ref{lin}--\ref{spec}, and take $\eta$ as in Theorem~\ref{mainrate}. By \eqref{limit}, $r^{-\nu}u(r\,\cdot)$ has exactly one zero near each simple nodal angle of $\varphi$ in the upper meridian and no others for sufficiently small $r$. The implicit function theorem gives smooth angular graphs on this punctured interval. Rotation gives $k+1$ sheets separating a small punctured ball into $k+2$ connected regions of alternating sign, including the two polar caps. The connectedness follows from $n\ge3$ and the strict ordering of the graphs.

Let $\phi_i$ be a zero of $\varphi$. It is interior and simple by $|g|>0$. By \eqref{second} and the implicit function theorem the local nodal sheet has angular coordinate
\[
 \phi_i(r)=\phi_i-\frac{B\Psi(\phi_i)}{A\varphi'(\phi_i)}
                   r^\delta+O(r^\eta).
\]
The same expansion holds after applying $r\partial_r$ to its displayed terms, with error $O(r^\eta)$, by differentiating the implicit equation and using $\eta<2\delta$. In fact $\Psi(\phi_i)\ne0$ for every $i$. To see this, on each nodal interval of $y_{J_0}$ suppose $y_{J_0+1}$ has no interior zero. Change signs locally so both are positive inside. Write $u_0=y_{J_0}$, $v_0=y_{J_0+1}$ with these signs. Then
\[
 [\sin^{n-2}\phi\,\rho c(u_0v_0'-v_0u_0')]'
 =-(\mu_{J_0+1}-\mu_{J_0})\sin^{n-2}\phi\,\sigma u_0v_0<0.
\]
The bracket is nonpositive on the left and nonnegative on the right, with value zero at a pole, a contradiction. There are exactly $J_0+1$ intervals and as many zeros of $v_0$, proving strict interlacing. Thus for $B\ne0$ the displacement has exact order $r^\delta$ on every sheet. Disjoint neighborhoods of the zeros and uniform convergence exclude any other sheets. Along the positive axis, if $\partial_1P(e_1)=1$, the logarithmic derivative satisfies
\[
 r\partial_r\log|\partial_1u(re_1)|=\nu-1+O(r^\delta).
\]

\subsection{The conformal case}
There is a nonlinear instance where the local gap is explicit. Here $p=n\ge3$, and we use invariance under conformal changes of the independent variable, as in the discussion of inversion in \cite{Kelvin}.

\begin{proposition}[The conformal gap]\label{conformal}
For $p=n$ the gap $\delta$ in Theorem~\ref{mainrate} is one for every $k\ge1$. The angular correction is a nonzero multiple of $e^{q_k(\phi)}\cos(\alpha(\phi)+\phi)$.
\end{proposition}
\begin{proof}
Let $I(X)=X/|X|^2$. The composition $F_a(X)=I(I(X)-ae_1)$ extends smoothly across zero by
\[
 F_a(X)=\frac{X-a|X|^2e_1}{1-2ax+a^2|X|^2}.
\]
It preserves axial symmetry and is conformal on a small ball. Indeed the derivative of inversion is an orthogonal reflection times a scalar. For a conformal change $F_a$ with length factor $\sigma_a$, the energy density of $P_k\circ F_a$ is $\sigma_a^n|\nabla P_k|^n\circ F_a$ and the absolute Jacobian is $\sigma_a^n$. Change of variables in compactly supported variations proves $n$-harmonicity there.

Differentiation at $a=0$ on punctured annuli gives an axial Jacobi field
\[
 \nabla P_k(X)\cdot(2xX-r^2e_1)
 = r^{\nu_k+1}e^{q_k(\phi)}
       \big(\cos\alpha\cos\phi-\sin\alpha\sin\phi\big).
\]
At every zero of $\cos(\alpha+\phi)$ one has
$\sin\alpha\cos\alpha=\sin\phi\cos\phi$. With $d=1/(n-1)$ and $md=1-d$, equation \eqref{ode} reduces there to
\[
 a(\alpha)\alpha'=\lambda_k+\sin^2\phi+d\cos^2\phi>0 .
\]
Thus $\alpha+\phi$ crosses each odd half-multiple of $\pi$ between $0$ and $(k+2)\pi$ exactly once. The field has $k+2$ interior angular zeros. The count in Section~\ref{spec} gives $\gamma_{k+2}^+=\nu_k+1$, proving the claim.
\end{proof}
In fact $F_a(r\omega)=rF_{ar}(\omega)$. Taylor expansion in $ar$ therefore realizes the nonzero correction for every $a\ne0$, independently of the weighted construction.

There is a corresponding normalization for an arbitrary solution in the conformal case. Denote the explicit angular field of Proposition~\ref{conformal} by
\[
 \Phi(\phi)=e^{q_k(\phi)}\cos(\alpha(\phi)+\phi).
\]
Write the actual second term as $C r^{\nu_k+1}\Phi$ with this normalization. Since $F_a$ is tangent to the identity at zero, Taylor's theorem on the unit annulus and \eqref{second} give
\begin{align*}
 u(F_a(X))-u(0)
   &=A P_k(X)+(C+aA)r^{\nu_k+1}\Phi(\phi)
       +O(r^{\nu_k+\eta}).
\end{align*}
Here we used $1<\eta<2$ within the admissible range, so terms of relative order two are absorbed. This follows with derivatives as well, since $F_{ar}$ and its inverse are uniformly smooth on a fixed enlarged annulus for small $r$. The unique member of this one-parameter family that cancels the correction is $a=-C/A$.

At any nodal angle $\phi_i$, the polar identities in the proof of Proposition~\ref{profile} give
\[
 \Phi(\phi_i)=-e^{q_k(\phi_i)}\sin\alpha(\phi_i)\sin\phi_i,\qquad
 \varphi'(\phi_i)=-e^{q_k(\phi_i)}\sin\alpha(\phi_i).
\]
Thus in this case every sheet satisfies the same normalized law
\[
 \lim_{r\downarrow0}\frac{\phi_i(r)-\phi_i}{r\sin\phi_i}=-C/A .
\]
This identity uses the angular field before unit normalization in the weighted space.

\subsection{Examples}
For $p=2$, the rotationally invariant harmonic polynomial of each degree $l\ge2$ exists by the recurrence in Lemma~\ref{analytic} with $a_0=1/l$. The classification just proved and the strict ordering of the integer harmonic degrees yield $\nu_k=k+1$. The first two normalized models are
\[
 P_1=\frac12\left(x^2-\frac{|z|^2}{n-1}\right),\qquad
 P_2=\frac{x^3}{3}-\frac{x|z|^2}{n-1}.
\]
Here and throughout the normalization is on the gradient. For example $P_1$ has two nodal angles with $|\tan\phi|=\sqrt{n-1}$.

The distinction between counting orbits and counting signed representatives is visible already for the harmonic family $U_b=P_2+bx$. Its meridian gradient is
\[
 f_b=x^2-y^2/(n-1)+b+2i xy/(n-1).
\]
For $b<0$ the two zeros are $(\pm\sqrt{-b},0)$. For $b>0$ they are $(0,\pm\sqrt{(n-1)b})$, a single orbit in space. At each of these simple zeros the Jacobian is $4x^2/(n-1)+4y^2/(n-1)^2>0$. At $b=0$ the zeros merge into one zero of index two. In all three cases $K=2$ and the leading degree at infinity is three.

\subsection{Prescribed axial configurations in the harmonic case}
One can check the local and global index conventions simultaneously on harmonic polynomials of arbitrary degree. Let $a_1,\ldots,a_s$ be distinct real numbers, let $k_i$ be positive integers, and put $K=\sum_i k_i$. Fix $c\ne0$ and choose a polynomial $F$ with
\[
 F'(x)=c\prod_{i=1}^s(x-a_i)^{k_i}.
\]
Define
\[
 U(x,z)=\sum_{j=0}^{\lfloor(K+1)/2\rfloor}
 \frac{(-1)^j F^{(2j)}(x)|z|^{2j}}
 {4^j j!\,((n-1)/2)_j},
 \qquad
 (q)_j=\prod_{l=0}^{j-1}(q+l),\quad (q)_0=1 .
\]
To see that $\Delta U=0$, use
$\Delta_z |z|^{2j}=2j(2j+n-3)|z|^{2j-2}$. The term containing $F^{(2j)}$ in the transverse Laplacian cancels the term with index $j-1$ in the axial second derivative. The final unmatched derivative vanishes by degree. We have $U(x,0)=F(x)$.

Near $a_i e_1$ the first nonconstant Taylor term on the axis has degree $k_i+1$. The formula for $U$ takes each monomial in the axial Taylor series to a homogeneous polynomial of the same degree. It follows that the leading term at $a_i e_1$ is
\[
 c\prod_{l\ne i}(a_i-a_l)^{k_l}\,P_{k_i}(X-a_i e_1)
\]
by uniqueness of the normalized harmonic extension. The gradient of this leading term is bounded away from zero on the centered unit sphere, so the local index is $k_i$ by homotopy. The leading term at infinity is $cP_K$. The same homotopy on a large circle gives degree $K$ and leaves no room for any further positive indices. This verifies the absence of other critical orbits.

The center from \eqref{outest} can also be found directly. On the positive axis,
\[
 F(R)=\frac{c}{K+1}R^{K+1}
 -\frac{c}{K}\left(\sum_i k_i a_i\right)R^K+O(R^{K-1}).
\]
Comparing coefficients gives
\[
 b=\frac{\sum_i k_i a_i}{\sum_i k_i}.
\]
This last formula concerns this harmonic family. The existence of the center for general $p$ was obtained without prescribing the critical set.

\subsection{Values of the shooting parameters}

\begin{center}
\begin{tabular}{cccc}
\toprule
$p$ & $\nu_1$ & $\nu_2$ & $\nu_3$\\
\midrule
$3/2$ & 2.366081 & 3.807931 & 5.275870\\
$2$ & 2.000000 & 3.000000 & 4.000000\\
$3$ & 1.763995 & 2.519466 & 3.272390\\
$4$ & 1.665206 & 2.331188 & 2.997463\\
\bottomrule
\end{tabular}

\smallskip
{\small Approximate homogeneity degrees in dimension three.}
\end{center}
The table illustrates \eqref{match}. For numerical shooting of the branch issuing from the axial harmonic quadratic in dimensions three and four, see also Behn, Diening and Nowak \cite{BDN}. With $h=\pi/(2N)$ we started at $\alpha(h)=h(1+\lambda/(d(m+1)))$, used fourth-order Runge--Kutta up to $\pi/2$, and bisected in $\lambda$. The displayed decimals agree for $N=512$ and $2048$. These are numerical illustrations without certified error bounds. No part of the proof uses them.

\smallskip
We can also compute the gaps without numerical differentiation of the radial profile. Use the coefficients of Section~\ref{spec}, in particular $w_0$ and $d_0$. The cancellation in \cite[(4.3)]{PT} reads
\begin{equation}\label{wprime}
 (\log w_0)'=\frac{m\cot\phi}{d_0}.
\end{equation}
Indeed, by \eqref{amp} and \eqref{ode},
\[
 q_k'=\frac{\beta S_1 C_1-m S_1^2\cot\phi}{d_0}.
\]
In $m\cot\phi+\beta h'+(p-2)q_k'$ the two mixed products cancel. This gives \eqref{wprime} since $d_0=1+(p-2)S_1^2$.

For an axial eigenvalue $\mu>0$, set $\zeta=\sqrt{(p-1)\mu}$ and $v=-d_0 y'/\zeta$. Then
\[
 y'=-\frac{\zeta}{d_0}v,\qquad
 v'=\frac{\zeta}{d_0}y-\frac{m\cot\phi}{d_0}v.
\]
Let $\vartheta$ be the continuous argument of $y+iv$ with $\vartheta(0)=0$. This gives the scalar equation
\[
 \vartheta'=\frac{\zeta-m\cot\phi\sin\vartheta\cos\vartheta}{d_0},
 \qquad\vartheta'(0)=\frac{\zeta}{m+1}.
\]
The initial derivative follows from polar regularity and $d_0(0)=1$. At an eigenvalue, simplicity and reflection of the coefficients imply that $y$ is even or odd about $\pi/2$. Its $j$ zeros and the upward crossings at $y=0$ therefore impose $\vartheta(\pi/2)=j\pi/2$. Conversely each such target extends by the corresponding reflection to a smooth eigenfunction. Strict ordering in $\zeta$ follows by comparison at first contact, since $d_0$ is fixed independently of $\zeta$.

\begin{center}
\begin{tabular}{cccc}
\toprule
$p$ & $k=1$ & $k=2$ & $k=3$\\
\midrule
$3/2$ & 1.043579 & 1.047460 & 1.044566\\
$2$ & 1.000000 & 1.000000 & 1.000000\\
$3$ & 1.000000 & 1.000000 & 1.000000\\
$4$ & 1.019058 & 1.019763 & 1.018080\\
\bottomrule
\end{tabular}

\smallskip
{\small First relative correction $\delta$ in dimension three.}
\end{center}
We used the same two meshes for $\alpha$ and $\vartheta$, starting with their first-order polar expansions and using the stage values of $\alpha$ in $d_0$. Bisection at target $j=k+2$ followed by \eqref{roots} gives the entries. As checks, the targets $k$ and $k+1$ reproduce $\nu_k-1$ and $\nu_k$ respectively within $10^{-7}$ on both meshes. The two constant rows have independent proofs. The other decimals are illustrative and do not imply an inequality for general $p$.

\section{Boundary degree and vanishing order}\label{degreebounds}
We now specialize to the unit ball with nonconstant boundary data. For comparison this part includes the planar case without any symmetry. For $n\ge3$ only axial data are considered in this part.
Let $D\ge1$ be an integer. Let $u$ solve $\Div(|\nabla u|^{p-2}\nabla u)=0$ in the unit ball with nonconstant polynomial trace $g$ of degree at most $D$, $1<p<\infty$. The degree of a trace is the least degree of a polynomial representing it on the sphere. For a ball $B$ write $u_B=|B|^{-1}\int_B u$. Set
\[
 O_x(r)=\left(\frac{1}{|B_r(x)|}\int_{B_r(x)}|u-u_{B_r(x)}|^2\right)^{1/2},
 \qquad h_x=\limsup_{r\downarrow0}\frac{\log O_x(r)}{\log r}.
\]
Interior estimates give
\begin{equation}\label{grad}
 \sup_{B_{r/2}(x)}|\nabla u|\le C(n,p)r^{-1}O_x(r).
\end{equation}
This is Lemma~\ref{transfer} with $a=u_{B_r(x)}$, after division by the volume factor. Its constant is locally uniform in $p$, since the exponent and constant in~\eqref{holder} can be chosen uniformly on compact subintervals of $(1,\infty)$ by the structural bounds in~\cite{Lie}. In particular a local bound on the root mean square controls both the gradient and, by integration from the mean on a smaller ball, the function on compact subsets.

In dimension two Lewis \cite[Theorem 1]{Lewis} proved the full multiplicity bound. Combining it with the local expansion of Iwaniec and Manfredi \cite{IM,AL} gives the following sharp formulation. We include it for comparison. Strong continuation in the plane is classical, see also \cite{GK} for quantitative results. For a related planar counting problem, Liu, Wang and Yang~\cite[Theorem~1.2]{LWY} bound the number of singular zeros of Dirichlet $p$-Laplacian eigenfunctions in terms of their nodal domains. Here the boundary degree controls all interior critical points of a $p$-harmonic function, counted with their indices, regardless of the critical values.

\begin{theorem}[Consequence of Lewis and Iwaniec--Manfredi]\label{plane}
In dimension two, at every interior point,
\[
 h_x\le K_D(p)\le \max\{1,p/(2(p-1))\}D .
\]
Here $K_1=1$ and for $D>1$, $K_D$ is the unique root $s>1$ of
\[
 \frac{s-1}{\sqrt{s(s+b)}}=\frac{D-1}{D},\qquad b=\frac{2-p}{p-1}.
\]
The bound $K_D$ is attained. The linear coefficient is optimal uniformly in $D$.
\end{theorem}

\begin{theorem}[Order bound for axial polynomial traces]\label{ax}
Let $n\ge3$ and $g(X)=G(X_1)$ on the sphere, $\deg G\le D$. There is $C(n,p)<\infty$ such that $h_x\le C(n,p)D$ at every interior point. One can take $C(n,p)\le1+C_n|p-2|$ near two. There are $\epsilon_n,c_n>0$ such that simultaneously for all $D\ge1$
\[
 2\le p\le2+\epsilon_n\quad\Longrightarrow\quad
 h_x\le D-c_n(p-2)(D-1).
\]
For all sufficiently large $D$ depending only on $n$, $h_x\le D$ throughout $2\le p\le 3$.
\end{theorem}
\begin{corollary}[Uniform lower growth on compact subsets]\label{ordcompact}
For $0<\rho<1$, $\eta>0$, and $2\le p\le2+\epsilon_n$, with $\epsilon_n$ reduced to at most one, in the classes above,
\[
 O_x(r)\ge c(n,D,\eta,\rho)\,
 r^{D+\eta}\|g-\bar g\|_{L^2(d\bar\sigma)}
 \quad (|x|\le\rho,\ 0<r\le(1-\rho)/2).
\]
Here $d\bar\sigma$ is probability surface measure, $\bar g$ the corresponding mean. In the plane any compact interval in $[2,\infty)$ is admissible with the constant also depending on the interval.
\end{corollary}
The winding estimate in the next section is common to both cases.
We prove Theorem~\ref{plane} in Section~\ref{planeproof} and
Theorem~\ref{ax} at the end of Section~\ref{axproof}, after proving
the uniform slope estimate. Section~\ref{compactproof} proves
Corollary~\ref{ordcompact} by compactness.
\section{Boundary winding}
Use the signed meridian disk with coordinates $(x,y)$, $V(x,y)=u(x,ye)$ for a fixed transverse unit vector $e$, and $f=V_x-iV_y$. In the plane take $V=u$ without reflection. At a zero let $j$ denote the local degree of $f$. In both settings the zeros are isolated and $j>0$, by planar quasiregularity or Lemma~\ref{away} and Proposition~\ref{isolated}.
The planar assertion below is precisely Lewis's theorem for nonconstant traces. Our proof uses his regularization and winding strategy. The additional step in higher dimensions is the local analysis at the poles of an invariant harmonic polynomial and at the zeros away from the axis.
\begin{lemma}[Boundary degree and total interior index]\label{budget}
In the open disk one has $\sum j\le D-1$. In the axial case an off-axis orbit contributes twice its local index.
\end{lemma}
\begin{proof}
Approximate the boundary trace in its finite dimensional space by traces with only simple stationary points on the circle. In the axial case choose $G'$ with simple roots and $G'(\pm1)\ne0$, by adding a small constant to the derivative. In the plane the perturbations $a\cos t+b\sin t$ producing a multiple zero of the derivative form the image of a smooth curve in the parameter plane, by solving the two linear equations. In either case the angular derivative has at most $2D$ zeros.

For such a fixed trace first use the regularized flux
$(\epsilon+|\xi|^2)^{(p-2)/2}\xi$, $\epsilon>0$. We detail the regularity used here. The minimizing solution is Lipschitz by affine upper and lower barriers at each boundary point and comparison on translated intersections, as follows. At a sphere point $\xi$ use $g(\xi)+\nabla g(\xi)\cdot(X-\xi)\pm C(1-X\cdot\xi)$ for a smooth representative of the data. Taylor's inequality on the sphere and $|X-\xi|^2=2(1-X\cdot\xi)$ there give the comparison, hence $|u(X)-g(\xi)|\le L|X-\xi|$. On $B_1\cap(B_1-z)$ compare $u(X+z)$ with $u(X)\pm L|z|$ using these boundary inequalities. Thus the Lipschitz bound depends only on the $C^2$ norm of the data. For fixed $\epsilon$ one can extend the radial flux magnitude beyond $L+1$ by smoothly interpolating its derivative to a positive constant and integrating. Both the radial derivative and the ratio of magnitude to radius are then bounded above and away from zero. This gives a smooth uniformly elliptic flux agreeing with the original on the gradient range. Boundary gradient regularity followed by Schauder bootstrapping gives smoothness up to the sphere. No uniform boundary estimate as $\epsilon\downarrow0$ is used. Interior $C^{1,\alpha}$ estimates for the regularized equations are uniform as $\epsilon\downarrow0$ by the structural gradient estimates of Lieberman \cite{Lie}: the radial flux magnitude $a(t)=t(\epsilon+t^2)^{(p-2)/2}$ satisfies
\[
 \min(1,p-1)\le ta'(t)/a(t)\le\max(1,p-1).
\]
Consequently the solutions converge in $C^1_{\rm loc}$ by compactness, passage in the flux and uniqueness. The same compactness applies as the approximating traces tend to $g$.

For a fixed regularization there are circles of radii tending to one on which the meridian gradient is nonzero. Here are details to avoid a transversality assumption at the boundary. The solution is real analytic in the interior by analytic elliptic regularity \cite{Mor}. At a critical point the first nonconstant Taylor term is a nonzero homogeneous harmonic polynomial of degree $l\ge2$, since the principal matrix there is scalar. In the plane its complex gradient on the unit circle is a nonzero multiple of $e^{i(l-1)t}$. At an off-axis point the same argument applies in the meridian, since the drift $(n-2)V_y/y$ has strictly higher order than the principal term. At an axial point the leading polynomial is rotationally invariant. Its angular factor $Y$ solves
\[
 (\sin^{n-2}t\,Y')'+l(l+n-2)\sin^{n-2}t\,Y=0 .
\]
It cannot vanish together with $Y'$ inside $(0,\pi)$ by uniqueness. Its value at a pole is nonzero, since a homogeneous invariant polynomial is a sum of $x^{l-2j}|z|^{2j}$ and harmonicity determines all coefficients from the first. Its gradient on the meridian circle is thus nonvanishing. This proves isolation in every case. For completeness, $Y$ as a polynomial of $\cos t$ is orthogonal to polynomials of lower degree for the weight $(1-x^2)^{(n-3)/2}$ by spherical harmonic orthogonality. Multiplying by the product of the linear factors at its sign changes shows that it has $l$ simple interior zeros. Normalize $Y(0)>0$. The rotated complex gradient on the upper semicircle is $lY-iY'$. At each zero of $Y$ its phase derivative equals $l>0$, and these are its only crossings of the imaginary axis. Its argument thus increases by $l\pi$ in net value, since both endpoints are real. Conjugate reflection doubles this change, and undoing the rotation gives index $l-1$. Thus all regularized indices are positive.

On a circle of radius $s$ close to one avoiding the zeros, write
\[
 e^{it} f(se^{it})=V_s-i s^{-1} V_t .
\]
The imaginary part has at most $2D$ zeros by $C^1$ convergence of $V_t$ to the Morse boundary derivative for this fixed regularization. On each intervening arc the argument varies by at most $\pi$ in absolute net change. The degree of $f$ is therefore at most $D-1$. Positivity bounds the sum on any finite collection of disjoint interior isolating disks. For the limiting solution choose these disks first and pass successively to sufficiently close smooth traces and sufficiently small regularizations. Boundary degrees on the disks are preserved by uniform convergence there. This proves the claim without any restriction on boundary critical points of $u$. Reflection conjugates source and target, preserving local degrees.
\end{proof}

\section{Planar order and off-axis estimates}\label{planeproof}
\begin{proof}[Proof of Theorem~\ref{plane}]
At a regular point $h_x=1$. At an isolated critical point of index $j$, the Iwaniec--Manfredi representation in \cite[Section 2]{AL} gives in centered coordinates $|\nabla u|=2|\xi|^j$ and
\[
 |z|\asymp |\xi|^\gamma,\qquad
 \gamma=\tfrac12\left(\sqrt{4(j+1)^2(p-1)+j^2(p-2)^2}-jp\right).
\]
Indeed the leading angular term has modulus bounded below by
$|A_{j+1}|(1-|\epsilon_{j+1}|)>0$ and the remaining series is of higher order uniformly by the square summability in that representation and the linear growth of its exponents. Integration along segments and \eqref{grad} give $O_x(r)\asymp r^{1+j/\gamma}$. Squaring the identity for $\gamma$ gives $\gamma^2+jp\gamma=(2j+1)(p-1)$, so $(\gamma+j)(\gamma+(p-1)j)=(p-1)(j+1)^2$. Substitution gives $1+j/\gamma=K_{j+1}$. The function on the left of the defining equation for $K_D$ is increasing from zero to one because $b>-1$ and $(2+b)s+b>0$. Lemma~\ref{budget} now gives the first bound.

For $b\le0$ one has $K_D\le D$. For $b>0$, $D>1$, solve for $b$ as a function of $s\ge D$,
\[
 b(s)=\frac{(s-D)(2D-1-D/s)}{(D-1)^2}
 \ge \frac{2(s-D)}{D-1}.
\]
Thus $K_D\le D+b(D-1)/2$. The trace $\cos(Dt)$ attains $K_D$ at zero. Indeed rotation by $\pi/D$ changes the sign, so for $D>1$ the origin is critical. Specifically $f(e^{i\pi/D}z)=-e^{-i\pi/D} f(z)$. On a small circle the change of argument of $f$ over that angle is $\pi-\pi/D$ modulo $2\pi$, independent of the starting angle by continuity. The index is congruent to $D-1$ modulo $2D$ and Lemma~\ref{budget} forces equality. Finally $K_D/D\to1+b/2$ for $b>0$ by the displayed formula for $b(s)$, and $D=1$ gives equality for the linear coefficient when $b\le0$.
\end{proof}

\begin{theorem}[Exact logarithmic order off the axis]\label{offexact}
At a critical point $X_0$ off the axis of any nonconstant axial solution,
let $j$ be the index of the upper meridian zero. Put $\kappa=K_{j+1}(p)$.
For every $a<\kappa<b$ and all sufficiently small $r$,
\begin{equation}\label{off}
 c r^b\le O_{X_0}(r)\le C r^a,\qquad
 \lim_{r\downarrow0}\frac{\log O_{X_0}(r)}{\log r}=\kappa .
\end{equation}
\end{theorem}
\begin{proof}
Write $X_0=(x_0,z_0)$, $y_0=|z_0|>0$, $e=z_0/y_0$ and
$\zeta_0=(x_0,y_0)$. For small $r<y_0$ the meridian projection of
$B_r(X_0)$ is exactly the disk $D_r(\zeta_0)$, by the reverse triangle
inequality and the lift $(x,y)\mapsto(x,ye)$. Thus
$S(r)=\sup_{B_r(X_0)}|\nabla u|=\sup_{D_r(\zeta_0)}|f|$.
By the factorization in Lemma~\ref{away},
$|f|\asymp|\varphi-\varphi(\zeta_0)|^j$ with $\varphi$ quasiconformal.
Local quasisymmetry of $\varphi$~\cite{AIM} gives $S(2r)\le C S(r)$. Indeed for $|\zeta-\zeta_0|\le 2r$ and $|\xi-\zeta_0|=r$, the ratio $|\varphi(\zeta)-\varphi(\zeta_0)|/|\varphi(\xi)-\varphi(\zeta_0)|$ is uniformly bounded for all small $r$.

Consider
\[
 V_r(Y)=\frac{V(\zeta_0+rY)-V(\zeta_0)}{r S(r)},\qquad
 \Div\big((y_0+rY_2)^m|\nabla V_r|^{p-2}\nabla V_r\big)=0 .
\]
On each fixed disk the gradients are bounded by iterated doubling.
Restriction of the ambient interior estimates to the plane through
$e$ gives local $C^{1,\gamma}$ bounds. Along a subsequence $V_r$
converges in $C^1_{\loc}$ to an entire planar $p$-harmonic $W$ with
$\sup_{D_1}|\nabla W|=1$ and $\nabla W(0)=0$. On a small circle
about zero the limiting complex gradient has degree $j$ by uniform
convergence and isolation of the original zero. Any other limiting
zero would have positive degree on a small enclosing circle missing
zero, whereas the approximants have degree zero there. This is impossible.

For $w(Y)=W(Y_1,e\cdot Y')$ on $\R^n$ denote its centered oscillation
at zero by $O_w$. Since $(|z_0+rY'|-y_0)/r\to e\cdot Y'$ locally
uniformly, $O_{X_0}(rs)/(rS(r))\to O_w(s)$ at each fixed $s>0$.
The planar computation in the proof of Theorem~\ref{plane} gives
$\sup_{D_s}|\nabla W|\asymp s^{\kappa-1}$ near zero. The lift $w$
is $p$-harmonic by product testing. Segment integration and
\eqref{grad} therefore give $O_w(s)\asymp s^\kappa$.

Write $O=O_{X_0}$. There exist $N$ and $r_0>0$ such that at each
$r\le r_0$ some $s=2^{-l}$, $1\le l\le N$, satisfies
\[
 s^b O(r)< O(sr)< s^a O(r).
\]
Otherwise take $r_i\downarrow0$ failing for the first $i$ choices.
For the resulting limit the strict inequalities hold for every
sufficiently small fixed dyadic $s$, a contradiction since $O_w(1)>0$.
Iterate these variable steps starting at $r_0$. Both estimates telescope,
and consecutive radii differ by a factor at most $2^N$. Monotonicity
of $r^{n/2}O(r)$ fills the gaps. Taking logarithms proves the limit.
\end{proof}
For polynomial traces Lemma~\ref{budget} counts both reflected zeros,
so $j\le\lfloor(D-1)/2\rfloor$. In particular $h_x\le D$ off the
axis for every $p\ge2$ by Theorem~\ref{plane}.

\section{Parameter dependence of the axial spectrum}\label{axproof}
The phase equation is the one used by Kauranen and Siltakoski \cite{KSi}. For the first nonaffine target see also Oh \cite{OhAx}. Kadyrbekov and Kadirbekov \cite{KK} announce two-term asymptotics for Dirichlet cone modes. At the equator that boundary condition selects odd function degrees at $p=2$, i.e.\ even gradient indices. We estimate the parameter derivative directly for both parities. We make no priority claim for the undifferentiated asymptotic formula.
Let $m=n-2$, $d=1/(p-1)$, $T=\pi/2$, $A=(1+d)/2$. Write $\lambda_k$ for the gradient degree of axial index $k$. We prove, uniformly on every compact subinterval of $0<d<\infty$,
\begin{equation}\label{ordmain}
 \partial_d\lambda_k=\frac{k}{2}+O_{n,I}(1),\qquad d\in I.
\end{equation}
A bound on the remainder of $\lambda_k$ alone would not justify differentiation.

With $a=\sin^2\alpha+d\cos^2\alpha$ introduce
\[
 w=A^{-1}\int_0^\alpha a(s)\dd s,\qquad \mu=\lambda/A.
\]
Indeed the phase $\alpha$ of the polar gradient satisfies
\[
 a(\alpha)\alpha'=\lambda+\sin^2\alpha+(m+1)d\cos^2\alpha
                  -md\cot t\sin\alpha\cos\alpha .
\]
The map $w=\alpha+(d-1)\sin(2\alpha)/(4A)$ has derivative $a/A$ bounded above and away from zero. The map commutes with shifts by $\pi$ and fixes every multiple of $T$. The phase equation of Section~\ref{models} becomes
\begin{align*}
 w'&=\mu+G(w,d)+\cot t\,H(w,d),\qquad w(0)=0,\\
 G&=A^{-1}(\sin^2\alpha+(m+1)d\cos^2\alpha),\qquad
 H=-A^{-1}md\sin\alpha\cos\alpha .
\end{align*}
Here $\alpha$ is the inverse function of $w$ at fixed $d$. All coefficients and their derivatives are bounded and periodic in $w$ uniformly for $d\in I$. In particular $H(0,d)=0$, $H_w(0,d)=-m$. The endpoint condition is $w(T)=(k+1)T$.

\subsection*{Control at the singular endpoint}
For large $\mu$, let $s=\mu t$, $W(s)=w(s/\mu)$, $\tau=1/\mu$. Then
\[
 W_s=1+\tau G(W,d)+s^{-1}(s\tau\cot(s\tau))H(W,d).
\]
Set $W=sV$. The equation is
\[
 sV'+(m+1)V=1+\tau G(0,d)+E(s,V,d,\tau)
\]
where $E$ and its first derivatives in $(V,d,\tau)$ are $O(s)$ on bounded sets, including $\tau=0$. This follows by smooth division using $H_w(0,d)=-m$. Integration against $s^m$ gives a contraction on a fixed ball around $(1+\tau G(0,d))/(m+1)$ for $0\le s\le c$ with $c>0$ small. The differentiated integral equation has inverse bounded by the geometric series for the contraction. Thus at $t_0=c/\mu$ the partial derivative $w_d(t_0)$ at fixed $\mu$ is bounded independently of $\mu$. For finite parameters the same argument with $s=t$ gives smooth dependence and
$w_\mu(t)=t/(m+1)+O(t^2)>0$ near zero. The variational equation with source one keeps $w_\mu$ positive up to $T$.

\subsection*{A bounded integrating factor}
Set $B=G_w+\cot t\,H_w$ along the trajectory. For $t_0\le a_0<b_0\le T$,
\[
 \int_{a_0}^{b_0}\cot t\,H_w\dd t
 =\frac{[\cot t\,H]_{a_0}^{b_0}}{\mu}
 +\frac1\mu\int_{a_0}^{b_0}
 \left(\csc^2t\,H-\cot t\,H_w(G+\cot t\,H)\right)\dd t .
\]
This follows by differentiating $H(w(t),d)$ at fixed parameters. The right side is bounded in absolute value by $C/(\mu t_0)$, uniformly in both endpoints. Consequently
\[
 C^{-1}\le\exp\left(\int_{a_0}^{b_0}B\dd t\right)\le C .
\]
We now avoid a logarithmic loss when estimating the source of the $d$ derivative. Both $H$ and $H_d$ (at fixed $w$) have mean zero in $w$. Indeed
\[
 \int_0^\pi H(w,d)\dd w=-\frac{md}{A^2}\int_0^\pi
 \sin\alpha\cos\alpha\, a(\alpha)\dd\alpha=0
\]
by reflection, and differentiation is on a fixed period. For $F=H$ or $H_d$ let $P_w=F$, $P(0,d)=0$. These primitives are periodic and uniformly bounded. Put $L=1$ or $L(t)=\exp(\int_t^T B)$, so $|L|\le C$, $|L'|\le C/t$. Along the trajectory $P'=F(\mu+G+\cot t\,H)$. Thus
\begin{align*}
 \int_{t_0}^T L\cot t\,F\dd t
 &=\mu^{-1}[L\cot t\,P]_{t_0}^T
 -\mu^{-1}\int_{t_0}^T (L\cot t)'P\dd t\\
 &\quad-\mu^{-1}\int_{t_0}^T L\cot t\,F(G+\cot t\,H)\dd t .
\end{align*}
The absolute value is at most $C/(\mu t_0)$, since each integrand after integration by parts is bounded by $C/t^2$. No lower bound on $w'$ is needed. The source of $w_d$ at fixed $\mu$ is $G_d+\cot t\,H_d$. Using the exponential weight in the last identity and the bounded initial value in variation of constants yields $|w_d(T)|\le C$. The equation for $w_\mu$ gives $w_\mu(T)\ge C^{-1}(T-t_0)$ by positivity of the initial value. No derivative of the moving cutoff occurs since both variational equations hold at fixed $t$ before choosing the integration interval.

\subsection*{Return to the eigenvalues}
Integration from $t_0$ with $L=1$, $F=H$ gives $w(T)=\mu T+O(1)$, since $w(t_0)$ is bounded. The selected values $\mu_k$ tend uniformly to infinity by compactness for bounded parameters. Therefore $\mu_k=k+O(1)$ and implicit differentiation yields
\[
 \mu_k'=-w_d(T)/w_\mu(T)=O(1).
\]
Since $\lambda_k=A\mu_k$, this proves \eqref{ordmain}. Finitely many small modes are covered by smooth dependence and strict positivity of $w_\mu(T)$.

\subsection{An exact entropy formula at the harmonic exponent}
For a fixed index $k$ put $l=k+1$. Let $P=r^l Y$ be its harmonic
axial model, and put $Q=l^2Y^2+|\ns Y|^2$. The following
identity computes the derivative of each individual mode:
\begin{equation}\label{axentropy}
 \left.\partial_d\lambda_k\right|_{d=1}
 =\frac{l(l-1)\int_{\Sph}Y^2+
 \tfrac12\int_{\Sph}\big(l(l+n-2)Y^2-|\ns Y|^2\big)\log Q}
 {(2l+n-2)\int_{\Sph}Y^2}.
\end{equation}
In particular the logarithmic integral is unchanged if a constant
is added to $\log Q$. To prove the formula write $s=p-2$,
$\nu=1+\lambda_k$ and let $Y_s$ be the angular factor, normalized
as in Theorem~\ref{expansion}. The polar construction in
Section~\ref{models} and \eqref{match} give $Y_s\to Y$ in $C^1$:
the phase depends continuously on the parameters at the pole by
the contraction there, the amplitude follows by integration of
its equation with fixed initial value, and reflection covers the
second hemisphere. Thus $Q_s=\nu^2Y_s^2+|\ns Y_s|^2$ stays
uniformly positive since $Q>0$. Testing the angular equation against
$Y$ gives
\[
 \int_{\Sph} Q_s^{s/2}\ns Y_s\cdot\ns Y
 =\nu[\nu+n-2+s(\nu-1)]\int_{\Sph} Q_s^{s/2}Y_sY .
\]
Use $Q_s^{s/2}=1+\tfrac s2\log Q+o(s)$ uniformly.
The two terms involving the unweighted pairing of $Y_s-Y$ with
$Y$ cancel by the spherical eigenvalue equation. Divide by $s$,
let $s\to0$, and use $\partial_s d|_{s=0}=-1$ to get
\eqref{axentropy}. In this calculation there is no other
independent axial harmonic of degree $l$. Thus projecting the
first variation onto that degree leaves only the scalar change
of exponent.

\subsection{Strict sign at every index}
\begin{proposition}[Uniform spectral slope near two]\label{signall}
There are $c_n,C_n,\epsilon_n>0$ such that
\[
 c_n k\le\partial_d\lambda_k\le C_n k
 \quad(k\ge1,\ |d-1|\le\epsilon_n).
\]
\end{proposition}
\begin{proof}
By \eqref{ordmain} and smooth dependence at fixed index it suffices
to prove strict positivity at $d=1$ separately for each $k$.
Indeed on $[1/2,3/2]$ let $M_n$ bound the remainder in
\eqref{ordmain}. For $k\ge4M_n$ the derivative lies between
$k/4$ and $3k/4$. For the finitely many remaining indices take
the intersection of the neighborhoods of positivity, shrink to
a closed interval about one, and take extrema of the ratios
$\partial_d\lambda_k/k$ there.
Put $l=k+1$, $m=n-2$, and use $Y,Q,P$ from \eqref{axentropy}.
Write $t$ for the polar angle, and use spherical integrals below.
With $N=\nabla P/|\nabla P|$ on the sphere set
\[
 I=\int Y D^2P[N,N]
 =l(l-1)\int Y^2+\int Y Y'(\log\sqrt Q)' .
\]
Indeed $D^2P[N,N]=\nabla P\cdot\nabla\log|\nabla P|$ and
$|\nabla P|=r^{l-1}\sqrt Q$. Integration by parts in the angular
term uses $\ds(Y\ns Y)=|\ns Y|^2-l(l+m)Y^2$, giving precisely
the numerator in \eqref{axentropy}.
The transverse Hessian entry
$C=lY+\cot t\,Y'$ equals $P_y/y$ at radius one. It is the
restriction of a polynomial of degree $l-2$ since $P$ is a
polynomial in the axial coordinate and $y^2$. Thus $\int YC=0$.
Using $Y''+m\cot t\,Y'+l(l+m)Y=0$ gives
\[
 (\log\sqrt Q)'=-m C Y'/Q,\qquad
 I=l(l-1)\int Y^2 +m\int YC\,\frac{l^2Y^2}{Q}.
 \tag{*}
\]
Here $Y'^2/Q=1-l^2Y^2/Q$, and the constant part drops out
by $\int YC=0$. The polar expressions are understood by continuity.
We treat three cases.

\emph{Degrees $l\ge3$ in dimensions $n\ge4$.}
Let $c=lY/\sqrt Q$ and $s_0=Y'/\sqrt Q$. Then
\[
 YC\,c^2=lY^2(c^2+\cot t\,c s_0)
 \ge \tfrac l2 Y^2(1-\csc t)
\]
by the smaller eigenvalue of the binary quadratic form.
Since $\int\cot t\,YY'=-l\int Y^2$, integrating
$(\cot t\sin^m t)'$ against $Y^2$ yields
\[
 (m-1)\int\cot^2t\,Y^2=(2l+1)\int Y^2 .
\]
Indeed $(\cot t\sin^m t)'=((m-1)\cot^2t-1)\sin^m t$
and $\cot t\sin^m t$ vanishes at both endpoints for $m>1$.
Cauchy--Schwarz in (*) gives
\[
 \frac{I}{l\int Y^2}\ge l-1-
 \frac m2\left(\sqrt{1+\frac{2l+1}{m-1}}-1\right)>0 .
\]
For the last inequality, squaring reduces it to
$4(l-1)(m-1)(m+l-1)>(2l+1)m^2$.
The difference at $l=3$ is $m^2+8m-16>0$ for $m\ge2$,
and its derivative in $l$ is positive for $l\ge3$, $m\ge2$.

\emph{Degrees $l\ge3$ in dimension three.}
Subtract $1/2$ from the fraction in (*) by orthogonality.
Since $C$ is a diagonal entry of a trace-free symmetric
three-by-three matrix, $C^2\le(2/3)|D^2P|^2$. Hence
\[
 \frac{I}{\int Y^2}\ge l(l-1)
 -\frac12\sqrt{\tfrac23 l(l-1)(2l+1)(2l-1)}>0.
\]
Indeed $\int|\nabla P|^2=l(2l+1)\int Y^2$ by spherical
integration by parts, and the same identity at degree $l-1$
applies to each first derivative. Strict positivity is equivalent
to $2l^2-6l+1>0$.

\emph{Degree two in every dimension.}
Write $Y=\theta^t A\theta$ with $A$ symmetric, nonzero and
traceless. Set $Q_i=\theta^t A^i\theta$ and $R=Q_3/Q_2$.
Then $D^2P[N,N]=2R$, and
\[
 I=2\int YR=\frac4n\int\left(Q_4/Q_2-R^2\right)>0 .
\]
Indeed the first equality below uses $-\Delta_S Y=2nY$,
and the second uses $A^2\theta\cdot\theta=Q_2$,
\[
 2n\int YR=\int\ns Y\cdot\ns R
 =4\int(Q_4/Q_2-R^2).
\]
Here $\ns Y=2(A\theta-Y\theta)$ and
$\ns R=2(A^3\theta-RA^2\theta)/Q_2$.
The axial quadratic has no zero eigenvalue by symmetry and trace
zero. The bracket is the variance of the eigenvalues with weights
proportional to their squares times the squared coordinates in an
eigenbasis. Both signs have positive weight almost everywhere.
This completes the proof.
\end{proof}

\begin{proof}[Proof of Theorem~\ref{ax}]
For $D=1$ the solution is affine by uniqueness. Assume $D\ge2$.
A regular point has order one by the first-order Taylor formula.
At an axial critical point of index $k$, \eqref{limit} gives
\[
 r^{-1-\lambda_k}O_x(r)\longrightarrow
 |A|\left(\frac1{|B_1|}\int_{B_1}|P_k-(P_k)_{B_1}|^2\right)^{1/2}>0
\]
since subtraction of the mean commutes with rescaling and $P_k$
is nonconstant. Thus $h_x=1+\lambda_k$ and $k\le D-1$ by
Lemma~\ref{budget}. At an off-axis critical point of index $j$
the reflected point is distinct and has the same index. Hence
$2j\le D-1$ and by \eqref{off} and Theorem~\ref{plane},
\[
 h_x=K_{j+1}(p)\le\max\{1,(1+d)/2\}(j+1).
\]
At $d=1$ the harmonic axial polynomial has gradient degree $k$.
Integrating \eqref{ordmain} on a compact interval $I$ containing
one and $d$ gives
\[
 \left|\lambda_k-k-\tfrac12(d-1)k\right|\le C_{n,I}|d-1|.
\]
For any fixed $p$ this gives the linear bound. Taking
$I=[1/2,3/2]$ and $|p-2|\le1/4$ gives the asserted bound on
$C(n,p)$ since $|d-1|\le 2|p-2|$.

For $2\le p\le3$ the off-axis bound is at most $(D+1)/2$.
On $1/2\le d\le1$ equation~\eqref{ordmain} gives
$\partial_d\lambda_k>0$ for $k\ge k_0(n)$. If $D-1\ge k_0(n)$,
monotonicity in the index gives
$\lambda_k(d)\le\lambda_{D-1}(d)\le D-1$ for every admissible
$k$, including the small ones.

Finally choose the $p$-interval so that the entire segment from
$d$ to one lies in Proposition~\ref{signall} and $2\le p\le3$.
With $c_*$ the lower slope constant there,
\[
 1+\lambda_k(d)\le 1+\lambda_{D-1}(d)
 \le D-c_*(D-1)(1-d)
 \le D-\tfrac12c_*(D-1)(p-2).
\]
Choosing $c_n\le\min\{1,c_*\}/2$ covers both the off-axis bound
and regular points independently of $D$.
\end{proof}
For $D\ge 2$ and $p<2$ near two integration in the opposite direction gives
$1+\lambda_{D-1}\ge D+c_n(2-p)(D-1)$. Attainment follows
from Theorem~\ref{prescribe}.

\section{Interior lower growth}\label{compactproof}
\begin{proof}[Proof of Corollary~\ref{ordcompact}]
Put $\beta=D+\eta$, $q=2^{-\beta}$ and normalize the boundary data to mean zero and variance one. We first prove the following implication for some $N\ge2$ uniform in the indicated parameters. At every admissible center and radius $r\le(1-\rho)/2$,
\begin{equation}\label{ordskip}
 O_x(r/2)\ge q O_x(r)\ \Longrightarrow\
 O_x(2^{-j}r)>q^{j-1}O_x(r/2)
 \quad\text{for some }2\le j\le N.
\end{equation}
Otherwise take a sequence failing the conclusion up to $j=i$. Subtract the ball mean, divide by $O_{x_i}(r_i)>0$ and rescale to the unit ball. The resulting solutions have bounded $L^2$ norm. Applying~\eqref{grad} on interior balls and then~\eqref{holder} yields a subsequence converging in $C^1_{\loc}$. The limit solves the equation at the limiting exponent by continuity of the flux. Its oscillation on the half ball is at least $q$. Failure of the strict inequality gives oscillation at most $q^{j-1} O_0(1/2)$ at $2^{-j}$ for every $j\ge2$, hence order at least $\beta$ at zero.

We check that the order bound survives even though the rescaled boundary data are lost. In the plane the local degree at a critical origin passes to the approximating gradients on a small isolating circle and is bounded by $D-1$ by positivity and Lemma~\ref{budget}. The planar formula then applies. In higher dimensions rotate the transverse coordinates so that the rescaled axis is parallel to $e_1$ and at distance $a_i\ge0$ in a fixed meridian plane. If $a_i\to a<\infty$, the limit is locally invariant under rotations around the limiting axis wherever the corresponding points stay inside the ball. Indeed, if $T$ is such a rotation and $X,TX$ are interior points, take the rotations $T_i$ with the same linear part about the approximating axes. Then $T_iX\to TX$, and the equality of the approximating values at $X,T_iX$ passes to the limit. Consequently the limit extends to the union of the rotated balls by assigning to $TX$ the value at $X$. This is well defined on overlaps and locally $p$-harmonic by rotation invariance. The union is connected since the transverse rotation group is connected. If $a=0$ the limit is axial about the center. For $a>0$ its meridian equation has bounded drift locally at zero and the off-axis factorization applies. In both cases the local meridian degree at a critical origin is preserved on a small circle. For $a>0$ take its radius smaller than $\min(1,a/3)$. Orient the transverse coordinate so that the rescaled axis is at $y=-a_i$. For large $i$ the circle and its disk lie strictly above that axis. Every approximating zero inside has a distinct reflected partner in the original disk, so the limiting degree is at most $(D-1)/2$. For $a=0$ the bound is $D-1$.

If $a_i\to\infty$, the limit depends on just the two meridian variables. Indeed the transverse gradients are parallel to the transverse radius from the shifted axis, whose direction tends to a fixed unit vector on compact sets. The limit is planar $p$-harmonic by testing on product neighborhoods. Its meridian degree is again at most $(D-1)/2$ at a critical origin. The planar order formula applies also to the lifted solution, by the same gradient bounds and \eqref{grad}. In each case local constancy is excluded by continuation: in the off-axis case the intersection of the ball with the open meridian half-plane containing the center is connected, and every point has a representative on that side inside the ball by choosing the transverse direction closest to the center. The other cases use planar or axial continuation directly. Thus in all cases the order is at most $D$, a contradiction.

For clarity we provide the initialization and iteration. Put $R=(1-\rho)/2$. There is a uniform finite $J$ such that some $s=2^{-l}R$, $0\le l\le J$, satisfies $O_x(s/2)\ge qO_x(s)$. Otherwise compactness of the normalized traces, centers and exponents gives a limiting original solution with the reverse weak inequality at every dyadic radius and order at least $\beta$. Compactness follows from the uniform affine barriers and interior estimates as in Lemma~\ref{budget}. The limit has nonconstant trace, so this contradicts the preceding order bounds. For each of the finitely many starting radii the oscillations have a positive common minimum by the same compactness and continuation.

Starting at $s$, choose the first $j$ in \eqref{ordskip}. Then
\[
 O_x(2^{-j} s)>q^j O_x(s),\qquad
 O_x(2^{-j} s)> q O_x(2^{1-j}s).
\]
Restart at $2^{1-j}s$, using the last pair. For $j=2$ the second inequality follows directly from \eqref{ordskip}, and for $j>2$ the previous radius has oscillation at most $q^{j-2}O_x(s/2)$. In particular at the successive smaller members of the good pairs the quotient $O_x(t)/t^\beta$ never decreases, and consecutive such radii differ by a factor at most $2^{N-1}$. For intervening radii use $O_x(r)\ge(t/r)^{n/2}O_x(t)$ for $t\le r$, by minimizing over constants. The initial interval up to $R$ costs at most a factor depending on $J,n,\beta$. This proves the assertion.
\end{proof}

\section{Prescribed critical points and spheres}\label{construct}
\subsection{The coefficient sphere}
\begin{proof}[Proof of Theorem~\ref{prescribe}, part 1]
First suppose that the weights are one. Choose a polynomial $G$ of degree at most $K+1$ in one variable, with zero spherical mean and unit spherical $L^2$ norm as a trace $G(X_1)$. These polynomials form a sphere $S^K$: restriction to the range $[-1,1]$ is injective and centering removes exactly one dimension. Let $u_G$ be the solution. The map $G\mapsto u_G$ is odd by uniqueness and is continuous in $C^1_{\loc}$ by comparison and interior compactness. Indeed, convergence on this finite-dimensional sphere gives uniform convergence of the traces, hence of the solutions, and~\eqref{grad} and~\eqref{holder} give compactness of the gradients on interior balls.

For each axial point take the real component $V_x$ there, and for each representative with $y>0$ take both $V_x,V_y$. These evaluations give a continuous odd map $S^K\to\R^K$. The Borsuk--Ulam theorem gives a zero. The remaining transverse derivatives vanish by symmetry at axial points, and the reflected points are automatic. We have found at least $K$ distinct zeros. Lemma~\ref{budget} and positivity imply that all are simple in the sense of local degree one, with no further zeros. Here degree one is a topological condition. We make no assertion that the Hessian is invertible. The case $K=1$ also follows from the same odd map argument.

Replace each point of weight $j$ on the axis by $j$ distinct nearby axial points. In the upper half-plane replace it by $j$ nearby upper points and reflect the cluster. Keep all clusters disjoint and inside the disk. Take their diameters to zero and their centers to the prescribed positions. Extract converging normalized polynomials. The limiting solution is nonconstant by its trace, and the meridian gradients converge locally uniformly. Each prescribed point is a zero. On an isolating circle about it the degree stabilizes and is exactly the number of clustered points, since the approximants have no other zeros. The circles may be fixed after the limit is chosen: on each of them the limiting gradient has positive minimum modulus, so the straight-line homotopy to all sufficiently late approximating gradients avoids zero there. The total is $K$. Lemma~\ref{budget} excludes any additional zeros and also rules out all degrees below $K+1$.
\end{proof}

\subsection{A comparison independent of the outer normalization}
\begin{lemma}[Comparison of centered oscillations]\label{reverse}
Fix $n\ge3,p>1,D\ge1$. With $\lambda_0=0$ choose any $b>1+\lambda_{D-1}$.
For every nonconstant axial polynomial trace of degree at most $D$ and its solution,
\[
 O_0(s)\le C(n,p,D,b)(s/t)^b O_0(t)
 \qquad (0<t\le s\le1/2).
\]
\end{lemma}
\begin{proof}
The following centered proof works at fixed $p$ and uses only the axial orders. Normalize the trace by subtracting its mean and setting its variance equal to one. Write
\[
 r_m=2^{-m-1},\quad A_m=O_0(r_m)>0,\quad
 F_m=r_m^{-b}A_m\qquad(m\ge0).
\]
Call $m\ge1$ admissible if $F_m\ge F_{m-1}$. Every trace has an admissible index at most some uniform $J$. Otherwise for a sequence of traces we would have $F_m<F_{m-1}$ through arbitrarily many initial steps. The limiting normalized trace gives a nonconstant solution with $A_m\le 2^{-mb} A_0$ for every $m$. Its order is at least $b$ along this sequence. But the order at zero is one at a regular point and $1+\lambda_j$ at a critical point of index $j\le D-1$ by Theorem~\ref{expansion} and Lemma~\ref{budget}. Both are strictly smaller than $b$.

We claim that for every admissible $m$ some $1\le l\le N$ satisfies $F_{m+l}>F_m$, with $N$ uniform. If not, choose a sequence with $F_{m_i+l}\le F_{m_i}$ for $1\le l\le i$. On $B_2$ define
\[
 w_i(Y)=\frac{u_i(r_{m_i}Y)-(u_i)_{B_{r_{m_i}}}}{A_{m_i}} .
\]
Then $O_0(w_i;1)=1$ and $O_0(w_i;2)\le 2^b$. The mean on $B_1$ is zero, so the absolute value of the mean on $B_2$ is at most $2^{n/2+b}$ by Cauchy--Schwarz applied on $B_1$ after subtracting the mean on $B_2$. Interior estimates yield $C^1_{\loc}(B_2)$ convergence along a subsequence to an axial solution $w$ with oscillation one on $B_1$. If zero is critical, choose a small isolating meridian circle for its gradient. Homotopy on this circle bounds its index by $D-1$ using the original global count for each approximant. No polynomial trace is needed for $w$. But $O_0(w;2^{-l})\le2^{-lb}$ for every $l\ge1$, contradicting the same strict bound on the center order.

Choose the least such $l$. Since $F_{m+l}>F_m\ge F_{m+l-1}$, the index $m+l$ is admissible. Starting from the first admissible index gives radii $t_i$ decreasing to zero with $t_0\ge c=2^{-J-1}$, $t_i/t_{i+1}\le L=2^N$ and $O_0(t_i)/t_i^b$ nondecreasing. For a solution $v$ here $O_0(v;r)$ denotes its oscillation with the function indicated explicitly.

If $t\le s\le t_0$, take the nearest sequence radii $t_i\ge s$ and $t_j\le t$. Then $j\ge i$, $t_i/s,t/t_j\le L$. Minimizing over constants and using inclusion twice gives
\[
 O_0(s)\le L^{n/2}O_0(t_i)
 \le L^{n/2}(t_i/t_j)^b O_0(t_j)
 \le L^{n+2b}(s/t)^b O_0(t).
\]
For radii in $[c,1/2]$ the oscillations are bounded above and separated from zero by compactness, normalization and continuation. Splitting at $t_0$ concludes the proof. The comparison is invariant under multiplication and addition of constants to the solution.
\end{proof}

\subsection{Exhaustion}
\begin{proof}[Proof of Theorem~\ref{prescribe}, part 2]
Take balls $B_R$ centered at zero with $R\to\infty$ containing the fixed configuration. Apply part 1 after division of all coordinates by $R$, and scale back. Denote the solution by $v_R$ after subtracting its mean on $B_1$ and dividing by its positive oscillation there. Fix $D=K+1$ and $b>1+\lambda_K$ independently of $R$. For $1\le s\le R/2$ Lemma~\ref{reverse} gives
\[
 O_0(v_R;s)\le C s^b.
\]
Indeed the estimate on the unit ball compares radii $1/R$ and $s/R$ before the final normalization, so the bound is independent of the possibly vanishing normalizing denominator. At consecutive dyadic radii the means differ by at most $2^{n/2}$ times the oscillation at the larger radius. Summing from radius one gives a bound $C' s^b$ for the root mean square on dyadic balls. Interior estimates give a subsequence converging in $C^1_{\loc}$ to an entire axial solution $v$ with $O_0(v;1)=1$ and pointwise growth $O((1+|X|)^b)$ by the local boundedness estimate.

Every prescribed point persists. On a small isolating circle of any limiting zero the degree agrees eventually with the approximating degree. If that zero were outside the given configuration the circle could enclose no prescribed point, contradicting positivity. At each prescribed point the same argument gives the prescribed index. The limit is nonaffine since it is nonconstant and has a critical point ($K\ge1$). Theorem~\ref{liouville} now gives a nonzero leading coefficient at degree $\nu_K$. Multiplying by a nonzero scalar fixes it arbitrarily without changing any index.
\end{proof}

\begin{corollary}[Optimal order on the axis]
For $D\ge2$ the supremum of axial vanishing orders for nonconstant traces $G(X_1)$ of degree at most $D$ is attained and equals
\[
 1+\lambda_{D-1}
 =1+\frac{p}{2(p-1)}(D-1)+O_{n,I}(|d-1|),
 \qquad d=1/(p-1)\in I,
\]
where $I$ is compact and contains one. Any prescribed axial point inside the ball can be the maximizing point.
\end{corollary}
\begin{proof}
Apply Lemma~\ref{budget} and Theorem~\ref{expansion} for the upper bound. Prescribe a single point with weight $D-1$ for equality. Integrate \eqref{ordmain} from one to $d$ for the last formula.
\end{proof}

\begin{theorem}[Maximum over the whole ball]\label{sharpglobal}
For $n\ge3$, $D\ge2$, put $J=\lfloor(D-1)/2\rfloor$. Over nonconstant
traces $G(X_1)$ of degree at most $D$ and all interior points,
\[
 \max h_x=\max\{1+\lambda_{D-1}(n,p),K_{J+1}(p)\}.
\]
For each $P\ge2$ there exists $D_0(n,P)$ such that $h_x\le D$
for all $2\le p\le P$ and $D\ge D_0(n,P)$.
\end{theorem}
\begin{proof}
Regular points have order one. The preceding corollary gives the first
maximum. Theorem~\ref{offexact}, the index budget and monotonicity of
$K_l$ give the second upper bound. For $J\ge1$ prescribe one reflected
pair of index $J$ by Theorem~\ref{prescribe}, at cost $2J+1\le D$.
For $J=0$ use a regular point. For $p\ge2$ we have $K_{J+1}\le J+1$.
On $[1/(P-1),1]$, \eqref{ordmain} gives $\partial_d\lambda_k>0$
for all sufficiently large $k$ uniformly, so
$\lambda_{D-1}(d)\le\lambda_{D-1}(1)=D-1$ for large $D$.
\end{proof}

\begin{corollary}[Isolation of the maximal order]\label{maxiso}
There exist $\epsilon_n,c_n,C_n>0$ such that, for
$|p-2|\le\epsilon_n$ and every $D\ge2$, the maximum $M_D(p)$
in Theorem~\ref{sharpglobal} satisfies
\[
 M_D(p)=1+\lambda_{D-1}(n,p),\qquad
 c_n(D-1)\le -M_D'(p)\le C_n(D-1).
\]
If $h_X>M_D(p)-1/2$, then $h_X=M_D(p)$, the trace has degree
exactly $D$ and $X$ is the only interior critical point. It lies
on the axis and has index $D-1$. Conversely, each interior axial
point can occur in this way.
\end{corollary}
\begin{proof}
Set $\lambda_0=0$ and $d=1/(p-1)$. By \eqref{ordmain},
\[
 \left|\partial_d(\lambda_k-\lambda_{k-1})-\tfrac12\right|
 \le 2C_n\qquad(k\ge1,\ 1/2\le d\le3/2),
\]
where the $k=1$ case uses the zero derivative of $\lambda_0$.
All the gaps equal one at $d=1$. On a common smaller interval
they are at least $7/8$, and we may require
$\max\{1,(1+d)/2\}\le9/8$. Thus all lower axial indices lose
at least $7/8$ relative to $1+\lambda_{D-1}$. The same is true
at regular points. If $D=2$ there is no off-axis critical point.
For $D\ge3$ the off-axis candidate is at most $9(D+1)/16$
by Theorem~\ref{plane}, whereas
\[
 1+\lambda_{D-1}-9(D+1)/16\ge(5D-7)/16\ge1/2 .
\]
This proves the maximum and the gap. Its derivative follows from
Proposition~\ref{signall} and $\partial_p d=-d^2$.
The index $D-1$ exhausts the bound in Lemma~\ref{budget},
also applied with the actual boundary degree. Positivity excludes
all other critical points. The converse follows by prescribing
one axial point of that index in Theorem~\ref{prescribe}.
\end{proof}

The exponent bound in Theorem~\ref{ax} is pointwise. Corollary~\ref{ordcompact}
gives a lower estimate uniform over the trace family at the cost
of an arbitrarily small increase in the exponent. On a closed
subinterval $2+\zeta\le p\le2+\epsilon_n$, $\zeta>0$, with $n\ge3$
and $D\ge2$, its proof also gives the uniform exponent
$D-\tfrac12 c_n\zeta(D-1)$: the limiting orders in both compactness
arguments are at most $D-c_n\zeta(D-1)$ by the same index bounds.

\begin{remark}[Numerical comparison and open signs]
At $n=20$, $p=1.05$ the two candidates in the maximum are approximately
\[
\begin{array}{c|rrr}
 D&3&5&7\\ \hline
 1+\lambda_{D-1}&6.825&16.191&28.229\\
 K_{J+1}&8.849&18.704&28.921
\end{array}
\]
For the first row we bisected the target in \eqref{ode}, using classical
fourth-order Runge--Kutta with $h=\pi/(2N)$, $N=8000,16000$, initialized
at $12h$ with the linear polar expansion. The displayed digits agreed.
These are numerical observations without certified error bounds.
These examples and the gap computations in Section~\ref{conseq} motivate the following questions for $k\ge1$,
\[
 \operatorname{sgn}(\delta-1)=\operatorname{sgn}((p-2)(p-n)),
 \qquad
 \operatorname{sgn}(\lambda_k-k)=-\operatorname{sgn}(p-2)
\]
with $\delta$ as in Theorem~\ref{mainrate}. The second would remove the
degree restriction for $p\ge2$. Proposition~\ref{signall} proves the second sign law in a two-sided neighborhood of two, uniformly in $k$.
\end{remark}

\appendix
\section{Comparison with the barrier exponent}\label{strict}
This appendix is independent of the proofs above. We give another proof of the strict comparison in Oh \cite[Theorem~1.1(i)]{OhAx} using \cite[(1.9)--(1.10)]{OhAx}. In the notation $m=n-2$, his barrier function is
\begin{align*}
 \Phi_\beta(\tau)={}&-\beta(1-\beta)(1+(p-2)\tau)-m(1-\beta)\\
 &+\frac{2(p-2)\tau(1-\tau)}{1+(p-2)(1-\tau)}
                  \,\beta(p\beta+m).
\end{align*}
For $p>2$ put $\beta_*=\sup\{\beta\in(0,1):\max_{[0,1]}\Phi_\beta<0\}$, where the maximum is in $\tau$. By continuity along a sequence in the defining set tending to its supremum, $\Phi_{\beta_*}\le0$, and $0<\beta_*<1$ since $\Phi_0=-m$ and $\Phi_1(1/2)>0$.

\begin{proposition}
For $p>2$ the first gradient exponent satisfies $\lambda_1>\beta_*(n,p)$.
\end{proposition}
\begin{proof}
For each fixed $\tau$ the coefficient of $\beta^2$ in $\Phi_\beta(\tau)$ is
\[
 1+(p-2)\tau+\frac{2p(p-2)\tau(1-\tau)}{1+(p-2)(1-\tau)}>0 .
\]
By convexity, $\Phi_\beta\le0$ throughout $0\le\beta\le\beta_*$. We can therefore treat the whole interval directly, independently of the Liouville theorem in \cite{OhAx}. Suppose $\beta=\lambda_1\le\beta_*$. Put the transverse coordinate first, write $(\rho,x)=(|z|,x)$, and denote the profile in these coordinates by $U$. Its transverse derivative takes the form
\[
 W=U_\rho=\rho^\beta h(t),\qquad t=x/\rho.
\]
At either pole $W$ vanishes by symmetry and $U$ is smooth. Thus $h(t)=O(|t|^{\beta-1})$ as $|t|\to\infty$, by evaluating $W$ at $(|t|^{-1},\pm1)$ and using homogeneity. It is not identically zero, as otherwise $U$ would be affine. Reversing the sign of the model if necessary, $h$ has a positive maximum at an interior point of a component of $\{h>0\}$.

We give the reduction on that component, using the transverse differentiation in \cite[(2.7)--(2.8)]{OhAx}. Let $\eta=\nabla U/|\nabla U|$, $A=I+(p-2)\eta\otimes\eta$, $\Pi=I-\eta\otimes\eta$, and set
\[
 b=\rho\nabla W/W,\qquad S=\rho D^2 U/W,\qquad T=\rho^2 D^2W/W .
\]
The equation $A:D^2U+mW/\rho=0$ and its $\rho$ derivative give
\begin{equation}\label{appdiff}
 A:S=-m,\qquad
 A:T+m(b_1-1)+2(p-2)\eta_1(\Pi S\eta)\cdot b=0 .
\end{equation}
Indeed $\eta_\rho=\Pi\nabla W/|\nabla U|$. For $w=h'/h$, $v=(-t,1)$, $e=(1,0)$ and $a=h''/h$ one has
\[
 b=\beta e+w v,\qquad
 T=\beta(\beta-1)e\otimes e+(\beta-1)w(e\otimes v+v\otimes e)+a v\otimes v .
\]
The first row of $S$ is $b$, and $S_{22}=(-m-A_{11}b_1-2A_{12}b_2)/A_{22}$. Thus $S=S_0+wS_1$ with
\[
 S_0=\begin{pmatrix}\beta&0\\0&-(m+A_{11}\beta)/A_{22}\end{pmatrix},
 \qquad
 S_1=\begin{pmatrix}-t&1\\1&(tA_{11}-2A_{12})/A_{22}\end{pmatrix}.
\]
Write $Y_i=\Pi S_i\eta$, $c=2(p-2)\eta_1$ and $Q=v\cdot Av\ge1+t^2$. Expanding \eqref{appdiff} after differentiation, with the actual direction $\eta(t)$ fixed in this algebraic step, gives
\begin{align*}
 0&=Qa+\Phi_\beta(\eta_1^2)+C_1w+C_2w^2,\\
 C_1&=2(\beta-1)e\cdot Av-mt+c(Y_0\cdot v+\beta Y_1\cdot e),\\
 C_2&=c\,Y_1\cdot v .
\end{align*}
Indeed $(Y_0)_1=\eta_1(1-\eta_1^2)(\beta-(S_0)_{22})$ and
$\beta-(S_0)_{22}=(m+p\beta)/A_{22}$ since $\operatorname{tr}A=p$. These identities give the displayed constant term.

Let $B=C_1+C_2w$ and choose $t_0$ where $h$ attains its positive maximum. On each compact segment from $t_0$ to any point of the same positive component, $B/Q$ is continuous. With $I(t)=\exp(\int_{t_0}^t B(s)/Q(s)\,\dd s)$,
\[
 (Ih')'=-I\Phi_\beta(\eta_1^2)h/Q\ge0 .
\]
Since $h'(t_0)=0$, one has $h'\le0$ to the left and $h'\ge0$ to the right. Maximality forces constancy on the component, contradicting continuity at its finite endpoints or decay at infinity. This also covers a vanishing barrier at the maximum.
\end{proof}

\needspace{20\baselineskip}
\section*{Declarations}
\noindent\textbf{Use of artificial intelligence.}
The results presented in this paper are the outcome of four months of
sustained human--AI collaboration, involving a continuous process of
mathematical exploration, critical discussion and successive refinement.
The author worked primarily with OpenAI's GPT-6.3 Astra and also with
Anthropic's Claude Fable~5.2. The interaction extended to the formulation
and refinement of mathematical results, the exploration of alternative
proof strategies, the development and sharpening of estimates, the
identification of potential gaps in the arguments, and the verification
of selected computations. Artificial intelligence was also used in the
drafting, revision and organization of the manuscript. Throughout this
process, the author critically assessed the proposed arguments, directed
the mathematical investigation and made all final decisions concerning
the content of the paper. The author assumes full responsibility for
the correctness, originality and integrity of the results presented herein.

\smallskip
\noindent\textbf{Data availability.} No external datasets were used. The numerical tables in Sections~\ref{conseq} and~\ref{construct} were computed from the equations given there.

\smallskip
\noindent\textbf{Conflict of interest.} The author declares no conflict of interest.

\bigskip
\bigskip

\linespread{0.95}\selectfont

\end{document}